\documentclass[reqno, 11pt]{article}

\usepackage{enumerate}
\usepackage{needspace}
\usepackage{latexsym}
\usepackage{amsmath}
\usepackage{amsfonts}
\usepackage{amsthm}
\usepackage{amssymb,mathtools}
\usepackage{newlfont}
\usepackage{graphics}
\usepackage{color}
\usepackage{float}
\usepackage{diagbox}
\usepackage{tocloft}
\usepackage{titlesec}
\usepackage{booktabs,array,longtable,enumitem,microtype}
\usepackage{extpfeil}
\usepackage{centernot}

\usepackage[linesnumbered,ruled,vlined]{algorithm2e}
\usepackage{url}

\usepackage[margin=1in]{geometry}

\usepackage{tabularx}
\usepackage[T1]{fontenc}
\usepackage{lmodern}
\usepackage{rotating}
\usepackage{multirow}
\usepackage{extarrows}
\usepackage[sort,compress,numbers]{natbib}
\usepackage[utf8]{inputenc}
\usepackage{xcolor}
\usepackage{listings}
\usepackage{aliascnt}
\usepackage[pagebackref,colorlinks=true,linkcolor=blue,citecolor=red,urlcolor=blue]{hyperref}
\usepackage[nameinlink,noabbrev,capitalize]{cleveref}
\numberwithin{equation}{section}

\setlist[enumerate]{label=\textup{(\roman*)},leftmargin=*}
\newtheorem{theorem}{Theorem}[section]
\newaliascnt{proposition}{theorem}

\aliascntresetthe{proposition}
\newaliascnt{lemma}{theorem}
\newtheorem{lemma}[lemma]{Lemma}
\aliascntresetthe{lemma}
\newaliascnt{corollary}{theorem}

\aliascntresetthe{corollary}

\theoremstyle{definition}
\newaliascnt{definition}{theorem}

\aliascntresetthe{definition}
\newaliascnt{remark}{theorem}

\aliascntresetthe{remark}
\newaliascnt{example}{theorem}

\aliascntresetthe{example}
\newaliascnt{conjecture}{theorem}
\newtheorem{conjecture}[conjecture]{Conjecture}
\aliascntresetthe{conjecture}
\newaliascnt{question}{theorem}

\aliascntresetthe{question}
\newaliascnt{problem}{theorem}

\aliascntresetthe{problem}
\newaliascnt{alg}{theorem}

\aliascntresetthe{alg}

\allowdisplaybreaks[4]

\SetKwInput{KwInput}{Input}
\SetKwInput{KwOutput}{Output}

\newcommand{\R}{\mathbb R}
\newcommand{\Z}{\mathbb Z}
\DeclareMathOperator{\vol}{vol}
\DeclareMathOperator{\conv}{conv}

\newcommand{\E}{\mathbb E}
\newcommand{\RP}{\mathbb{RP}}
\newcommand{\surf}{\mathcal S}
\newcommand{\ind}{\mathbf{1}}
\DeclareMathOperator{\inter}{int}

\DeclareMathOperator{\lin}{span}

\newcommand{\facets}{\mathcal F}
\newcommand{\normals}{\mathcal N}
\title{The Bey--Henk--Wills volume conjecture for\\ origin-symmetric lattice polytopes}

\author{Feihu Liu$^{\color{blue} \dag}$ and Jinlong Tang$^{\color{blue} \S}$
\\[2mm]
{\small $^{\color{blue} \dag}$ Center for Combinatorics, LPMC,}\\[-0.8ex]
{\small Nankai University, Tianjin 300071, P.R.~China}\\
{\small $^{\color{blue} \S}$ School of Mathematical Sciences,}\\[-0.8ex]
{\small Capital Normal University, Beijing, 100048, P.R.~China}\\
{\small {\color{blue} $^\dag$} Email address: \url{liufeihu7476@163.com}}\\
{\small {\color{blue} $^\S$} Email address: \url{jinlong\_tang@cnu.edu.cn}}\\
}

\date{\today}

\begin{document}

\maketitle

\begin{abstract}
The Bey--Henk--Wills volume conjecture states that the volume of any origin-symmetric $n$-dimensional lattice polytope with exactly $k$ interior lattice points is bounded below by $\frac{2^{n-1}(k+1)}{n!}$. We prove this conjecture in every dimension and determine all cases of equality. For $n\geq2$, equality holds precisely for the $(n-2)$-fold bipyramids over origin-symmetric lattice parallelograms with four boundary lattice points, up to unimodular equivalence.
\end{abstract}

\noindent
\begin{small}
\end{small}

\noindent
\begin{small}
\end{small}

\section{Introduction}

Let $P\subset\R^n$ be an $n$-dimensional \emph{lattice polytope}, i.e., $P=\conv\{v_1,\ldots,v_m\}$ with $v_1,\ldots,v_m\in\Z^n$.
Let $\inter(P)$ and $\partial P$ denote its interior and boundary, respectively.
For $S=\inter(P)\cap\Z^n$, we denote by $I(P)$ and $B(P)$ the numbers of interior and boundary lattice points of $P$, respectively, i.e., 
$$I(P):=\#S=\#(\inter(P)\cap\Z^n)\quad \text{and}\quad B(P):=\#(\partial P\cap\Z^n).$$
Consequently, the number of lattice points of $P$ is denoted by $G(P):=I(P)+B(P)$.
We write $\vol_n(P)$ for the Euclidean volume of $P$ and $V_n(P)=n!\vol_n(P)$ for the normalized volumes of $P$.
For a detailed introduction to polytopes, we refer to~\cite{BR2015,Ziegler}.

The study of volumes of lattice polytopes has attracted considerable attention. 
Hensley~\cite[Theorem~3.6]{Hensley1983} proved that the volume of a lattice polytope is bounded when its dimension and its positive number of interior lattice points are fixed; quantitative estimates were subsequently obtained by Pikhurko~\cite{Pikhurko2001}.
For further studies on volume, we also refer to \cite{Ave12,AKN,LZ91,LTTZ26}.

For fixed positive integers $n$ and $k$, it is natural to ask which $n$-dimensional lattice polytopes with exactly $k$ interior lattice points have minimum volume? Bey, Henk, and Wills~\cite[Theorem~1.2]{BHW} proved the sharp bound $V_n(P)\geq nI(P)+1$ and showed that a lattice simplex attains this bound for each $n$ and $k$. They also considered the same question for \emph{origin-symmetric} lattice polytopes, i.e., $P=-P$, and proposed the following conjecture. Throughout this paper, symmetric means origin-symmetric.

\begin{conjecture}[{\cite[Conjecture~1.1]{BHW}}]\label{conj:BHW}
If $P$ is an origin-symmetric $n$-dimensional lattice polytope, then $V_n(P)\geq2^{n-1}(I(P)+1)$.
\end{conjecture}

For $P=-P$, we have $S=-S$ and $0\in S$. Thus $I(P)$ is odd.
For the standard basis $e_1,\ldots,e_n$ of $\R^n$ and $m\in\Z_{>0}$, the crosspolytope $C_{n,m}=\conv\{\pm me_1,\pm e_2,\ldots,\pm e_n\}$ satisfies
\[
 \inter(C_{n,m})\cap\Z^n=\{je_1:j\in\Z,\ |j|<m\},\quad V_n(C_{n,m})=2^nm=2^{n-1}(I(C_{n,m})+1),
\]
since the coordinate hyperplanes divide it into $2^n$ simplices of normalized volume $m$.
Therefore, the bound is sharp for each odd $I(P)$.

For $n=2$, \cref{conj:BHW} follows from Pick's formula~\cite{Pick}.
In this case, we have $V_2(P)=2I(P)+B(P)-2$, since $B(P)\geq4$. 
For arbitrary $n$, Bey, Henk, and Wills~\cite[Proposition~1.4]{BHW} proved the conjecture for lattice crosspolytopes, i.e., polytopes of the form $AC_{n,1}$ with $A\in\Z^{n\times n}$ and $\det A\ne0$.
Henze~\cite[Propositions~3.14 and~3.24]{HenzeThesis} proved it for the difference bodies $Q-Q$ of three-dimensional lattice polytopes $Q$ and for origin-symmetric lattice zonotopes. 
Here $A\pm B=\{a\pm b:a\in A,\ b\in B\}$, and $A+B$ is the Minkowski sum of $A$ and $B$. 
A \emph{lattice zonotope} is a Minkowski sum of lattice segments.

Let $\mathrm{GL}_n(\mathbb{Z})=\{U\in\Z^{n\times n}:\det U=\pm1\}$.
Two symmetric lattice polytopes $P$ and $Q$ are said to be \emph{unimodularly equivalent}, denoted by $P\simeq Q$, if $Q=UP$ for
some $U\in\operatorname{GL}_n(\Z)$.
For a symmetric lattice polytope $R\subset\R^d$, let $\mathcal B(R)=\conv((R\times\{0\})\cup\{\pm e_{d+1}\})$ be the \emph{bipyramid} over $R$. 
Set $\mathcal B^0(R)=R$ and $\mathcal B^i(R)=\mathcal B(\mathcal B^{i-1}(R))$ for $i\geq1$.
Our main result is as follows.

\begin{theorem}\label{thm:main}
Let $P\subset\R^n$ be an $n$-dimensional symmetric lattice polytope. Then
\[
 V_n(P)\geq2^{n-1}(I(P)+1).
\]
For $n=1$, equality always holds. For $n\geq2$, equality holds if and only if $P\simeq\mathcal B^{n-2}(R)$ for some symmetric lattice parallelogram $R$ with $B(R)=4$.
\end{theorem}

The minimizer need not be unique up to unimodular equivalence.
For instance, $C_{2,5}$ and $\conv\{\pm(1,0),\pm(2,5)\}$ both have area $10$ and $4$ boundary lattice points. 
In the second parallelogram each segment joining the origin to a vertex contains only its endpoints as lattice points. 
This property fails for $C_{2,5}$.

For symmetric lattice polytopes, Henze~\cite[Theorem~1]{Henze} obtained $V_n(P)\geq(2-\varepsilon)^nG(P)$ for $0<\varepsilon\leq1$
and $n$ sufficiently large depending on $\varepsilon$.
A result of Wang and Xue~\cite[Theorem~1.1]{WX} leads to an estimate in every dimension. 
Let $\lambda_i$ be the least $t>0$ for which $tP$ contains $i$ linearly independent lattice points. 
Since the vertices of $P$ span $\R^n$, we have $\lambda_i\leq1$ for $1\leq i\leq n$.
Thus, by their bound in terms of the successive minima,
\[
 G(P)\leq\vol_n(P)\prod_{i=1}^n\left(1+\frac{i\lambda_i}{2}\right) \leq\frac{(n+1)(n+2)}{2^{n+1}}V_n(P).
\]
The distinction between $G(P)$ and $I(P)$ is essential for the sharp bound. 
For example, $G(C_{n,1})=2n+1$, whereas $I(C_{n,1})=1$ and $V_n(C_{n,1})=2^n$.

We now describe our approach to \cref{thm:main}. Set
\[
 M(P)=\frac{V_n(P)}{2^n}\quad\text{and}\quad \rho(P)=\frac{I(P)+1}{2M(P)}.
\]
The desired inequality is $\rho(P)\leq1$. For $n\geq2$ let $\pi$ denote projection along a primitive $e\in\Z^n\setminus\{0\}$, i.e., $\R e\cap\Z^n=\Z e$. In $Q=\pi P$ we use the lattice $\pi\Z^n$. 
Let $\ell$ be a parallel to $e$ that meets $S$.
Since $\ell$ contains at least one lattice point $a\in S\subset\mathbb Z^n$, it can be written as $\ell=\{a+te:t\in\mathbb R\}$. Clearly, $\ell \cap \mathbb{Z}^n = \{a + te : t \in \mathbb{Z}\}$.
Therefore, $\ell\cap\operatorname{int}(P)$ is a bounded open line segment, corresponding to an open interval $t\in(t_1,t_2)$. Intersecting this interval with $\mathbb Z$ yields the parameter set
\[
T=\{t\in\mathbb Z:a+te\in S\}=(t_1,t_2)\cap\mathbb Z.
\]
That is, there exist integers $m$ and $M$ with $m\le M$ such that
\[
T=\{m,\,m+1,\,\dots,\,M\},
\qquad
\ell\cap S=\{a+me,\,a+(m+1)e,\,\dots,\,a+Me\}.
\]
For any $x = a + te \in \ell \cap S$, when $t = m$, we have $x - e \notin S$; when $m + 1 \le t \le M$, $t - 1 \in \{m, \dots, M - 1\} \subseteq T$ and $x - e \in S$.
Thus, on each line parallel to $e$ meeting $S$ there is a unique $x\in S$ with $x-e\notin S$. 
Moreover, we have $\#\pi S=\# \{x \in S : x - e \notin S\}$ and $\pi S \subseteq \operatorname{int}(Q) \cap \pi\mathbb{Z}^n$.
According to 
$$S =\{x \in S : x - e \notin S\} \;\sqcup\; \{x \in S : x - e \in S\} \text{ and }\{x \in S : x \in S + e\} = S \cap (S + e),$$
we obtain
$$\#\pi S = \#S - \#\{x \in S : x - e \in S\} = I(P) - \#(S \cap (S + e))\leq I(Q),\quad \frac{\rho(P)}{\rho(Q)}\leq\frac{I(P)+1}{\#\pi S+1}\cdot\frac{M(Q)}{M(P)}.$$
It suffices to find a direction $e$ such that $\frac{I(P)+1}{\#\pi S+1}\frac{M(Q)}{M(P)}\le 1$.
Then $\rho(P)\le \rho(Q)$, and the problem can be reduced to one lower dimension and handled by induction.

The paper is organized as follows.
In \cref{sec:proj} we show that $f(e)=\frac{M(Q)}{M(P)}$ extends to a norm on $\R^n$. 
We find $Q$ with $\rho(P)\leq\rho(Q)$ unless every vertex belongs to $S+S$. 
In \cref{sec:cov}, we first choose $h$ minimizing $f$ on $S\setminus\{0\}$.
Then we use the second moments of the projections of $S$ along $h$ to find, for $n\geq6$, a projection $Q$ satisfying
$c_n\rho(P)<\rho(Q)$, $c_6=\frac{8}{9}$, $c_7=\frac{19}{20}$, $c_n=1$ ($n\geq8$).
\cref{sec:equality} is devoted to the proof of the main theorem (\cref{thm:main}).
The case of small $n$ is discussed in the appendix.
In \cref{sec:mixed}, we introduce the definition of mixed volume and related results.
We then bound lattice point counts in terms of volume and lattice surface area.
We also explain the cases $n=2$ and $n=3$.
\cref{sec:four} and \cref{sec:five} discuss the cases $n=4$ and $n=5$, respectively.

\section{Projections of lattice polytopes}\label{sec:proj}

Let $\Lambda=\sum_{i=1}^n\Z b_i$ be a lattice in $\R^n$ with basis $b_1,\ldots,b_n$. All volumes and lattice point counts are taken with respect to the lattice. In particular, $\vol_n(\sum_{i=1}^n[0,b_i])=1$. 
For a rational subspace $L=\lin(L\cap\Lambda)$ of dimension $r$, let $\pi_L$ be the quotient map, $P/L=\pi_L P$ the corresponding \emph{rational quotient} and $P_y=P\cap\pi_L^{-1}(y)$ the \emph{fiber} over $y$. 

Since $kx\in L$ implies $x\in L$ for $x\in\Lambda$ and $0\ne k\in\Z$, a basis of $\Lambda\cap L$ extends to a basis of $\Lambda$. Thus, with respect to $\Lambda\cap L$ and $\pi_L\Lambda$,
\begin{equation}\label{eq:fiber}
 \vol_n(P)=\int_{P/L}\vol_r(P_y)\,dy.
\end{equation}
In affine subspaces with rational direction space we use the induced measure after translation, relative interiors and relative boundaries.
We set $G(A)=\#(A\cap\Lambda)$, $V_0(\{x\})=1$ and $V_d(A)=0$ for $\dim A<d$.
In particular, $V_1([a,b])$ is the lattice length of a segment, equal to $G([a,b])-1$ for lattice endpoints.

For a polytope $A$ and a linear form $u$, let $h_A(u)=\max_{x\in A}u(x)$ be the \emph{support function} and $A^u=\{x\in A:u(x)=h_A(u)\}$ the exposed face. The form $u$ is \emph{integral} if $u(\Lambda)\subseteq\Z$ and \emph{primitive} if $u(\Lambda)=\Z$. 
A polytope is \emph{rational} if all its vertices have rational lattice coordinates. 
For such a polytope $P$, we denote its set of facets by $\facets(P)$ and the \emph{primitive outer normal} of $F\in\facets(P)$ by $u_F$. Set $h_F=h_P(u_F)$ and $\surf(P)=\sum_{F\in\facets(P)}V_{n-1}(F)$, the normalized lattice surface area of $P$.

Let $P=-P$ be an $n$-dimensional lattice polytope, $n\geq2$, and $S=\inter(P)\cap\Lambda$, $I(P)=\#S$. 
The decomposition of $P$ into pyramids with apex $0$ and bases $F\in\facets(P)$ yields
$$V_n(P)=\sum_{F\in\facets(P)}h_F V_{n-1}(F),\quad \text{since } u_F \text{ is primitive}.$$
For a random facet $F$, we set $U=\frac{u_F}{h_F}$ and define
\[
 \Pr(F=F_0)=\frac{h_{F_0} V_{n-1}(F_0)}{V_n(P)}, \qquad f(x)=\E|U(x)|,\qquad \alpha_z=\frac{\#(S\cap(S+z))}{I(P)}\quad(z\in\Lambda).
\]
Here $F_0\in\facets(P)$ and $\E$ denotes expectation.

We briefly explain the justification for the above definition.
We consider the volume of $\Delta_{F_0} = \operatorname{conv}(\{0\} \cup F_0)$. We have $\operatorname{vol}_n(\Delta_{F_0}) = \frac{1}{n} h_{F_0} \operatorname{vol}_{n-1}(F_0)$, i.e.,  
$$V_n(\Delta_{F_0}) = h_{F_0} \cdot (n-1)!\operatorname{vol}_{n-1}(F_0) = h_{F_0} V_{n-1}(F_0)>0.$$
From 
$$\sum_{F_0 \in \mathcal{F}(P)} \Pr(F = F_0) = \frac{1}{V_n(P)} \sum_{F_0 \in \mathcal{F}(P)} h_{F_0} V_{n-1}(F_0) = 1,$$
this is a well-defined probability distribution.
For the normalization $U = \dfrac{u_F}{h_F}$ and $x\in F$, we have $U(x)=\frac{u_F(x)}{h_F}=\frac{h_F}{h_F} = 1$.
It follows that 
\[
x\in P \iff |U(x)|\le 1 \text{ for every facet } F,\qquad x\in\operatorname{int}(P) \iff |U(x)|<1 \text{ for every facet } F.
\]
Moreover, for an interior lattice point $x\in S$, since $u_F(x)$ is an integer smaller than the positive integer $h_F$, we must have $|u_F(x)|\le h_F-1$.
Thus we have $|U(x)|\le 1-\frac{1}{h_F}$.
It follows that
$$f(x) = \sum_{F \in \mathcal{F}(P)} \Pr(F)\left\vert{}\frac{u_F(x)}{h_F}\right\vert{} = \sum_{F \in \mathcal{F}(P)} \frac{h_F V_{n-1}(F)}{V_n(P)} \cdot \frac{\vert{}u_F(x)\vert{}}{h_F} = \frac{1}{V_n(P)} \sum_{F \in \mathcal{F}(P)} \vert{}u_F(x)\vert{} V_{n-1}(F).$$
When $x=e\in\Lambda$ is a primitive vector, projecting in the direction of $e$ yields $Q=P/\mathbb{R}e$. 
The projections of all facets with $u_F(e)>0$, i.e., in the positive direction, assemble to form $Q$; hence
$\sum_{u_F(e)>0}u_F(e)V_{n-1}(F)=V_{n-1}(Q)$. 
By symmetry about the origin, summing over all facets with absolute values gives exactly $2V_{n-1}(Q)$. 
Therefore
\[
f(e)=\frac{2V_{n-1}(Q)}{V_n(P)}=\frac{V_{n-1}(Q)/2^{n-1}}{V_n(P)/2^n}=\frac{M(Q)}{M(P)}.
\]
For any $z \in \Lambda$, we have $S \cap (S + z) = \{x \in S : x - z \in S\}$. Hence, $\alpha_z\in[0,1]$ represents the overlap proportion.
Furthermore, we have $\alpha_0 = 1$, $\alpha_{-z} = \alpha_z$, and 
$$\alpha_z > 0 \iff S \cap (S+z) \neq \emptyset \iff z \in S - S \iff z\in S+S \qquad(\text{since }S=-S).$$
When $z=e$ is a primitive vector, we have $\#\pi S=I(P)-\#\bigl(S\cap(S+e)\bigr)=I(P)(1-\alpha_e)$.

The facet normals $\{u_F : F \in \mathcal{F}(P)\}$ span the dual space $(\mathbb{R}^n)^*$. Thus $f$ is a norm.
This is because $f$ satisfies the following properties. 1.) Absolute homogeneity: for every $\lambda\in\mathbb R$,
\[
f(\lambda x)=\mathbb E\lvert U(\lambda x)\rvert=\lvert\lambda\rvert\,\mathbb E\lvert U(x)\rvert=\lvert\lambda\rvert f(x).
\]
2.) The triangle inequality: for all $x,y\in\mathbb R^n$,
\[
f(x+y)=\mathbb E\lvert U(x)+U(y)\rvert\le \mathbb E\bigl(\lvert U(x)\rvert+\lvert U(y)\rvert\bigr)=f(x)+f(y).
\]
3.) Positive definiteness: clearly $f(x)\ge 0$ and $f(0)=0$. Conversely, if $f(x)=0$, then we must have $\lvert U_F(x)\rvert=0$ for all $F\in\mathcal F(P)$, and hence $u_F(x)=h_F U_F(x)=0$. Since $\{u_F\}$ spans the entire dual space $(\mathbb R^n)^*$, every $w\in(\mathbb R^n)^*$ vanishes at $x$, which forces $x=0$.

\begin{lemma}\label{lem:projection}
Let $z=ke$, where $k\in\Z_{>0}$ and $e\in\Lambda$ is primitive. For $Q=P/\R e$ we have
\begin{equation}\label{eq:projection}
 kM(Q)=M(P)f(z),\qquad \left(1-\alpha_z+\frac{k-1+\alpha_z}{I(P)+1}\right)\rho(P)\leq f(z)\rho(Q).
\end{equation}
\end{lemma}
\begin{proof}
Let $\pi=\pi_{\R e}$. For $u_F(e)>0$, the sets $\{\pi F\mid u_F(e)>0\}$ cover $Q$, since each fiber $P_y = P \cap \pi^{-1}(y)$ has a unique upper endpoint in the direction $e$. That is $P_y = \{p_0 + te : t_{\min} \le t \le t_{\max}\}$.
For a given $y\in Q$, the upper endpoint $p_{\max}$ must lie on at least one facet $F$ satisfying $u_F(e)>0$. Suppose for contradiction that every facet containing $p_{\max}$ satisfies $u_F(e)\le 0$. Then, shifting $p_{\max}$ slightly upward by $\varepsilon e$, with $\varepsilon>0$ sufficiently small, we have
\[
u_F(p_{\max}+\varepsilon e)=h_F+\varepsilon u_F(e)\le h_F
\]
for every facet containing $p_{\max}$. For facets not containing $p_{\max}$, the inequality $u_F(p_{\max})<h_F$ holds and remains valid after this small shift. Hence $p_{\max}+\varepsilon e\in P$, contradicting the fact that $p_{\max}$ is the upper endpoint of the fiber. Therefore $p_{\max}$ lies on some upward facet $F$ with $u_F(e)>0$, and consequently $y=\pi(p_{\max})\in\pi(F)$.

If $x\in F$ and $u_F(e)>0$, then $x + te \notin P$ for any $t>0$.
Since $u_F(e)>0$, we have $\mathbb{R}^n = \mathbb{R}e \oplus \ker u_F$. 
Moreover, $\operatorname{int}(\pi F) = \pi(\operatorname{relint}(F))$.
Therefore, the sets $\{\pi F\mid u_F(e)>0\}$ have pairwise disjoint interiors.
Thus, we obtain 
$$V_{n-1}(Q) = \sum_{u_F(e) > 0} V_{n-1}(\pi F).$$

We now consider the volume of $K := \conv(\{e\}\cup(F-x))$.
For a facet $F$ with $u_F(e)>0$, we may choose any $x\in F$ and translate $F$ to $F-x$. 
For every $y\in F$, $u_F(y-x)=h_F-h_F=0$; 
hence the translated facet $F-x$ lies in the linear hyperplane $\ker u_F$ through the origin (and $0\in F-x$).
Therefore, the normalized volume of $K$ is 
$$V_n(K) = u_F(e) V_{n-1}(F - x) = u_F(e) V_{n-1}(F).$$

We now triangulate the $(n-1)$-dimensional polytope $F-x$ into $(n-1)$-dimensional simplices $\Delta_1,\ldots,\Delta_r$. 
Since $e\notin\ker u_F$, joining the vertex $e$ to each $\Delta_j$ produces the $n$-dimensional simplex
\[
\widetilde{\Delta}_j=\operatorname{conv}(\{e\}\cup\Delta_j),
\]
and these simplices form a triangulation of $K$. 
Moreover, since $\pi|_{\ker u_F}$ is a linear isomorphism, $\pi(\Delta_1),\ldots,\pi(\Delta_r)$ form a triangulation of $\pi(F-x)$.
For a single simplex
\[
\Delta=\operatorname{conv}\{w_0,w_1,\ldots,w_{n-1}\}\subset F-x,
\]
we prove that $V_n(\widetilde{\Delta})=V_{n-1}(\pi\Delta)$. Taking $w_0$ as the base vertex, the normalized volume of
\[
\widetilde{\Delta}=\operatorname{conv}\{w_0,e,w_1,\ldots,w_{n-1}\}
\]
equals the absolute value of the determinant of its $n$ edge vectors from $w_0$:
\[
V_n(\widetilde{\Delta})=\left|\det\big(e-w_0,\;w_1-w_0,\;\ldots,\;w_{n-1}-w_0\big)\right|.
\]
Since $\Delta$ is a full-dimensional simplex in the $(n-1)$-dimensional linear subspace $\ker u_F$, the vectors
\[
w_1-w_0,\ldots,w_{n-1}-w_0
\]
form a basis of $\ker u_F$. Since $w_0\in F-x\subset\ker u_F$, $w_0$ is a linear combination of the last $n-1$ column vectors. 
Thus we get
\[
V_n(\widetilde{\Delta})=\left|\det\big(e,\;w_1-w_0,\;\ldots,\;w_{n-1}-w_0\big)\right|.
\]
Since $e\in\Lambda$ is primitive, it can be extended to a lattice basis $b_1=e,b_2,\ldots,b_n$ of $\Lambda$. In this basis, the quotient lattice $\pi\Lambda$ has basis $\pi(b_2),\ldots,\pi(b_n)$, and in coordinates the map $\pi$ is simply deletion of the first coordinate. The first column $e$ then has coordinates $(1,0,\ldots,0)^T$, while the remaining $n-1$ columns have the form
\[
\begin{pmatrix}
*\\[2pt]
\pi(w_i)-\pi(w_0)
\end{pmatrix},
\qquad i=1,\ldots,n-1.
\]
By expanding the determinant along the first column, we have 
\[
\left|\det\begin{pmatrix}
1 & * & \cdots & * \\
0 & \pi(w_1)-\pi(w_0) & \cdots & \pi(w_{n-1})-\pi(w_0)
\end{pmatrix}\right|
=V_{n-1}(\pi\Delta).
\]
By summing the volumes over all $\Delta_j$, we obtain
\[
V_n(K)=V_{n-1}\bigl(\pi(F-x)\bigr)=V_{n-1}(\pi F).
\]

It follows from symmetry that 
\[
 2V_{n-1}(Q)=2\sum_{u_F(e) > 0} V_{n-1}(\pi F)= 2\sum_{u_F(e) > 0} u_F(e) V_{n-1}(F) =\sum_{F\in\facets(P)}|u_F(e)|V_{n-1}(F)
 =V_n(P)f(e).
\]
Using $f(z)=kf(e)$, we get $kM(Q) = M(P)f(z)$.

We call a nonempty set $S\cap(x+\Z z)= S\cap\{x + tz : t \in \mathbb{Z}\}$ a \emph{string} with step $z$
and call its cardinality the length of the string. 
By convexity each string contains exactly one $a$ with $a-z\notin S$. 
Each line parallel to $e$ contains at most $k$ strings, since $[\Z e:\Z z]=k$. 
Thus $\pi_{\mathbb{R}e} S \subset \operatorname{int}(Q) \cap \pi_{\mathbb{R}e}\Lambda$ implies the total number of starting points
$$I(P)(1 - \alpha_z)= I(P) - \#(S \cap (S + z))=\#\{a \in S : a - z \notin S\}\le k \cdot \#(\pi_{\mathbb{R}e} S) \le kI(Q).$$
Therefore, we obtain
\begin{align*}
f(z)\rho(Q) &= \frac{kM(Q)}{M(P)} \cdot \frac{I(Q)+1}{2M(Q)} = \frac{kI(Q) + k}{2M(P)} \ge \frac{I(P)(1 - \alpha_z) + k}{2M(P)}
\\ & =\frac{(I(P) + 1)(1 - \alpha_z) + (k - 1 + \alpha_z)}{2M(P)}\ge \left(1 - \alpha_z + \frac{k - 1 + \alpha_z}{I(P) + 1}\right)\rho(P).
\end{align*}
This completes the proof.
\end{proof}

In particular, for $0\ne z\in S-S$ and $c>0$, we have $\alpha_z>0$ and
\begin{align}
 1-\alpha_z\geq cf(z)&\quad \Longrightarrow \quad f(z)\rho(P/\mathbb{R}z) \ge \left(1 - \alpha_z + \frac{k - 1 + \alpha_z}{I(P) + 1}\right)\rho(P) > (1 - \alpha_z)\rho(P) \ge cf(z)\rho(P) \notag
 \\ & \quad \Longrightarrow\quad c\rho(P)<\rho(P/\R z).\label{eq:criterion}
\end{align}
For $z\in\Lambda\setminus(S-S)$ we seek $f(z)\leq1$. For $a,b\in\R$, $|a+b|+|a-b|=2\max\{|a|,|b|\}$ and
$|a|+|b|+|a+b|=2\max\{|a|,|b|,|a+b|\}$. Hence
\begin{align}
 \frac{f(v+w)+f(v-w)}{2}&=\E\max\{|U(v)|,|U(w)|\}\leq1 &&(v,w\in P),\label{eq:signs}\\
 f(v)+f(w)+f(v+w)&=2\E\max\{|U(v)|,|U(w)|,|U(v+w)|\}\leq2 &&(v,w,v+w\in P).\label{eq:three}
\end{align}

\begin{lemma}\label{lem:structure}
Let $\mathcal V=\operatorname{vert}(P)$ be the vertex set of $P$.
Consider the following two conditions.
\[
 \textup{(i)}\quad\{v+w,v-w\}\cap\inter(2P)\ne\varnothing \quad(v,w\in\mathcal V),\qquad \textup{(ii)}\quad\mathcal V\subseteq S+S.
\]
Both conditions pass to rational quotients, and \textup{(ii)} implies $\lin S=\R^n$.
If either fails, there exists $z\in\Lambda\setminus(S-S)$ with $f(z)\leq1$ and $\rho(P)\leq\rho(P/\R z)$. 
For such a $z$, equality requires $z$ to be primitive and $f(z)=1$.
\end{lemma}
\begin{proof}
It is clear that condition (i) is equivalent to $\frac{v+w}{2}\in\operatorname{int}(P)$ or $\frac{v-w}{2}\in\operatorname{int}(P)$.
For $\pi=\pi_L$ we have $\operatorname{vert}(\pi P)\subseteq\pi\mathcal V$ and $\pi\inter(tP)\subseteq\inter(t\pi P)$ for $t=1,2$.
For any $\bar{v}, \bar{w} \in \operatorname{vert}(\pi P)$, we get $\bar{v} = \pi v, \bar{w} = \pi w$ ($v, w \in \mathcal{V}$). 
Since $P$ satisfies (i), at least one of $v+w$ and $v-w$ lies in $\operatorname{int}(2P)$. Applying $\pi$, the corresponding vector
$\bar v\pm\bar w=\pi(v\pm w)$ then lies in $\pi(\operatorname{int}(2P))\subseteq \operatorname{int}(2\pi P)$.
Since $P$ satisfies (ii), we may write $v=s_1+s_2$ with $s_1,s_2\in S$; hence
\[
\bar v=\pi s_1+\pi s_2\in \pi S+\pi S\subseteq S_{\pi P}+S_{\pi P}.
\]
Therefore, both conditions pass to $\pi P$. 
Moreover $\lin S\supseteq\lin\mathcal V=\R^n$ under \textup{(ii)}.

If \textup{(ii)} fails, we choose $z\in\mathcal V\setminus(S+S)$.
If \textup{(i)} fails, then $v\pm w\in\partial(2P)$ for some $v,w\in\mathcal V$, and we may choose $z=v\pm w$ with $f(z)\leq1$
by \eqref{eq:signs}. 
In either case, we have $f(z)\leq1$ and $z\notin S+S=S-S$. Thus $\alpha_z=0$. 
For $z=ke$ as in \cref{lem:projection}, \eqref{eq:projection} yields $(1+\frac{k-1}{I(P)+1})\rho(P) \leq f(z)\rho(P/\R z)\leq\rho(P/\R z)$, as desired.
For such a $z$, equality requires $k=1$ and $f(z)=1$. This completes the proof.
\end{proof}

\section{Projections in dimension at least six}\label{sec:cov}

In view of \cref{lem:structure}, we may assume that \textup{(i)} and \textup{(ii)} hold. The following result requires only \textup{(ii)}.

\begin{theorem}\label{thm:high}
Let $P$ be an $n$-dimensional symmetric lattice polytope satisfying \textup{(ii)} of \cref{lem:structure}, where $n\geq6$. Set $k=\min\{n-1,7\}$ and let $c=\frac{8}{9},\frac{19}{20},1$ for $k=5,6,7$, respectively.
Let $h$ minimize $f(z)$ on $S\setminus\{0\}$. 
Then $1-\alpha_z\geq cf(z)$ for $z=h$ or for some $z\in(S-S)\setminus\R h$.
\end{theorem}

\subsection{Second moments}

The \emph{second moment} matrix of a random vector $X\in \mathbb{R}^n$ is defined by
$\Sigma:=\E[XX^T]$, where $X^T$ denotes the transpose of $X$. 
Essentially, it is the expectation of the outer product of the random vector with itself. 
Each $(i,j)$-entry of the matrix is the expected value of the product of the $i$-th and $j$-th components, denoted by $\E[X_iX_j]$.

Let $P,k,c,h$ be as in \cref{thm:high}. By minimality $h$ is primitive, since $h=je$ with $j\in\Z_{\geq2}$ and $e\in\Lambda$ implies $e\in S$. Set $t=f(h)$, $u=ct$ and $\delta=1-c$. We shall prove $1-\alpha_h\geq u$ under the assumption
\begin{equation}\label{cov:overlap}
 \alpha_z>1-cf(z)\qquad(z\in(S-S)\setminus\R h).
\end{equation}
Let $X$ be uniform on $S$ and $\pi=\pi_{\R h}$.
Fix an arbitrary basis of the $(n-1)$-dimensional quotient space $\mathbb{R}^n/\mathbb{R}h$ and represent $\pi X$ as an $(n-1)$-dimensional column vector. Its second moment matrix is the real symmetric $(n-1)\times(n-1)$ matrix
$$\Sigma=\mathbb{E}\big[(\pi X)(\pi X)^T\big]=\frac{1}{I(P)}\sum_{x\in S}(\pi x)(\pi x)^T.$$
For any $0\neq w \in \mathbb{R}^{n-1}$, we have 
$$w^T \Sigma w = \mathbb{E}\big[w^T (\pi X)(\pi X)^T w\big] = \mathbb{E}\big[\langle w, \pi X\rangle^2\big] = \frac{1}{I(P)}\sum_{x \in S} \langle w, \pi x\rangle^2 \ge 0.$$
If $w^T \Sigma w=0$, then $\langle w, \pi x\rangle=0$ for every $x\in S$. This contradicts $\operatorname{span}(\pi S)=\mathbb{R}^{n-1}$.
Therefore, the second moment matrix of $\pi X$ is positive definite.

Since $\Sigma$ is a symmetric and positive definite, it admits an orthogonal diagonalization
$\Sigma=Q\operatorname{diag}(\mu_1,\dots,\mu_{n-1})Q^T$ 
with eigenvalues $\mu_i>0$. Hence the symmetric positive definite inverse square root is given by
\[
\Sigma^{-1/2}:=Q\operatorname{diag}(\mu_1^{-1/2},\dots,\mu_{n-1}^{-1/2})Q^T,
\qquad
\Sigma^{-1/2}\Sigma\Sigma^{-1/2}=\mathrm{Id}_{n-1}.
\]
Applying the linear change of coordinates $y\mapsto \Sigma^{-1/2}y$ on the quotient space, we find that the second-moment matrix in the new coordinates becomes
\[
\mathbb{E}\big[(\Sigma^{-1/2}\pi X)(\Sigma^{-1/2}\pi X)^T\big]
=\Sigma^{-1/2}\,\mathbb{E}\big[(\pi X)(\pi X)^T\big]\,(\Sigma^{-1/2})^T
=\Sigma^{-1/2}\Sigma\Sigma^{-1/2}
=\mathrm{Id}_{n-1}.
\]

Let $\mathcal C$ denote the set of strings with step $h$. 
Then $S=\bigsqcup_{C\in\mathcal C}C$, and each line parallel to $h$ that intersects $S$ corresponds to exactly one string $C\in\mathcal C$.
For $C\in\mathcal C$ set $i_C=\#C$. Then $\sum_{C \in \mathcal{C}} i_C = I(P)$.
Set $p_C=\pi x$ for $x\in C$ and $d_C=\|p_C\|^2$.
The mean of $\frac{1}{i_C}$ with weights $\frac{i_C}{I(P)}$ is
$$\sum_{C \in \mathcal{C}} \frac{i_C}{I(P)} \cdot \frac{1}{i_C} = \sum_{C \in \mathcal{C}} \frac{1}{I(P)} = \frac{\#\mathcal{C}}{I(P)}=\frac{\#\{a \in S : a - h \notin S\}}{I(P)}=\frac{I(P) - \#(S \cap (S + h))}{I(P)}=1 - \alpha_h.$$
Since $X$ is uniformly distributed on $S$, and since all $i_C$ points of a given string $C$ satisfy $\|\pi x\|^2=\|p_C\|^2=d_C$,
we have
\[
\mathbb{E}\|\pi X\|^2
=\frac{1}{I(P)}\sum_{x\in S}\|\pi x\|^2
=\frac{1}{I(P)}\sum_{C\in\mathcal C}\sum_{x\in C}\|p_C\|^2
=\frac{1}{I(P)}\sum_{C\in\mathcal C}i_Cd_C
=\sum_{C\in\mathcal C}\frac{i_C}{I(P)}d_C.
\]
Since $\Vert{}v\Vert{}^2 = v^T v = \operatorname{tr}(v^T v) = \operatorname{tr}(v v^T)$ for any $v \in \mathbb{R}^{n-1}$, 
we obtain 
$$\mathbb{E}\Vert{}\pi X\Vert{}^2 = \mathbb{E}\big[\operatorname{tr}\big((\pi X)(\pi X)^T\big)\big] = \operatorname{tr}\Big(\mathbb{E}\big[(\pi X)(\pi X)^T\big]\Big) = \operatorname{tr}(\mathrm{Id}_{n-1}) = n - 1.$$
Therefore, the mean of $d_C$ with the same weights is $n-1$. 

Thus it suffices to bound $d_C$ from above by an affine function of $\frac{1}{i_C}$. 
More precisely, we seek $\lambda>0$ such that
\begin{equation}\label{cov:target}
 d_C\leq k+\lambda\left(\frac{1}{i_C}-u\right)\qquad(C\in\mathcal C).
\end{equation}
It follows that 
\[
 k\leq n-1=\E\|\pi X\|^2=\frac{1}{I(P)}\sum_{C\in\mathcal C}i_Cd_C \leq k+\lambda\left(\frac{\#\mathcal C}{I(P)}-u\right)=k+\lambda(1-\alpha_h-u).
\]
Then we get $1 - \alpha_h \ge u$.

For $z\in S-S$ set $Y_z=\frac{\ind_S(X-z)-\ind_S(X+z)}{\alpha_z}$, where $\ind_S$ denotes the indicator of $S$.
For $X\in S$, the condition $\mathbf{1}_S(X-z)=1$ is equivalent to $X\in S\cap(S+z)$, while $\mathbf{1}_S(X+z)=1$ is equivalent to $X\in S\cap(S-z)$.
The map $x\mapsto x+z$ is a bijection from $S\cap(S-z)$ to $S\cap(S+z)$; hence
\[
\#\bigl(S\cap(S-z)\bigr)=\#\bigl(S\cap(S+z)\bigr)=I(P)\alpha_z.
\]
For $y,z\in S-S$ and any real function $Y$ of $X$ we have
\begin{equation}\label{cov:moments}
 \E((\pi X)Y_z)=\pi z,\qquad
 \|\E((\pi X)Y)\|^2\leq\E Y^2,\qquad
 \E(Y_yY_z)\leq\frac{2}{\max\{\alpha_y,\alpha_z\}}.
\end{equation}
Indeed, 
\begin{align*}
I(P)\alpha_z\,\mathbb{E}((\pi X)Y_z) &= \sum_{x \in S} (\pi x)\big(\mathbf{1}_S(x - z) - \mathbf{1}_S(x + z)\big) = \sum_{x \in S} (\pi x)\mathbf{1}_S(x - z) - \sum_{x \in S} (\pi x)\mathbf{1}_S(x + z)
\\ &= \sum_{u \in S \cap (S+z)} \pi u -\sum_{x \in S \cap (S-z)} \pi x
= \sum_{x \in S \cap (S-z)} \pi(x + z)-\sum_{x \in S \cap (S-z)} \pi x
\\ & =I(P)\alpha_z\pi z.
\end{align*}
For $\mathbb{E}((\pi X)Y) \in \mathbb{R}^{n-1}$, if $\mathbb{E}((\pi X)Y)=0$, then the inequality $0\le \mathbb{E}Y^2$ clearly holds. If $\mathbb{E}((\pi X)Y)\neq 0$, we may take $w := \dfrac{\mathbb{E}((\pi X)Y)}{\Vert{}\mathbb{E}((\pi X)Y)\Vert{}}$.
Then we have 
$$\Vert{}\mathbb{E}((\pi X)Y)\Vert{}^2 = \langle \mathbb{E}((\pi X)Y), w \rangle^2 = \left(\mathbb{E}\big(\langle \pi X, w \rangle \cdot Y\big)\right)^2\le \big(\mathbb{E}\langle \pi X, w \rangle^2\big)\big(\mathbb{E} Y^2\big)=\mathbb{E} Y^2.$$
The above formula follows by Cauchy--Schwarz and 
$$\mathbb{E}\langle \pi X, w \rangle^2 = \mathbb{E}\big(w^T(\pi X)(\pi X)^T w\big) = w^T\,\mathbb{E}\big((\pi X)(\pi X)^T\big)\,w = w^T\,\mathrm{Id}\,w = \Vert{}w\Vert{}^2 = 1$$
for every unit vector $w$.
For any $y, z \in S - S$, we get 
$$Y_y Y_z \le \frac{1}{\alpha_y\alpha_z}\Big(\mathbf{1}_S(X-y)\mathbf{1}_S(X-z) + \mathbf{1}_S(X+y)\mathbf{1}_S(X+z)\Big).$$
Form 
$$\mathbb{E}[\mathbf{1}_S(X-y)] = \frac{\#(S\cap(S+y))}{I(P)} = \alpha_y, \qquad \mathbb{E}[\mathbf{1}_S(X+y)] = \frac{\#(S\cap(S-y))}{I(P)} = \alpha_y,$$
(similarly for $\alpha_z$) we obtain
$$\mathbb{E}[\mathbf{1}_S(X-y)\mathbf{1}_S(X-z)] \le \min\{\alpha_y, \alpha_z\}, \qquad \mathbb{E}[\mathbf{1}_S(X+y)\mathbf{1}_S(X+z)] \le \min\{\alpha_y, \alpha_z\}.$$
It follows that 
$$\mathbb{E}(Y_y Y_z) \le \frac{2\min\{\alpha_y, \alpha_z\}}{\alpha_y \alpha_z} = \frac{2}{\max\{\alpha_y, \alpha_z\}}.$$
In particular 
\begin{align}\label{Equation33Cor}
\alpha_z\|\pi z\|^2=\alpha_z\left\| \E((\pi X)Y_z)\right\|^2\le \alpha_z\mathbb{E}(Y_z^2) \le \alpha_z\dfrac{2}{\max\{\alpha_z, \alpha_z\}}\leq2.
\end{align}

Let $C\in\mathcal C$ with $p_C\ne0$. For each $z\in C$, we have
$z=z-0\in S-S$ and $\pi z=p_C\ne0$.
By \eqref{cov:overlap} and \eqref{Equation33Cor}, we obtain
\[
 \alpha_z>1-cf(z),\qquad d_C=\|\pi z\|^2\leq\frac{2}{\alpha_z}.
\]
Thus an upper bound for $f(z)$ yields a lower bound for $\alpha_z$.
Let $x$ and $y$ be the endpoints of $C$. For each facet $F$, we have
\[
 \left|U\left(\frac{x+y}{2}\right)\right| +\left|U\left(\frac{x-y}{2}\right)\right|
 =\max\{|U(x)|,|U(y)|\}<1.
\]
Since $x-y$ is an integral multiple of $h$, this identity yields an upper bound
for $\left|U\left(\frac{x+y}{2}\right)\right|$ in terms of the length of $C$ and $|U(h)|$.
If the length is odd, the midpoint belongs to $C$.
If the length is even, we shall use the two middle points of $C$ instead.

Let $m=\max\{i_C:C\in\mathcal C,\ p_C\ne0\}$. If $C$ has length $i$
and midpoint $a$, then $a\pm\frac{i-1}{2}h\in S$. Hence
$$\left\vert{}U(a) \pm \frac{i-1}{2}U(h)\right\vert{} = \left\vert{}U\!\left(a \pm \frac{i-1}{2}h\right)\right\vert{} < 1.$$
Therefore, 
\begin{equation}\label{cov:endpoints}
 2|U(a)|<2-(i-1)H,\qquad H=|U(h)|,\qquad (i-1)t<2.
\end{equation}
The last inequality follows from $2\vert{}U(a)\vert{} \ge 0$, $(i-1)H < 2$, and $\mathbb{E}H = \mathbb{E}\vert{}U(h)\vert{} = f(h) = t$.
By taking expectations directly in $2\vert U(a)\vert < 2-(i-1)H$, we also have $2f(a) < 2-(i-1)t$.
If a string not contained in $\R h$ contains $2j+1$ consecutive points, their midpoint $z$ belongs to $S\setminus\{0\}$. 
Thus $t = f(h)\leq f(z)<1-jt$ follows by \eqref{cov:endpoints} with $i=2j+1$.
A string of length $m$ contains $2j+1$ consecutive points with $j=\lfloor\frac{m-1}{2}\rfloor$.
Hence $m\leq2(j+1)<\frac{2}{t}$. 
In particular, $m\leq4$ for $t\geq\frac{2}{5}$. 
For $t\geq\frac{1}{2}$ we have $m\leq3$.
In this case, if $m \ge 3$, we may take $j = 1$, $2j+1 = 3$. Then we have
$t < 1 - t \iff 2t < 1 \iff t < \frac{1}{2}$. 
This contradicts $t\ge \frac{1}{2}$.
Thus for $t\geq\frac{1}{2}$, we have $m\leq2$.

For a string of length one, \eqref{cov:endpoints} yields only $f(a)<1$.
By \eqref{cov:overlap}, we get $\alpha_a > 1 - c = \delta$ and $d_C < \dfrac{2}{\delta}$ for $\delta\neq0$.
Note that we only have $\alpha_a > 0$ when $k = 7$ ($\delta = 0$).
We therefore estimate the radius $\max_{x \in P} \Vert{}\pi x\Vert{}$ of $\pi P$ directly. 
This is because $d_C = \Vert{}p_C\Vert{}^2 \le \max_{x \in P} \Vert{}\pi x\Vert{}^2$.
For $t\geq\frac{2}{5}$ we shall use a bound for $d_C$, and for $t<\frac{2}{5}$ a bound for $ud_C$.

\begin{lemma}\label{cov:radius}
Set $p=\frac{2c}{5}$, $r=\min\{1,\frac{u}{p}\}$ and $R=16-40\delta$. Under \eqref{cov:overlap} we have
\[
 r\|\pi x\|^2\leq R\leq2k+2\qquad(x\in P).
\]
\end{lemma}
\begin{proof}
For $k=5,6,7$ we have $R=\frac{104}{9},14,16$, respectively. Thus $R\leq2k+2$. 
The polytope $P$ is the convex hull of its vertex set $\mathcal V$, i.e., every $x\in P$ can be written as a convex combination
\[
x=\sum_j \lambda_j v_j,\qquad\lambda_j\ge 0,\quad \sum_j\lambda_j=1,\quad v_j\in\mathcal V.
\]
By the linearity of the projection $\pi$ and the triangle inequality for the Euclidean norm,
\[
\lVert \pi x\rVert
=\left\lVert\sum_j\lambda_j\pi v_j\right\rVert\le \sum_j\lambda_j\lVert\pi v_j\rVert\le \max_{w\in\mathcal V}\lVert\pi w\rVert.
\]
Therefore, the maximum of $\lVert\pi x\rVert$ (and hence of $\lVert\pi x\rVert^2$) over $P$ is attained at some vertex $v\in\mathcal V$. It therefore suffices to prove $r\lVert\pi v\rVert^2\le R$ for this vertex $v$; the inequality then holds for all $x\in P$.
By \textup{(ii)} in \cref{lem:structure} we have $v=a+b$ with $a,b\in S$ and $f(a)\leq f(b)$.
Since $\pi v\in\partial(\pi P)$ and $\pi S\subset\inter(\pi P)$, we have $\pi a \neq 0$ and $\pi b \neq 0$.
Thus \eqref{cov:overlap} applies to $a,b$ and $v$, since $S+S=S-S$ and $0\in S$.
We obtain
$$\alpha_a > 1 - cf(a),\qquad \alpha_b > 1 - cf(b),\qquad\alpha_v > 1 - cf(v).$$
Set $\beta=\frac{\alpha_v}{r}$. 
Since $f(v)\leq1$ and $r\leq1$, we have $\alpha_v > 1 - c \cdot 1 = \delta \ge 0$ and $\beta>\delta$. 
If $\beta\geq\frac{2}{R}$, then $r\|\pi v\|^2\leq\frac{2}{\beta}\leq R$ by \eqref{Equation33Cor}.
We may therefore assume
\[\delta<\beta<\frac{2}{R}=\frac{1}{8-20\delta}\leq\frac{1}{8}+\frac{\delta}{2},
\]
where the last inequality follows from $0\leq\delta\leq\frac{1}{9}$.

We now use the overlaps in the directions $a,b$.
From \eqref{eq:three}, we have $f(a) + f(b) + f(v) \le 2$, i.e., $c(f(a) + f(b)) \le 2c - cf(v) = 2 - 2\delta - cf(v)$.
By $cf(v)>1-\alpha_v=1-r\beta$, we get 
\[
 2cf(a)\leq c(f(a)+f(b))<1-2\delta+r\beta.
\]
Since $r\leq1$, we obtain
$$(1 - cf(a)) + (1 - cf(b)) = 2 - c(f(a) + f(b)) > 2 - (1 - 2\delta + r\beta) = 1 + 2\delta - r\beta \ge M:=1+2\delta-\beta.$$
We seek lower bounds $rA,rB$ for $\alpha_a,\alpha_b$ with $A+B=M$. Set
\[
A=\min\{1-p,1-cf(a)\},\qquad B=M-A.
\]
By $p = \frac{2(1-\delta)}{5}$ and $\beta < \frac{1}{8} + \frac{\delta}{2}$, we have 
$$M = 1 + 2\delta - \beta > 1 + 2\delta - \left(\frac{1}{8} + \frac{\delta}{2}\right) = \frac{7}{8} + \frac{3}{2}\delta> 1-p.$$
Since $1-p<M\leq1+\delta\leq2(1-p)$ and $1-cf(a)\geq\frac{M}{2}$, we have $0<B\leq A\leq1-p$. 
Here $B\leq A$; it suffices to verify $A\ge \frac{M}{2}$. This is immediate from the condition.
Moreover $cf(a)\geq cf(h)=u\geq rp$ and $r\leq1$, so $cf(a)\geq r\max\{p,cf(a)\}=r(1-A)$. 
It follows that
\begin{small}
\begin{align*}
 & \alpha_a>1-cf(a)\ge A\geq rA,\\
 & \alpha_b>1-cf(b)>1 - (1 - 2\delta + r\beta - cf(a)) = 2\delta - r\beta + cf(a)\ge 2r\delta - r\beta + r(1 - A) \geq r(M - A) =rB.
\end{align*}
\end{small}

By \eqref{cov:moments}, $\E((\pi X)(Y_a+Y_b))=\pi a+\pi b=\pi v=\E((\pi X)Y_v)$.
Thus we may replace $Y_v$ by any convex combination of $Y_a+Y_b$ and $Y_v$. 
For $0\leq s\leq1$ we obtain
\begin{align*}
 r\|\pi v\|^2=r \Vert{}\mathbb{E}((\pi X)((1-s)(Y_a+Y_b)+sY_v))\Vert{}^2
 &\leq r\E\big((1-s)(Y_a+Y_b)+sY_v\big)^2\\
 &\leq(1-s)\left(\frac{6-2s}{A}+\frac{2+2s}{B}\right)+\frac{2s^2}{\beta},
\end{align*}
since $r\E(Y_aY_z)\leq\frac{2}{A}$ for $z=a,b,v$; $r\E(Y_bY_z)\leq\frac{2}{B}$ for $z=b,v$; and $r\mathbb{E}(Y_v^2) \le \frac{2r}{\alpha_v} = \frac{2}{\beta}$.
We compare the expression in parentheses with its value at $A=B=\frac{M}{2}$. Indeed,
\[
 \frac{6-2s}{A}+\frac{2+2s}{B}-\frac{16}{M}= \frac{(6 - 2s)BM + (2 + 2s)AM - 16AB}{ABM}=\frac{2(2A-M)(4A-(3-s)M)}{ABM}.
\]
Since $\frac{M}{2}\leq A\leq1-p$, it suffices to choose $s$ such that
\begin{equation}\label{cov:weight}
 (3-s)M\geq4(1-p),\qquad \frac{16(1-s)}{M}+\frac{2s^2}{\beta}\leq R.
\end{equation}
This is because $ABM > 0$, $2A - M \ge 0$, and $(3 - s)M \ge 4(1 - p) \ge 4A$. Thus $\frac{6 - 2s}{A} + \frac{2 + 2s}{B} \le \frac{16}{M}$.
From \eqref{cov:weight}, we have $r\Vert{}\pi v\Vert{}^2 \le \frac{16(1 - s)}{M} + \frac{2s^2}{\beta} \le R$.

The first inequality imposes an upper bound on $s$. We therefore seek a small value of $s$ satisfying the second. 
For $s\geq\beta$ we have $M-(1-s)= (1 + 2\delta - \beta) - 1 + s=s-\beta+2\delta\geq0$. 
Since $1 - s=M - (s - \beta + 2\delta)$ and $M < 1 + \delta \le 1 + \frac{1}{9} = \frac{10}{9}$, we obtain
\begin{align*}
 \frac{5\beta}{2}\left(\frac{16(1-s)}{M}+\frac{2s^2}{\beta}-R\right) &=5s^2+100\beta\delta-\frac{40\beta}{M}(s-\beta+2\delta)\\
 &\leq (5s-6\beta)(s-6\beta)+28\beta\delta.
\end{align*}
Since $\frac{5\beta}{2}>0$, we need to choose $s\ge\beta$ so that the final expression is non-positive.
For fixed $\beta$, the last expression is affine in $\delta$ and quadratic in $s$. 
At the endpoints $\delta=0,\beta$ of the interval $[0,\beta]$, its smaller roots in $s$ are $\frac{6}{5}\beta$ and
$\frac{16}{5}\beta$, respectively. 
Linear interpolation between the two roots leads to
\[
 s=\frac{6}{5}\beta + \frac{\frac{16}{5}\beta - \frac{6}{5}\beta}{\beta - 0}\,\delta =\frac{6}{5}\beta+2\delta,\qquad (5s-6\beta)(s-6\beta)+28\beta\delta=20\delta(\delta-\beta)\leq0.
\]
It remains to verify the first inequality in \eqref{cov:weight}.
By $\beta\leq\frac{1}{8}+\frac{\delta}{2}$ we have 
$s= \frac{6}{5}\beta + 2\delta\leq\frac{3}{20}+\frac{13}{5}\delta<1$ and $M= 1 + 2\delta - \beta \geq\frac{7}{8}+\frac{3}{2}\delta$. 
Thus for $0\leq\delta\leq\frac{1}{9}$, 
$$(3-s)M-4(1-p)\ge \left(\frac{57}{20} - \frac{13}{5}\delta\right)\left(\frac{7}{8} + \frac{3}{2}\delta\right) -4\left(1-\frac{2(1-\delta)}{5}\right) 
=\frac{3}{32}+\frac{\delta}{10}(4-39\delta)>0.$$
This completes the proof.
\end{proof}

For strings of even length we shall use the two middle points together.
The following estimate does not require \eqref{cov:overlap}.
Recall that $i_C=\#C$, $p_C=\pi x$ for $x\in C$, and $d_C=\|p_C\|^2$.
Set $K=4-\frac{2}{m}$, where $m = \max\{i_D : D \in \mathcal{C},\ p_D \neq 0\}$.
That is, $m$ is the maximum length of any string not lying on the line $\mathbb{R}h$.

\begin{lemma}\label{cov:pair}
If $y,y+h\in C$ and $p_C\ne0$, then $(\alpha_y+\alpha_{y+h})d_C\leq K$.
\end{lemma}
\begin{proof}
Because $h\neq 0$, $y$ and $y+h$ are distinct points of the string $C$, so $m\ge i_C\ge 2$. Thus immediately
$K=4-\frac{2}{m}\ge 3>2$.
For $A,B\in\mathcal C$ let $j_{AB}$ count the pairs $(a,b)\in A\times B$ with $b-a\in\{y,y+h\}$. 
Set $w_A=\frac{1}{i_A}$ if $p_A\ne0$ and $w_A=0$ otherwise. 
Fix $a\in A$. If $b-a\in\{y,y+h\}$, then $b$ must be either $a+y$ or $a+y+h$; 
hence at most two candidate points lie in $B$. Summing over all $i_A$ points of $A$ yields $j_{AB}\le 2i_A$.
Similarly, $j_{AB}\le 2i_B$. Thus $j_{AB} \le 2\min\{i_A, i_B\}$.
We next prove that $j_{AB}(w_A+w_B)\le K$ by considering three cases.
Case 1: At least one string lies on $\mathbb{R}h$ (i.e., $p_A=0$ or $p_B=0$). If $p_A=p_B=0$, then $0\le K$.
If $p_A = 0$ and $p_B \neq 0$, then $w_A = 0$, $w_B = \dfrac{1}{i_B}$, and 
$$j_{AB}(w_A + w_B) = j_{AB} \cdot \frac{1}{i_B} \le 2i_B \cdot \frac{1}{i_B} = 2<K.$$
The analogous statement holds for $p_A\neq 0$ and $p_B=0$.
Case 2: Neither of the two strings lies in $\mathbb{R}h$, and their lengths are unequal ($i_A\neq i_B$).
By symmetry, we may assume that $i_A<i_B$. Thus $i_A \le i_B - 1$ and $1 \le i_A < i_B \le m$.
Therefore, we obtain
$$j_{AB}(w_A + w_B) \le 2i_A\left(\frac{1}{i_A} + \frac{1}{i_B}\right) = 2 + 2\frac{i_A}{i_B}
\le 2 + 2\frac{i_B - 1}{i_B}\le 2+2\left(1-\frac{1}{m}\right)=K.$$
Case 3: Neither string lies on $\mathbb{R}h$, and both have the same length ($i_A=i_B$).
It is clear that $j_{AB} = \#\big((A + y) \cap B\big) + \#\big((A + y + h) \cap B\big)$.
Since $\# (A + y)=\#(A + y + h)=\#B=i_A$, we have
$$\#\big((A + y) \cap B\big) = i_A \iff A + y = B, \qquad \#\big((A + y + h) \cap B\big) = i_A \iff A + y + h = B.$$
Let $A\subset\mathbb{R}^n$ be any finite nonempty point set, with barycenter $\bar a=\frac{1}{\#A}\sum_{a\in A}a$.
The barycenter of $A+v$ is $\bar a+v$. If $A+v_1=B=A+v_2$, then comparing barycenters yields $\bar a+v_1=\bar a+v_2$,
hence $v_1=v_2$. Since $v_1=y$ and $v_2=y+h$ are distinct for $h\ne0$, the equalities $A+y=B$ and $A+y+h=B$ cannot both hold.
Therefore, we have $j_{AB} \le i_A + (i_A - 1) = 2i_A - 1$.
Furthermore, we get
$$j_{AB}(w_A + w_B) = j_{AB}\left(\frac{1}{i_A} + \frac{1}{i_A}\right) \le (2i_A - 1) \cdot \frac{2}{i_A} = 4 - \frac{2}{i_A} \le 4 - \frac{2}{m} = K.$$

Set $b_A=\sum_{B\in\mathcal C}(j_{BA}-j_{AB})$ and $J=\sum_{A,B\in\mathcal C}j_{AB}=I(P)(\alpha_y+\alpha_{y+h})$.
It follows from $0\in S$ that $J\ge 2$. 
If $j_{AB}>0$, then there exists at least one pair $(a,b)\in A\times B$ such that either $b-a=y$ or $b-a=y+h$. 
Applying the linear projection $\pi=\pi_{\mathbb{R}h}$ to both sides, we obtain on the left-hand side
$\pi(b-a)=\pi b-\pi a=p_B-p_A$. 
On the right-hand side, since both $y$ and $y+h$ lie in the string $C$, their projections are both $p_C$. 
Hence $p_B-p_A=p_C$.
Since $h$ is primitive, the preimage $\pi^{-1}(p_A)$ of any point $p_A$ in the quotient space is a line parallel to $h$.
Thus $p_A$ determines $A$.
Each row and column of $(j_{AB})$ has at most one nonzero entry.
Fix a row (i.e., fix $A$). If $j_{AB}>0$, then necessarily $p_B=p_A+p_C$. Since $p_B$ uniquely determines $B$, there is at most one $B$ in this row for which $j_{AB}>0$. The case of a fixed column (i.e., fixed $B$) is analogous.
For $Y=w_A b_A$ on $A$ we have
\begin{align*}
I(P)\mathbb{E}((\pi X)Y) &= \sum_{x\in S} (\pi x)Y(x) = \sum_{A\in\mathcal{C}} \sum_{x\in A} p_A (w_A b_A) = \sum_{A\in\mathcal{C}} (i_A w_A) b_A p_A= \sum_{A\in\mathcal C}b_Ap_A
\\ & = \sum_{A,B\in\mathcal{C}} j_{BA} p_A - \sum_{A,B\in\mathcal{C}} j_{AB} p_A = \sum_{A,B\in\mathcal{C}} j_{AB} p_B - \sum_{A,B\in\mathcal{C}} j_{AB} p_A 
\\ & = \sum_{A,B\in\mathcal{C}} j_{AB}(p_B - p_A)= \left(\sum_{A,B\in\mathcal{C}} j_{AB}\right) p_C = J\cdot p_C.
\end{align*}
By \eqref{cov:moments} and $(a-b)^2\leq a^2+b^2$ for $a,b\geq0$, we obtain
\begin{align*}
J^2 d_C & =J^2 \Vert{}p_C\Vert{}^2 = \Vert{}Jp_C\Vert{}^2 = \Vert{}I(P)\mathbb{E}((\pi X)Y)\Vert{}^2 \le I(P)^2 \mathbb{E}Y^2
= I(P) \sum_{x\in S} Y(x)^2
\\ & = I(P)\sum_{A\in\mathcal{C}} i_A (w_A b_A)^2 = I(P)\sum_{A\in\mathcal{C}} (i_A w_A^2) b_A^2 = I(P)\sum_{A\in\mathcal{C}} w_A b_A^2
\\ & = I(P)\sum_{A\in\mathcal{C}} w_A \left(\sum_{B\in\mathcal C}j_{BA}-\sum_{B\in\mathcal C}j_{AB}\right)^2 
\le I(P)\sum_{A\in\mathcal{C}} w_A \left( \left(\sum_{B\in\mathcal{C}} j_{BA}\right)^2 + \left(\sum_{B\in\mathcal{C}} j_{AB}\right)^2 \right)
\\ & =I(P)\sum_{A\in\mathcal{C}} w_A \left( \sum_{B\in\mathcal{C}} j_{BA}^2 + \sum_{B\in\mathcal{C}} j_{AB}^2 \right)
= I(P)\left(\sum_{A,B\in\mathcal{C}} w_B j_{AB}^2 + \sum_{A,B\in\mathcal{C}} w_A j_{AB}^2 \right)
\\ & = I(P) \sum_{A,B\in\mathcal{C}} (w_A + w_B) j_{AB}^2 \le I(P) \sum_{A,B\in\mathcal{C}} Kj_{AB} =I(P)KJ.
\end{align*}
Therefore, we have $\frac{J}{I(P)} d_C\le K$.
Since $J=I(P)(\alpha_y+\alpha_{y+h})$, we obtain $(\alpha_y + \alpha_{y+h}) d_C \le K$.
This completes the proof.
\end{proof}

\subsection{The lengths of the strings}

\begin{proof}[Proof of \cref{thm:high}]
If \eqref{cov:overlap} fails, the corresponding $z\in(S-S)\setminus\R h$ satisfies $1-\alpha_z\geq cf(z)$.
Therefore, we may assume \eqref{cov:overlap}. It suffices to find a positive number $\lambda$, independent of $C$, such that \eqref{cov:target} holds for every $C\in\mathcal C$. Here $\mathcal C$ is the set of strings with step $h$.

For the three pairs $(k,\delta)$, namely $(5,\frac{1}{9})$, $(6,\frac{1}{20})$ and $(7,0)$, we have
\begin{equation}\label{cov:parameters}
 2(k+2)\delta\leq7-k\leq3(k+1)\delta.
\end{equation}
Let $C$ have length $i$ and midpoint $a$. If $C$ lies on $\R h$, then $p_C=0$ and $d_C=0$. Moreover, this string is symmetric and contains $0$, so its length is odd.
We first estimate $d_C$ for $p_C\ne0$.

If $i$ is odd, then $a\in S$ and $\pi a=p_C\ne0$. By \eqref{cov:endpoints}, we have $f(a)<1-\frac{i-1}{2}t$. Hence by \eqref{cov:overlap},
\[
 \alpha_a>1-cf(a)>1-c\left(1-\frac{i-1}{2}t\right) =\delta+\frac{i-1}{2}u.
\]
For $i\geq3$, it follows from \eqref{Equation33Cor} that
\[
 d_C=\|\pi a\|^2\leq\frac{2}{\alpha_a} \leq\frac{4}{(i-1)u+2\delta}.
\]

If $i$ is even, the two middle points of $C$ are $y=a-\frac{1}{2}h$ and $y+h=a+\frac{1}{2}h$. Thus
\[
 |U(y)|+|U(y+h)|= \left|U(a)-\frac{1}{2}U(h)\right|+\left|U(a)+\frac{1}{2}U(h)\right| =\max\{2|U(a)|,H\},
\]
where $H=|U(h)|$. By \eqref{cov:endpoints}, we have $2|U(a)|<2-(i-1)H$.
To estimate the maximum, we also need an upper bound for $H$.
For $i=2$ we have $H<1$ since $h\in S$, so $H<2-H$.
If $i<m$, then $iH\leq(m-1)H<2$ by \eqref{cov:endpoints} for a string of length $m$. Thus $H<2-(i-1)H$ in both cases.
For $i=m\geq4$, we have $H<2-(i-2)H$ since $(m-1)H<2$. Consequently,
\[
 |U(y)|+|U(y+h)|\leq2-\ell H,\qquad
 \ell=\begin{cases}i-1,&i=2\text{ or }i<m,\\ i-2,&i=m\geq4.\end{cases}
\]
By taking expectations, we get $f(y)+f(y+h)\leq2-\ell t$. Since $\pi y=\pi(y+h)=p_C\ne0$, it follows from \eqref{cov:overlap} that
\[
 \alpha_y+\alpha_{y+h}>2-c(f(y)+f(y+h))\geq2\delta+\ell u.
\]
By \cref{cov:pair}, we obtain $d_C\leq\frac{K}{2\delta+\ell u}$, where $K=4-\frac{2}{m}$.

Set $x=\frac{\delta}{u}$. For even $i<m$ we use $K\leq4$, and for $i=m$ we have $iK=4i-2$.
Together with the estimate for odd $i$, this yields
\begin{equation}\label{cov:strings}
 iu d_C\leq
 \begin{dcases}
 \frac{2K}{1+2x},&i=2,\\
 \frac{4i}{i-1+2x},&i\geq3\text{ odd or }4\leq i<m,\\
 \frac{4i-2}{i-2+2x},&i=m\geq4\text{ even}.
 \end{dcases}
\end{equation}
For $i=1$ we shall use \cref{cov:radius}. We now determine $\lambda$ in \eqref{cov:target} according to the value of $t$.

\textbf{Case $t<\frac{2}{5}$.}
Set $D=\lambda u$. We determine $\lambda$ by finding $D$.
Since $u>0$, we have
\[
 d_C\leq k+\lambda\left(\frac{1}{i}-u\right)
 \ \Longleftrightarrow\ iu d_C\leq kiu+\lambda u(1-iu)=D+(k-D)iu.
\]
In this case $u<p=\frac{2c}{5}$ and $r=\frac{u}{p}$. By \cref{cov:radius} we have $ud_C\leq pR$.

Suppose first that $k=5,6$. Set $D=pR$ and $b=k-D$. Then $4<D<k$ (see the table below).
For $i=1$ we obtain $ud_C\leq D<D+bu$. For $i=2$, since $m<\frac{2}{t}$ (see \eqref{cov:endpoints}) and $u=ct\leq t$, we have
\[
 K=4-\frac{2}{m}<4-t\leq4-u,\qquad 2ud_C\leq\frac{2K}{1+2x}<\frac{8-2u}{1+2x}.
\]
Thus it suffices to show that $(D+2bu)(1+2x)+2u\geq8$.

For $i\geq3$, we write the last two fractions in \eqref{cov:strings} as
\[
 \frac{4i}{i-1+2x}=4+\frac{4(1-2x)}{i-1+2x},\qquad\frac{4i-2}{i-2+2x}=4+\frac{6-8x}{i-2+2x}.
\]
If the numerators of the fractions on the right-hand sides of the above two equations are nonpositive, then the required bound follows from $D>4$.
Otherwise, the first expression is at most its value $\frac{6}{1+x}$ at $i=3$, and the second is at most its value $\frac{7}{1+x}$ at $i=4$.
Hence, for $j=\min\{i,4\}$, we have
\[
 iu d_C\leq\max\left\{4,\frac{j+3}{1+x}\right\},\qquad D+biu\geq D+bju.
\]
It remains to prove $(D+bju)(1+x)\geq j+3$ for $j=3,4$.

Since $ux=\delta$, by the arithmetic--geometric mean inequality (i.e., $A + B \ge 2\sqrt{AB}$) we obtain
\begin{align*}
(D+2bu)(1+2x)+2u&=D+4b\delta+2Dx+2(b+1)u\geq D+4b\delta+4\sqrt{D(b+1)\delta},\\
(D+bju)(1+x)&=D+bj\delta+Dx+bju\geq D+bj\delta+2\sqrt{Dbj\delta}=(\sqrt D+\sqrt{bj\delta})^2.
\end{align*}
For $k=5,6$ we substitute $p=\frac{2}{5}(1-\delta)$ and $R=16-40\delta$ in $D=pR$.
The last three columns of the following table contain the lower bounds needed for $i=2$ and $j=4$.
For example, when $k=5$, we have $D=\frac{16}{45}\cdot\frac{104}{9}=\frac{1664}{405}$ and
\[
 D+4b\delta=\frac{16420}{3645}\geq\frac{9}{2},\qquad
 16Db\delta=\frac{16\cdot1664\cdot361}{9\cdot405^2}\geq\frac{25}{4}.
\]
The other entries follow in the same way.
\[
 \begin{array}{c*{5}{>{\displaystyle}c}}
 \toprule
 k&D&b&D+4b\delta&4\sqrt{Db\delta}&4\sqrt{D(b+1)\delta}\\
 \midrule
 5&\frac{1664}{405}&\frac{361}{405}&\geq\frac{9}{2}&\geq\frac{5}{2}&\geq\frac{7}{2}\\
 \addlinespace
 6&\frac{133}{25}&\frac{17}{25}&\geq\frac{27}{5}&\geq\frac{8}{5}&\geq\frac{13}{5}\\
 \bottomrule
 \end{array}
\]
Thus $D+4b\delta+4\sqrt{D(b+1)\delta}\geq8$ and
\[
 (\sqrt D+\sqrt{4b\delta})^2=D+4b\delta+4\sqrt{Db\delta}\geq7.
\]
These are the required inequalities for $i=2$ and $j=4$, respectively.
For $j=3$, the function $g(j)=(\sqrt D+\sqrt{bj\delta})^2-j-3$ is concave on $[0,4]$.
Since $g(0)=D-3>0$ and $g(4)\geq0$, we have $g(3)\geq\frac{1}{4}g(0)+\frac{3}{4}g(4)>0$.

Suppose now that $k=7$. Then $x=0$, $u=t$ and $pR=\frac{32}{5}$.
If $m\leq4$, then $2K\leq7$. The last two fractions in \eqref{cov:strings} are at most $6$ and $7$, respectively.
Thus $iu d_C\leq7$ for every $C$ and we may take $D=7$.

If $m\geq5$, we take $D=8$. We need to prove $iu d_C\leq8-iu$.
For $p_C=0$ we have $d_C=0$ and $iu<2+u<8$ by \eqref{cov:endpoints}.
For $p_C\ne0$ we have $iu=it\leq mt<2$. If $i=1,2$, respectively, we obtain
\[
 ud_C\leq pR=\frac{32}{5}<8-u,\qquad 2ud_C\leq \frac{2K}{1+2x}=2K=8-\frac{4}{m}<8-2u.
\]
For $i\geq3$, the second fraction in \eqref{cov:strings} is at most $6$.
The last fraction occurs only when $i=m$ is even, i.e., $i\geq6$. In this case $4+\frac{6}{i-2}\leq4+\frac{6}{4}<6$.
Hence $iu d_C\leq6<8-iu$. This proves \eqref{cov:target} with $\lambda=\frac{D}{u}$.

\textbf{Case $\frac{2}{5}\leq t\leq\frac{1}{2}$.}
In this case $p\leq u\leq\frac{c}{2}$ and $r=1$.
By \eqref{cov:endpoints}, $i-1<\frac{2}{t}\leq5$ and hence $i\leq5$.
Since $m\leq4$ ($m<\frac{2}{t}$), a string of length $5$ lies on $\R h$ and $d_C=0$.

If $i=4$, then $p_C\ne0$ since the string on $\R h$ has odd length. The sum of the two endpoints of $C$ satisfies
\[
 2a=\left(a-\frac{3}{2}h\right)+\left(a+\frac{3}{2}h\right)\in S+S=S-S,\qquad \pi(2a)=2p_C\ne0.
\]
It follows from \eqref{cov:endpoints} and \eqref{cov:overlap} that
\[
 cf(2a)=2cf(a)<2c-3u,\qquad \alpha_{2a}>1-2c+3u=3u-1+2\delta\geq  3\frac{2c}{5}-1+2\delta =  \frac{1+4\delta}{5}>0.
\]
By \eqref{Equation33Cor}, we have $4\alpha_{2a}d_C=\alpha_{2a}\|\pi(2a)\|^2\leq2$.
For $i=2,3$ we use \eqref{cov:strings} with $2K\leq7$ and $ux=\delta$.
Together with \cref{cov:radius} for $i=1$, we have
\[
 d_C\leq L_i(u),\qquad
 (L_i(u))_{i=1}^5=\left(R,\frac{7}{2(u+2\delta)},\frac{2}{u+\delta},
 \frac{1}{2(3u-1+2\delta)},0\right).
\]
For $i=1$, the right-hand side of \eqref{cov:target} is smallest at $u=ct=\frac{c}{2}$.
Since $R\leq2k+2$, we choose $\lambda$ such that
\[
 k+\lambda\left(1-\frac{c}{2}\right)=2k+2,\quad\text{i.e.,}\quad
 \lambda=\frac{2(k+2)}{1+\delta}.
\]

For $2\leq i\leq5$ the function $L_i$ is convex on $[p,\frac{c}{2}]$, since $3p-1+2\delta=\frac{1+4\delta}{5}>0$.
We compare the secant of $L_i$ with the line $k+\lambda(\frac{1}{i}-u)$.
Since $\frac{c}{2}-p=\frac{c}{10}$, the absolute value of the slope of the secant for $i=2$ is
\[
 \frac{10}{c}\left(L_2(p)-L_2\left(\frac{c}{2}\right)\right)
 =\frac{7}{2(p+2\delta)(\frac{c}{2}+2\delta)}
 =\frac{35}{2(1+4\delta)(1+3\delta)}.
\]
The following table lists the values at the right endpoint, multiplied by $1+\delta$, and the absolute values of the slopes for $2\leq i\leq5$.
\[
 \begin{array}{c*{2}{>{\displaystyle}c}}
 \toprule
 i&(1+\delta)L_i\left(\frac{c}{2}\right)&
 \frac{10}{c}\left(L_i(p)-L_i\left(\frac{c}{2}\right)\right)\\
 \midrule
 2&7-\frac{14\delta}{1+3\delta}&\frac{35}{2(1+4\delta)(1+3\delta)}\\
 \addlinespace
 3&4&\frac{20}{(2+3\delta)(1+\delta)}\\
 \addlinespace
 4&1&\frac{15}{(1+4\delta)(1+\delta)}\\
 \addlinespace
 5&0&0\\
 \bottomrule
 \end{array}
\]
Since $1+4\delta\geq1+3\delta\geq1+\delta$ and $20(1+3\delta)\leq18(2+3\delta)$, each entry in the last column is at most $\frac{18}{(1+\delta)(1+3\delta)}$.
By \eqref{cov:parameters}, $3(k+2)\delta\geq7-k$, i.e., $(k+2)(1+3\delta)\geq9$.
Thus $\frac{18}{(1+\delta)(1+3\delta)}\leq\lambda$. By convexity, we obtain
\begin{align*}
L_i(u)&\leq L_i\left(\frac{c}{2}\right)+\frac{L_i(p)-L_i(\frac{c}{2})}{\frac{c}{2}-p}\left(\frac{c}{2}-u\right)
\leq L_i\left(\frac{c}{2}\right)+\lambda\left(\frac{c}{2}-u\right).
\end{align*}
It therefore suffices to prove \eqref{cov:target} at $u=\frac{c}{2}$, i.e.,
\[
(1+\delta)L_i\left(\frac{c}{2}\right)\leq (1+\delta)\left(k+\lambda\left(\frac{1}{i}-\frac{c}{2}\right)\right)
=\frac{2(k+2)}{i}-2+2(k+1)\delta.
\]
For $i=2$, since $\delta\leq\frac{1}{9}$ and $k\leq7$, we have $\frac{14}{1+3\delta}\geq k+1$. Thus by \eqref{cov:parameters},
\[
 7-\frac{14\delta}{1+3\delta}\leq7-(k+1)\delta\leq k+2(k+1)\delta.
\]
For $i=3$ we have
\[
 4\leq\frac{2(k+2)}{3}-2+2(k+1)\delta\ \Longleftrightarrow\ 7-k\leq3(k+1)\delta.
\]
For $i=4,5$, respectively, we have $\frac{k-2}{2}\geq1$ and $\frac{2(k-3)}{5}\geq0$.
This proves \eqref{cov:target} for $p\leq u\leq\frac{c}{2}$.

\textbf{Case $t>\frac{1}{2}$.}
We have $m\leq2$ by \eqref{cov:endpoints}. Since $h$ is primitive and $f(2h)=2t>1$, we obtain $S\cap\R h=\{0,\pm h\}$.
Thus $i=1,2$ for $p_C\ne0$, and $i=3$ for $p_C=0$.

Set $q=2u-1=2ct-1$. Since $\frac{1}{2}<t<1$, we have $-\delta<q<1$.
By \textup{(ii)} of \cref{lem:structure}, each vertex $v$ of $P$ can be written as $v=a+b$ with $a,b\in S$.
Since $v\notin S$, both $a$ and $b$ are nonzero. Thus $f(a),f(b)\geq t$ by the choice of $h$.
It follows from \eqref{eq:three} that $f(v)\leq2-f(a)-f(b)\leq2-2t$.
For $\pi v\ne0$, by \eqref{cov:overlap} we have
\[
 \alpha_v>1-cf(v)\geq1-2c+2u=q+2\delta>0.
\]
Hence $\|\pi v\|^2\leq\frac{2}{q+2\delta}$ by \eqref{Equation33Cor}. This bound also holds for $\pi v=0$.
By convexity of $\|\pi x\|^2$ and \cref{cov:radius} with $r=1$ ($u=ct>\frac{1}{2}c>\frac{2}{5}c=p$), we obtain
\[
 d_C\leq L:=\min\left\{R,\frac{2}{q+2\delta}\right\}\qquad(C\in\mathcal C).
\]
Since $0\in S$, at least one term in the following average is zero. Thus
$$k \le n-1 = \frac{1}{I(P)}\sum_{x \in S} \Vert{}\pi x\Vert{}^2 < \frac{1}{I(P)}\sum_{x \in S} L = L.$$
For $i=1$ we choose $\lambda$ such that $k+\lambda(1-u)=L$, i.e., $\lambda=\frac{L-k}{1-u}>0$.
For $i=3$ we have $d_C=0$ and
\[
 k+\lambda\left(\frac{1}{3}-u\right)=\frac{2k-(3u-1)L}{3(1-u)}.
\]
Since $L\leq R\leq2k+2$ and $qL\leq(q+2\delta)L\leq2$, we have
\[
 (3u-1)L=\frac{1+3q}{2}L\leq\frac{R}{2}+3\leq k+4\leq2k.
\]
This proves \eqref{cov:target} for $i=3$.

It remains to consider $i=2$. In this case $m=2$ and $K=3$. Since $1-u=\frac{1-q}{2}$, we have
\[
 d_C\leq k+\lambda\left(\frac{1}{2}-u\right)
 =k-\frac{q(L-k)}{1-q}
 \ \Longleftrightarrow\ qL+(1-q)d_C\leq k.
\]
By \eqref{cov:strings} and $q>-\delta$, we obtain
\[
 d_C\leq\frac{K}{u+2\delta}=\frac{6}{1+q+4\delta}\leq\frac{6}{1+3\delta}\leq k,
\]
where the last inequality follows from $k(1+3\delta)\geq7-3\delta>6$ by \eqref{cov:parameters}.
If $q\leq0$, then $qL+(1-q)d_C\leq qk+(1-q)k=k$ since $L>k$.
Suppose that $q>0$. Since $(q+2\delta)L\leq2$ and $L>k$, we have $q+2\delta<\frac{2}{k}$.
By the first inequality in \eqref{cov:parameters},
\[
 (k+2)(1+q+4\delta) \leq(k+2)\left(1+\frac{2}{k}+2\delta\right) \leq k+4+\frac{4}{k}+7-k<12.
\]
Consequently,
\[
 (1-q)d_C\leq\frac{6(1-q)}{1+q+4\delta} =6-\frac{12(q+2\delta)}{1+q+4\delta} \leq6-(k+2)(q+2\delta).
\]
Since $\frac{L}{2}\leq k+1$ and $\frac{qL}{2}\leq1-\delta L\leq1-k\delta$, we obtain
\begin{align*}
 qL+(1-q)d_C &\leq6+qL-(k+2)(q+2\delta)\\
 &=6+\frac{qL}{2}+q\left(\frac{L}{2}-k-2\right)-2(k+2)\delta\\
 &\leq6+\frac{qL}{2}-2(k+2)\delta\\
 &\leq7-(3k+4)\delta\leq k,
\end{align*}
where the last inequality follows from $7-k\leq3(k+1)\delta$.

Thus in each case we have found a $\lambda>0$ for which \eqref{cov:target} holds for all $C\in\mathcal C$.
As shown above, we have $k\leq k+\lambda(1-\alpha_h-u)$, and hence $1-\alpha_h\geq u=cf(h)$.
This completes the proof.
\end{proof}

\section{Proof of the main theorem}\label{sec:equality}

We first determine the equality cases among lattice crosspolytopes.
We use a result of White, Frumkin and Danilov in the form stated by
Morrison and Stevens~\cite[Corollary~1.4]{MS}. Let $q>2$ be an integer, and let $u_1,u_2,u_3$ be integers relatively prime to $q$. With $\{t\}=t-\lfloor t\rfloor$,
\begin{equation}\label{eq:MS}
 \sum_{i=1}^3\left\{\frac{ku_i}{q}\right\}>1\quad(1\leq k<q)
 \quad\Longrightarrow\quad u_i+u_j\equiv0\pmod q
 \quad\text{for some }1\leq i<j\leq3.
\end{equation}

\begin{lemma}\label{lem:cross}
Let $n\geq2$ and let $A\in\Z^{n\times n}$ satisfy $\det A\ne0$.
If $P=AC_{n,1}$ and $\rho(P)=1$, then
$P\simeq\mathcal B^{n-2}(R)$ as in \cref{thm:main}.
\end{lemma}
\begin{proof}
Set $\mathcal L=A^{-1}\Z^n$. Since $A$ is an integral matrix, $\Z^n\subseteq\mathcal L$.
The map $x\mapsto Ax$ sends $\mathcal L$ onto $\Z^n$ and $\Z^n$ onto $A\Z^n$. Thus
\[
 H:=\mathcal L/\Z^n\simeq\Z^n/A\Z^n,\qquad q:=\#H=[\Z^n:A\Z^n]=|\det A|.
\]
Since $V_n(C_{n,1})=2^n$, we have $V_n(P)=2^n|\det A|$ and $M(P)=q$.
For $x=(x_1,\ldots,x_n)\in\R^n$, set $\|x\|_1=\sum_{i=1}^n|x_i|$. Then $Ax\in\inter(P)\cap\Z^n$ if and only if $x\in\mathcal L$ and $\|x\|_1<1$.
By $\rho(P)=1$ we obtain
\[
 \#\{x\in\mathcal L:\|x\|_1<1\}=I(P)=2M(P)-1=1+2(q-1).
\]
We shall prove that, after a permutation of the coordinates, $x_j\in\Z$ for all $x\in\mathcal L$ and $3\leq j\leq n$.

We first count the points of $\inter(C_{n,1})$ in each class of $H$.
The zero class contains only one such point, namely $0$.
For each nonzero class we choose a representative $x\in[-\frac{1}{2},\frac{1}{2}]^n$.
For any $m\in\Z^n$, we have $|x_i+m_i|\geq|x_i|$ for $1\leq i\leq n$. Thus $\|x+m\|_1\geq\|x\|_1$.

Suppose $m\ne0$ and $\|x+m\|_1<1$. If $m_i\ne0$, then $|x_i+m_i|\geq1-|x_i|\geq\frac{1}{2}$.
Hence there is exactly one $j$ with $m_j\ne0$. Since $|x_j+m_j|<1$, we have $x_j\ne0$ and $m_j=-\operatorname{sgn}(x_j)$.
It follows that
\[
 \|x+m\|_1=\|x\|_1-|x_j|+(1-|x_j|)<1
 \quad\Longleftrightarrow\quad
 |x_j|>\sum_{\substack{1\leq i\leq n\\i\ne j}}|x_i|.
\]
At most one $j$ satisfies this inequality. Consequently, every nonzero class contains at most two points of $\inter(C_{n,1})$.
Since the total number is $1+2(q-1)$, each of the $q-1$ nonzero classes contains exactly two such points.
In particular, for the chosen representative $x$ of each nonzero class, we have
\begin{equation}\label{eq:dominant}
 \|x\|_1<1,\qquad 2\max_{1\leq j\leq n}|x_j|>\|x\|_1.
\end{equation}

Let $\epsilon_i\in\{1,-1\}$ for $1\leq i\leq n$. If $|x_j|=\max_{1\leq i\leq n}|x_i|$, then by \eqref{eq:dominant},
\[
 \left|\sum_{\substack{1\leq i\leq n\\i\ne j}}\epsilon_i x_i\right|
 \leq\|x\|_1-|x_j|<|x_j|.
\]
Thus $\sum_{i=1}^n\epsilon_i x_i$ has the same sign as $\epsilon_jx_j$ and its absolute value is less than $1$.
Since a change of representative changes the sum by an integer, the map
\[
 H\longrightarrow\R/\Z,\qquad
 x+\Z^n\longmapsto\sum_{i=1}^n\epsilon_i x_i+\Z
\]
is a well-defined homomorphism. Its kernel is trivial by the above inequalities.
The image has order $q$, so each element is annihilated by $q$.
Thus the image is precisely $\{\frac{j}{q}+\Z:0\leq j<q,\ j\in\Z\}$, and $H$ is cyclic.

Let $x$ be the chosen representative of a generator of $H$ when $q>1$.
Suppose that at least three coordinates of $x$ are nonzero.
If $q=2$, then $2x\in\Z^n$ and each nonzero coordinate has absolute value $\frac{1}{2}$, contrary to $\|x\|_1<1$.
Hence $q>2$. After a permutation and changes of signs of the coordinates, we may assume that $x_i\geq0$ for $1\leq i\leq n$, $x_1=\max_{1\leq i\leq n}x_i$ and $x_2>0$.
Set
\[
 a=x_1,\qquad b=x_2,\qquad c=\sum_{i=3}^n x_i.
\]
By \eqref{eq:dominant}, $a>b+c$ and $b,c>0$. Since $qx\in\Z^n$, there exist integers $u_1,u_2,u_3,u_4$ such that
\[
 (a+b+c,a-b-c,-a+b-c,-a-b+c)=\frac{1}{q}(u_1,u_2,u_3,u_4).
\]
Each of the four sums is the image of the generator under one of the above injective homomorphisms, modulo $\Z$.
Thus $\frac{u_i}{q}+\Z$ has order $q$, i.e., $\gcd(u_i,q)=1$ for $1\leq i\leq4$.

For each integer $k$ with $1\leq k<q$, let $y$ be the chosen representative of $kx+\Z^n$.
In the four sums above, we replace $a,b,c$ by $y_1,y_2,\sum_{j=3}^n y_j$, respectively.
The resulting sums are congruent to $\frac{ku_i}{q}$ modulo $\Z$ for $1\leq i\leq4$.
Each coordinate occurs twice with each sign. In particular, this holds for the coordinate of largest absolute value.
Since this coordinate determines the sign of each sum by \eqref{eq:dominant}, two sums belong to $(0,1)$ and the other two to $(-1,0)$.
The four sums add up to zero. To obtain their fractional parts we add $1$ to each of the two negative sums. Therefore,
\[
 \sum_{i=1}^4\left\{\frac{ku_i}{q}\right\}=2,\qquad
 \sum_{i=1}^3\left\{\frac{ku_i}{q}\right\}=2-\left\{\frac{ku_4}{q}\right\}>1.
\]
By \eqref{eq:MS}, $u_i+u_j\equiv0\pmod q$ for some $1\leq i<j\leq3$. Since
\[
 \frac{u_1+u_2}{q}=2a,\qquad \frac{u_1+u_3}{q}=2b,\qquad
 \frac{u_2+u_3}{q}=-2c,
\]
at least one of $2a,2b,-2c$ is an integer. From $0<b,c<a\leq\frac{1}{2}$ we deduce that $a=\frac{1}{2}$.

Since $qa\in\Z$, $q$ is even. For each odd $k$ with $1\leq k<q$, the representative $y$ of $kx+\Z^n$ satisfies
\[
 |y_1|=\frac{1}{2},\qquad kb-y_2\in\Z,\qquad kc-\sum_{i=3}^n y_i\in\Z.
\]
Set $\|t\|_{\Z}=\min_{m\in\Z}|t-m|$. By \eqref{eq:dominant}, we have
\[
 \|kb\|_{\Z}+\|kc\|_{\Z}\leq |y_2|+\left|\sum_{i=3}^n y_i\right|
 \leq\|y\|_1-\frac{1}{2}<\frac{1}{2}.
\]
Thus $0\leq2\pi\|kb\|_{\Z}<\pi-2\pi\|kc\|_{\Z}\leq\pi$.
Since cosine is strictly decreasing on $[0,\pi]$, we obtain
\[
 \cos(2\pi kb)=\cos(2\pi\|kb\|_{\Z})
 >\cos(\pi-2\pi\|kc\|_{\Z})=-\cos(2\pi kc).
\]
On the other hand, for $t=b,c$ we have $qt\in\Z$ and $0<2t<1$.
Hence $e^{2\pi\mathrm{i}qt}=1$ and $e^{4\pi\mathrm{i}t}\ne1$. It follows that
\[
 \sum_{j=1}^{\frac{q}{2}}\cos(2\pi(2j-1)t)
 =\operatorname{Re}\left(e^{2\pi\mathrm{i}t}
 \frac{1-e^{2\pi\mathrm{i}qt}}{1-e^{4\pi\mathrm{i}t}}\right)=0.
\]
The sum of the strict inequalities over $k=1,3,\ldots,q-1$ would therefore yield $0>0$, a contradiction.

Thus the generator has at most two nonzero coordinates. After a permutation these coordinates lie among the first two.
Every $x\in\mathcal L$ differs from an integral multiple of the generator's representative by a vector in $\Z^n$, so $x_j\in\Z$ for $3\leq j\leq n$.
This also holds for $q=1$, since then $\mathcal L=\Z^n$.
Set $E=\lin\{e_1,e_2\}$. For each $x\in\mathcal L$ we have $x-\sum_{j=3}^n x_je_j\in\mathcal L\cap E$ and hence
\[
 \mathcal L=(\mathcal L\cap E)\oplus\bigoplus_{j=3}^n\Z e_j.
\]
Let $b_1,b_2$ be a lattice basis of $\mathcal L\cap E$. Since $A\mathcal L=\Z^n$, the columns of
$U=(Ab_1,Ab_2,Ae_3,\ldots,Ae_n)$ form a basis of $\Z^n$.
Thus $U\in\mathrm{GL}_n(\Z)$, $U^{-1}AE=E$ and $U^{-1}Ae_j=e_j$ for $3\leq j\leq n$.
It follows that
\[
 U^{-1}P=\conv\big(R\cup\{\pm e_3,\ldots,\pm e_n\}\big)=\mathcal B^{n-2}(R),
\]
where $R=\conv\{\pm U^{-1}Ae_1,\pm U^{-1}Ae_2\}$ is a symmetric lattice parallelogram in $E$.

For a $d$-dimensional symmetric lattice polytope $T\subset\R^d$, the two pyramids over $T$ in $\mathcal B(T)$ have height $1$. Thus
\[
 V_{d+1}(\mathcal B(T))=(d+1)!\frac{2\vol_d(T)}{d+1}=2V_d(T).
\]
The section at height $s\in[-1,1]$ is $(1-|s|)T\times\{s\}$. Hence the only lattice points outside $T\times\{0\}$ are the two apices.
Moreover, $(x,0)\in\inter(\mathcal B(T))$ if and only if $x\in\inter(T)$.
Consequently,
\[
 I(\mathcal B(T))=I(T),\qquad B(\mathcal B(T))=B(T)+2,\qquad \rho(\mathcal B(T))=\rho(T).
\]
In particular, $\rho(R)=\rho(P)=1$. By Pick's formula, we get
\[
 2I(R)+B(R)-2=V_2(R)=2(I(R)+1),
\]
i.e., $B(R)=4$. This completes the proof.
\end{proof}

\begin{proof}[Proof of \cref{thm:main}]
We proceed by induction on $n$. For $n=1$ we have $P=[-m,m]$ with $m\in\Z_{>0}$.
Then $V_1(P)=2m=I(P)+1$ and $\rho(P)=1$.

Let $n\geq2$. If $R$ is a symmetric lattice parallelogram with $B(R)=4$, then $\rho(R)=1$ by Pick's formula, and the boundary lattice points of $R$ are precisely its four vertices.
As shown in the proof of \cref{lem:cross}, each bipyramid preserves $\rho$ and adds only its two apices to the boundary lattice points.
Thus $\mathcal B^{n-2}(R)$ attains equality and its only boundary lattice points are its vertices.

Suppose first that both \textup{(i)} and \textup{(ii)} of \cref{lem:structure} hold.
For $n=2,3$, we have $\rho(P)<1$ by the argument following \cref{lem:inner}, since \textup{(i)} implies $\surf(P)>2^n$.
For $n=4$ we have $V_4(P)>8(I(P)+1)$ by \cref{thm:four}.
Hence $\rho(P)<1$ for $2\leq n\leq4$.

For $n\geq5$ we include in the induction the stronger assertion that, under \textup{(i)} and \textup{(ii)}, $\rho(P)<\gamma_n$, where
\[
 \gamma_5=\frac{38}{45},\qquad\gamma_6=\frac{19}{20},\qquad
 \gamma_n=1\quad(n\geq7).
\]
The case $n=5$ is \cref{thm:five}. Let $n\geq6$. We have
\[
 \frac{\gamma_{n-1}}{\gamma_n}=
 \begin{dcases}
 \frac{38}{45}\cdot\frac{20}{19}=\frac{8}{9},&n=6,\\
 \frac{19}{20},&n=7,\\
 1,&n\geq8.
 \end{dcases}
\]
These are precisely the values of $c$ in \cref{thm:high}.
Since $0,h\in S$, the direction $z$ obtained in \cref{thm:high} belongs to $(S-S)\setminus\{0\}$ also when $z=h$.
Thus $\alpha_z>0$ and $1-\alpha_z\geq cf(z)$.
By \eqref{eq:criterion}, for $Q=P/\R z$ we have $c\rho(P)<\rho(Q)$.
Since both conditions pass to $Q$ by \cref{lem:structure}, the induction hypothesis yields
\[
 c\rho(P)<\rho(Q)<\gamma_{n-1}=c\gamma_n.
\]
This proves the stronger assertion and excludes equality whenever both conditions hold.

Suppose now that at least one of the two conditions fails. We choose $z$ as in the proof of \cref{lem:structure}, and set $\pi=\pi_{\R z}$ and $Q=\pi P$.
Let $z=ke$, where $e$ is primitive and $k\in\Z_{>0}$. By the choice of $z$, we have $f(z)\leq1$ and $z\notin S-S$, i.e., $\alpha_z=0$.
It follows from \eqref{eq:projection} and the induction hypothesis that
\[
 \rho(P)\leq\left(1+\frac{k-1}{I(P)+1}\right)\rho(P)
 \leq f(z)\rho(Q)\leq\rho(Q)\leq1.
\]
This proves \cref{conj:BHW}. If $\rho(P)=1$, then equality holds throughout.
Thus $\rho(Q)=1$, $f(z)=1$ and $k=1$, i.e., $z$ is primitive.
By the induction hypothesis, $Q$ is an iterated bipyramid over a parallelogram when $n-1\geq2$, and a symmetric interval when $n-1=1$.
In either case $Q$ has $n-1$ pairs of opposite vertices and these are all its boundary lattice points.
We write $Q=\conv\{\pm q_1,\ldots,\pm q_{n-1}\}$.
Since $Q$ has dimension $n-1$, the vectors $q_1,\ldots,q_{n-1}$ are linearly independent.
For each $1\leq i\leq n-1$ we can choose a vertex $v_i$ of $P$ with $\pi v_i=q_i$, since $Q=\conv(\pi\mathcal V)$.

We next choose a vertex $v_n$ so that the last column of $(v_1,\ldots,v_n)$ can be replaced by $z$ without changing the absolute value of the determinant.
If \textup{(ii)} fails, then $z$ was chosen in $\mathcal V\setminus(S+S)$ and we take $v_n=z$.
Otherwise, \textup{(i)} fails. After replacing $w$ by $-w$ if necessary, we have $z=v+w$ and $v-w\in\partial(2P)$ for some $v,w\in\mathcal V$.
Let $F$ be a facet of $P$ containing $\frac{v-w}{2}$ and let $\ell$ be a linear form with $\ell\leq1$ on $P$ and $\ell=1$ on $F$.
Then
\[
 1=\ell\left(\frac{v-w}{2}\right)=\frac{\ell(v)+\ell(-w)}{2},\qquad
 \ell(v)\leq1,\quad \ell(-w)\leq1.
\]
Thus $\ell(v)=\ell(-w)=1$ and $\ell(z)=0$. Hence $\bar\ell(\pi x)=\ell(x)$ defines a linear form on the quotient space.
Since $\bar\ell\leq1$ on $Q$ and $\bar\ell(\pi v)=1$, we have $\pi v=\pi(-w)\in\partial Q\cap\pi\Z^n$.
This point is a vertex of $Q$. After relabeling and changing signs we may take $q_1=\pi v$, $v_1=v$ and $v_n=-w=v_1-z$.
In both cases we have
\[
 |\det(v_1,\ldots,v_n)|=|\det(v_1,\ldots,v_{n-1},z)|.
\]

Since $z$ is primitive, we may extend $z$ to a basis of $\Z^n$. The projections of the remaining basis vectors form a basis of $\pi\Z^n$.
In these bases the last column of $(v_1,\ldots,v_{n-1},z)$ is the first unit vector, and the submatrix obtained by deleting the first row and the last column has columns $q_1,\ldots,q_{n-1}$.
By expansion along the last column, we obtain
\[
 |\det(v_1,\ldots,v_n)|=|\det(q_1,\ldots,q_{n-1})|>0.
\]
Moreover, \eqref{eq:projection} with $z$ primitive and $f(z)=1$ yields $M(Q)=M(P)$, i.e., $2V_{n-1}(Q)=V_n(P)$.
Thus the crosspolytope $P'=\conv\{\pm v_1,\ldots,\pm v_n\}\subseteq P$ satisfies
\begin{align*}
 V_n(P')=2^n|\det(v_1,\ldots,v_n)|=2^n|\det(q_1,\ldots,q_{n-1})|=2V_{n-1}(Q)=V_n(P).
\end{align*}
If $P'\ne P$, then some vertex of $P$ lies outside $P'$ and hence beyond a facet of $P'$.
The pyramid over this facet with that vertex as its apex has positive volume and its interior is contained in $P\setminus P'$, contradicting $V_n(P')=V_n(P)$.
Consequently $P=P'$, and \cref{lem:cross} completes the proof.
\end{proof}






\vspace{4mm}
\noindent
{\small \textbf{Acknowledgments:}}
Feihu Liu was partially supported by the Postdoctoral Fellowship Program and China Postdoctoral Science Foundation (Grant No. BX2026002).

\vspace{2mm}
\noindent{\small \textbf{Declaration of AI Assistance:}}
During the preparation of this work, the authors used ChatGPT (GPT-6.3 Astra) to assist with checking the correctness of some  mathematical results and with English language editing. ChatGPT suggested the initial idea for this paper. In particular, \cref{lem:stanley}, as well as the results in \cref{sec:four,sec:five}, were obtained with the help of GPT. All AI-assisted arguments were independently verified and revised by the authors. The authors take full responsibility for the content of this manuscript.


\clearpage
\appendix
\titleformat{\section}{\normalfont\Large\bfseries}{Appendix~\thesection.}{0.65em}{}

\section{Volume and lattice surface area}\label{sec:mixed}

Let $P$ be an $n$-dimensional symmetric lattice polytope and $S=\inter(P)\cap\Lambda$.
We now compare $P$ with the symmetric lattice polytope $K=\conv S$.
Since $\inter(P)$ is convex, we have $S\subseteq K\subset\inter(P)$.
Thus $K\cap\Lambda=S$ and $G(K)=I(P)$.
Consequently, to estimate the number of interior lattice points of $P$, it suffices to estimate the total number of lattice points of $K$.
Here the dimension of $K$ may be smaller than $n$.

\subsection{Mixed volumes and projections}

We first recall some properties of mixed volumes~\cite[Section~2, Proposition~2.1]{ABS}.
By Minkowski's theorem, for polytopes $A_1,\ldots,A_n$ in $\R^n$,
$\vol_n(\sum_{i=1}^n t_iA_i)$ is a homogeneous polynomial of degree $n$ in $t_1,\ldots,t_n\geq0$, possibly the zero polynomial.
The coefficient of $t_1\cdots t_n$ in this polynomial is called the \emph{normalized mixed volume} of $A_1,\ldots,A_n$ and is denoted by $V_n(A_1,\ldots,A_n)$.
Mixed volume is symmetric and Minkowski multilinear, is monotone in each argument, and is invariant under translations.

We denote by $A[j]$ a sequence of $j$ copies of $A$.
When $A_1=\cdots=A_n=A$, we have
\[
 \vol_n\left(\sum_{i=1}^n t_i A\right)
 =\left(\sum_{i=1}^n t_i\right)^n\vol_n(A).
\]
Since the coefficient of $t_1\cdots t_n$ in $(\sum_{i=1}^n t_i)^n$ is $n!$, we obtain
$V_n(A[n])=n!\vol_n(A)=V_n(A)$.
For any two polytopes $P$ and $K$, we set
\[
 a_j=V_n(P[n-j],K[j])\qquad(0\leq j\leq n).
\]
In particular, $a_0=V_n(P)$ and $a_n=V_n(K)$.
By the symmetry and multilinearity of the mixed volume, we have
\[
 \vol_n(P+tK)=\frac{1}{n!}V_n((P+tK)[n])
 =\frac{1}{n!}\sum_{j=0}^n\binom{n}{j}a_jt^j
 =\sum_{j=0}^n\frac{a_jt^j}{j!(n-j)!}.
\]
Moreover, the Alexandrov--Fenchel inequality (e.g, see \cite[Proposition 2.4]{ABS}) states that
\[
 V_n(A,B,A_3,\ldots,A_n)^2
 \geq V_n(A[2],A_3,\ldots,A_n)V_n(B[2],A_3,\ldots,A_n).
\]
For $1\leq j<n$, we take $A=P$, $B=K$ and the last $n-2$ arguments to be $P[n-j-1],K[j-1]$.
It follows that $a_j^2\geq a_{j-1}a_{j+1}$.

\begin{lemma}\label{lem:support}
Let $d=n-1$ and let $A_1,\ldots,A_d$ be polytopes with rational vertices.
We set
\[
 \normals(A_1,\ldots,A_d)
 =\left\{u:u(\Lambda)=\Z,\ \dim\left(\sum_{i=1}^d A_i^u\right)=d\right\}.
\]
For each primitive form $u$, we denote by $M_u(A_1,\ldots,A_d)$ the mixed volume $V_d(A_1^u,\ldots,A_d^u)$ in $\ker u$ with respect to $\Lambda\cap\ker u$ after translation of the faces into $\ker u$.
Then for any polytope $B$, we have
\begin{equation}\label{eq:support}
 V_n(A_1,\ldots,A_d,B)=
 \sum_{u\in\normals(A_1,\ldots,A_d)}h_B(u)M_u(A_1,\ldots,A_d).
\end{equation}
If $P$ and $K$ are lattice polytopes with $\dim P=n$ and $K\subset\inter(P)$, then
\begin{equation}\label{eq:mixed-gap}
 V_n(P)-a_1\geq\surf(P),\qquad
 a_{n-1}-V_n(K)\geq\surf(K)\quad(\dim K=n).
\end{equation}
\end{lemma}
\begin{proof}
Since the vertices of $A_1,\ldots,A_d$ are rational, there exists a positive integer $q$ such that $qA_1,\ldots,qA_d$ are lattice polytopes.
For every primitive form $u$, we have $(qA_i)^u=qA_i^u$ for $1\leq i\leq d$.
Thus $\normals(qA_1,\ldots,qA_d)=\normals(A_1,\ldots,A_d)$.
By the mixed area formula~\cite[(2.10)]{ABS} and multilinearity, we obtain
\begin{align*}
 q^d V_n(A_1,\ldots,A_d,B)
 &=V_n(qA_1,\ldots,qA_d,B)\\
 &=\sum_{u\in\normals(A_1,\ldots,A_d)}h_B(u)V_d(qA_1^u,\ldots,qA_d^u)\\
 &=q^d\sum_{u\in\normals(A_1,\ldots,A_d)}h_B(u)M_u(A_1,\ldots,A_d).
\end{align*}
This proves \eqref{eq:support}.

For any primitive form $u$, we may choose a vertex $v$ of $K$ such that $h_K(u)=u(v)$.
Since $K\subset\inter(P)$, we have $u(v)<h_P(u)$.
Moreover, $P$ and $K$ are lattice polytopes, so both $h_P(u)$ and $h_K(u)$ are integers.
It follows that $h_P(u)-h_K(u)\geq1$.
When $A_1=\cdots=A_d=P$, the forms in $\normals(P[d])$ are precisely the primitive outer normals $u_F$ of the facets $F$ of $P$, and $M_{u_F}(P[d])=V_d(F)$.
By \eqref{eq:support} with $B=P$ and $B=K$, we obtain
\[
 V_n(P)-a_1
 =\sum_{F\in\facets(P)}\big(h_P(u_F)-h_K(u_F)\big)V_{n-1}(F)
 \geq\sum_{F\in\facets(P)}V_{n-1}(F)=\surf(P).
\]
If $\dim K=n$, then with $A_1=\cdots=A_d=K$, we similarly have
\[
 a_{n-1}-V_n(K)
 =\sum_{F\in\facets(K)}\big(h_P(u_F)-h_K(u_F)\big)V_{n-1}(F)
 \geq\surf(K).
\]
This completes the proof.
\end{proof}

In particular, for $K=\conv S$, the first inequality in \eqref{eq:mixed-gap} of \cref{lem:support} yields $V_n(P)-\surf(P)\geq a_1$.
When $1\leq r=\dim K<n$, we shall express the coefficients of $t^r$ and $t^{r-1}$ in $\vol_n(P+tK)$ in terms of $K$ and certain quotients of $P$.

\begin{lemma}\label{lem:quot}
Let $K=-K$ be a rational polytope, $E=\lin K$ and $1\leq r=\dim E<n$.
For $F\in\facets(K)$, let $L_F=\lin(F-F)$.
Then for every polytope $P$, we have
\begin{equation}\label{eq:product}
 a_r=V_r(K)V_{n-r}(P/E),\qquad
 a_{r-1}=\frac{1}{2}\sum_{F\in\facets(K)}V_{r-1}(F)V_{n-r+1}(P/L_F).
\end{equation}
If $P$ and $K$ are lattice polytopes with $\dim P=n$ and $K\subset\inter(P)$, then
\begin{equation}\label{eq:quot-gap}
 a_{r-1}-a_r\geq\frac{1}{2}\sum_{F\in\facets(K)}V_{r-1}(F)\surf(P/L_F).
\end{equation}
\end{lemma}
\begin{proof}
Since $K\subseteq E$, we have $(P+tK)/E=P/E$ and $(P+tK)_y=P_y+tK$ for every $y\in P/E$.
It follows from \eqref{eq:fiber} that
\[
 \vol_n(P+tK)=\int_{P/E}\vol_r(P_y+tK)\,dy.
\]
For a fixed $y\in P/E$, we translate $P_y$ into $E$ and still denote the translated polytope by $P_y$.
We use the lattice $\Lambda\cap E$ in $E$ and denote by $u_F$ the primitive outer normal of $F$ in $E$.
The polynomial $\vol_r(P_y+tK)$ has degree at most $r$, and the coefficient of $t^r$ is $\vol_r(K)$.
For $r\geq2$, by \eqref{eq:support} in $E$, the coefficient of $t^{r-1}$ is
\begin{align*}
 \frac{V_r(K[r-1],P_y)}{(r-1)!}=\sum_{F\in\facets(K)}\vol_{r-1}(F)h_{P_y}(u_F)
 =\frac{1}{2}\sum_{F\in\facets(K)}\vol_{r-1}(F)\big(h_{P_y}(u_F)+h_{P_y}(-u_F)\big).
\end{align*}
The last equality follows from $K=-K$, since $u_{-F}=-u_F$ and $\vol_{r-1}(-F)=\vol_{r-1}(F)$.
When $r=1$, we have $\vol_1(P_y+tK)=\vol_1(P_y)+t\vol_1(K)$.
In this case the two facets of $K$ are its endpoints, and the width $h_{P_y}(u_F)+h_{P_y}(-u_F)$ equals $\vol_1(P_y)$ for either endpoint.
Since $\vol_0(F)=1$ for each of the two endpoints, the same expression holds for the constant term.

We now consider the quotient map from $\R^n/L_F$ onto $\R^n/E$.
Its kernel is $E/L_F$, and the lattice induced on this line is
\[
 \pi_{L_F}\Lambda\cap(E/L_F)=\pi_{L_F}(\Lambda\cap E).
\]
Indeed, $\pi_{L_F}x\in E/L_F$ if and only if $x\in E$, since $L_F\subseteq E$.
As $\ker u_F=L_F$ in $E$ and $u_F(\Lambda\cap E)=\Z$, the form $u_F$ identifies this one-dimensional lattice with $\Z$.
Up to translation, the fiber of $P/L_F$ over $y$ is $\pi_{L_F}P_y$.
Its lattice length is therefore
\[
 \max_{x\in P_y}u_F(x)-\min_{x\in P_y}u_F(x)
 =h_{P_y}(u_F)+h_{P_y}(-u_F),
\]
where the difference is independent of the translation of $P_y$ into $E$.
Moreover, the lattice in the final quotient is $\pi_E\Lambda$.
By \eqref{eq:fiber}, we obtain
\[
 \int_{P/E}\big(h_{P_y}(u_F)+h_{P_y}(-u_F)\big)\,dy
 =\vol_{n-r+1}(P/L_F).
\]
We may integrate the coefficients of $\vol_r(P_y+tK)$ separately, since each is a linear combination of its values at $t=0,1,\ldots,r$.
Consequently, the coefficients of $t^r$ and $t^{r-1}$ in $\vol_n(P+tK)$ satisfy
\begin{align*}
 \frac{a_r}{r!(n-r)!}&=\vol_r(K)\vol_{n-r}(P/E),\\
 \frac{a_{r-1}}{(r-1)!(n-r+1)!}
 &=\frac{1}{2}\sum_{F\in\facets(K)}\vol_{r-1}(F)\vol_{n-r+1}(P/L_F).
\end{align*}
This proves \eqref{eq:product}.

We now assume that $P$ and $K$ are lattice polytopes and $K\subset\inter(P)$.
For each $F\in\facets(K)$, we have $K/L_F\subseteq\pi_{L_F}\inter(P)\subseteq\inter(P/L_F)$.
Since $K=-K$, the segment $K/L_F$ has lattice length $h_K(u_F)+h_K(-u_F)=2h_K(u_F)$.
The quotient of $P/L_F$ by the line $E/L_F$ is $P/E$.
By \eqref{eq:mixed-gap} in dimension $n-r+1$ and the first equality in \eqref{eq:product} for the segment $K/L_F$, we have
\begin{align*}
 V_{n-r+1}(P/L_F)-\surf(P/L_F)
 &\geq V_{n-r+1}((P/L_F)[n-r],K/L_F)\\
 &=2h_K(u_F)V_{n-r}(P/E).
\end{align*}
It follows from the second equality in \eqref{eq:product} that
\begin{align*}
 a_{r-1}
 &\geq V_{n-r}(P/E)\sum_{F\in\facets(K)}h_K(u_F)V_{r-1}(F)
 +\frac{1}{2}\sum_{F\in\facets(K)}V_{r-1}(F)\surf(P/L_F)\\
 &=a_r+\frac{1}{2}\sum_{F\in\facets(K)}V_{r-1}(F)\surf(P/L_F),
\end{align*}
where the last equality follows from the decomposition of $K$ into pyramids with apex $0$ and the first equality in \eqref{eq:product}.
This proves \eqref{eq:quot-gap}.
\end{proof}

\subsection{The lattice surface area}

\begin{lemma}\label{lem:stanley}
Let $P=-P$ be a $d$-dimensional lattice polytope with $2m$ vertices, where $d\geq2$.
Then
\[
 \surf(P)\geq2^d+(d-1)(B(P)-2d).
\]
For $d=3$, we have $\surf(P)=2B(P)-4$ even without symmetry.
If $P$ satisfies \textup{(i)} of \cref{lem:structure}, then
\[
 m\geq3\ (d=2),\quad m\geq6\ (d=3),\quad
 m\geq\binom{d+1}{2}+1\ (d\geq4),\qquad \surf(P)\geq80\ (d=4).
\]
\end{lemma}
\begin{proof}
For $W=\partial P\cap\Lambda$ or $W=\operatorname{vert}(P)$, we first construct a symmetric triangulation of $\partial P$ with vertex set $W$.
We denote by $\|x\|_P=\min\{t\geq0:x\in tP\}$ the norm with unit ball $P$.
For $\varepsilon>0$, we set
\[
 c_v=\sqrt{1+\varepsilon\|v\|^2}\quad(v\in W),\qquad
 P'=\conv\left\{\frac{v}{c_v}:v\in W\right\}.
\]
Since $\|v\|_P=1$ for every $v\in W$, we have
\[
 \left\|\frac{v}{c_v}\right\|_P^2+\varepsilon\left\|\frac{v}{c_v}\right\|^2
 =\frac{1+\varepsilon\|v\|^2}{c_v^2}=1.
\]
The function $\|x\|_P^2+\varepsilon\|x\|^2$ is strictly convex.
Thus each point $\frac{v}{c_v}$ is a vertex of $P'$, since the value of this function at any proper convex combination of two distinct points of $P'$ is less than $1$.

For each $v\in W$, a hyperplane strictly separates $\frac{v}{c_v}$ from the convex hull of the other points.
Since $W$ is finite, all these strict inequalities remain valid under sufficiently small perturbations of the $c_v$.
We choose the same value for $c_v$ and $c_{-v}$, so that $P'=-P'$.
Furthermore, we may choose the values, one for each pair $\{v,-v\}$, to be linearly independent over $\mathbb Q$.
Indeed, at each step the rational span of the values already chosen is countable, whereas every open interval about the next value is uncountable.

We now show that the perturbed polytope $P'$ is simplicial.
Since $0\in\inter(P')$, the supporting hyperplane of any facet of $P'$ has an equation of the form $u(x)=1$.
If the vertices of this facet are $\frac{v_1}{c_{v_1}},\ldots,\frac{v_s}{c_{v_s}}$, then $u(v_i)=c_{v_i}$ for $1\leq i\leq s$.
The facet contains at most one vertex from each pair of opposite vertices.
If $v_1,\ldots,v_s$ were linearly dependent, then, since they are lattice vectors, there would exist integers $a_1,\ldots,a_s$, not all zero, such that
\[
 \sum_{i=1}^s a_iv_i=0,\qquad
 \sum_{i=1}^s a_ic_{v_i}=u\left(\sum_{i=1}^s a_iv_i\right)=0.
\]
This contradicts the linear independence of the chosen values over $\mathbb Q$.
Thus $s\leq d$. On the other hand, a facet of $P'$ has dimension $d-1$ and hence has at least $d$ vertices.
Consequently, each facet of $P'$ is a simplex.

We claim that for sufficiently small $\varepsilon$ and perturbations, the points of $W$ that correspond to the vertices of each facet of $P'$ lie in a common facet of $P$.
Otherwise, since $W$ is finite, there exist a fixed subset $W_0\subseteq W$ that lies in no common facet of $P$ and a sequence of perturbed polytopes $P'_j$ such that
\[
 c_v^{(j)}\longrightarrow1\quad(v\in W),\qquad
 \left\{\frac{v}{c_v^{(j)}}:v\in W_0\right\}
 \ \text{lies in a facet of }P'_j.
\]
We denote by $u_j$ the outer unit normal of this facet.
By compactness of the unit sphere, some subsequence of the $u_j$ converges to a unit vector $u$.
For every $v\in W_0$ and $w\in W$, we have
\[
 u_j\left(\frac{v}{c_v^{(j)}}\right)\geq u_j\left(\frac{w}{c_w^{(j)}}\right).
\]
The limit along this subsequence satisfies $u(v)\geq u(w)$ for all such $v$ and $w$.
Since $P=\conv W$, we obtain $W_0\subseteq P^u$.
The proper face $P^u$ is contained in a facet of $P$, a contradiction.

Since $0$ is an interior point of both $P'$ and $P$, every ray from $0$ intersects each of their boundaries in exactly one point.
The facets of $P'$ and their radial images on $\partial P$ therefore have the same incidence relations.
More precisely, the cone generated by $\frac{v_1}{c_{v_1}},\ldots,\frac{v_d}{c_{v_d}}$ is the cone generated by $v_1,\ldots,v_d$.
Since $v_1,\ldots,v_d$ lie in a common facet of $P$, the intersection of this cone with $\partial P$ is exactly $\conv\{v_1,\ldots,v_d\}$.
Thus the radial images of the facets of $P'$ form the desired symmetric triangulation of $\partial P$.

We first take $W=\partial P\cap\Lambda$.
Each $(d-1)$-dimensional simplex in this triangulation is a lattice simplex of normalized volume at least one.
Moreover, $P'$ is a symmetric simplicial $d$-dimensional polytope with exactly $B(P)$ vertices.
By Stanley's lower bound~\cite[Corollary~4.2 and (3)]{Stanley}, we obtain
\[
 \surf(P)\geq\#\facets(P')\geq2^d+(d-1)(B(P)-2d).
\]
For $d=3$, we may triangulate each facet of any lattice polytope with all its lattice points as vertices.
These triangulations agree on each common edge, since its lattice points divide it uniquely into segments of lattice length one.
We denote by $e$ and $t$ the numbers of edges and triangles in the triangulation of $\partial P$, respectively.
Since each edge belongs to exactly two triangles, we have $3t=2e$.
By Euler's formula, $B(P)-e+t=2$, and hence $t=2B(P)-4$.
Each triangle contains only its three vertices as lattice points and thus has normalized area one by Pick's formula.
Therefore, $\surf(P)=2B(P)-4$.

We now assume that $P$ satisfies \textup{(i)} of \cref{lem:structure}.
We take $W=\operatorname{vert}(P)$.
If $[v,w]$ is an edge of the triangulation, then $\frac{v+w}{2}\in\partial P$, i.e., $v+w\in\partial(2P)$.
If $w$ were a common neighbor of $v$ and $-v$, then both $v+w$ and $w-v$ would belong to $\partial(2P)$, contrary to \textup{(i)}.
Thus $v$ and $-v$ have no common neighbor.
It follows that the antipodal quotient of this triangulation is a triangulation of the real projective space $\RP^{d-1}$~\cite[Section~2.1]{GSY}.
Indeed, once we choose a lift $v$ of one vertex of a simplex in the quotient, at most one of $w$ and $-w$ can be adjacent to $v$ for each of its other vertices $\{w,-w\}$.
Since the triangulation is symmetric, the opposite of any lift is also a lift.
Thus each simplex in the quotient has exactly two lifts.

We denote by $f_i$ the number of $i$-dimensional simplices in the quotient.
In particular, $f_0=m$.
For $d=2$, the quotient is a triangulation of a circle, so $m\geq3$.
For $d=3$, we have $m-f_1+f_2=1$ and $3f_2=2f_1$.
It follows that
\[
 3(m-1)=f_1\leq\binom{m}{2}=\frac{m(m-1)}{2},
\]
and hence $m\geq6$.
For $d\geq4$, the bound $m\geq\binom{d+1}{2}+1$ is due to Arnoux and Marin~\cite{Arnoux} and is also stated in~\cite[Proposition~1.1]{GSY}.
In particular, when $d=4$, we have $m\geq11$.
By Walkup's theorem~\cite[Theorem~3]{Walkup}, we have $f_1\geq4m+7$.
Since each triangle belongs to exactly two tetrahedra, we have $4f_3=2f_2$.
Together with $m-f_1+f_2-f_3=0$, this implies $f_3=f_1-m$.
Each tetrahedron has two lifts of normalized volume at least one.
Consequently,
\[
 \surf(P)\geq2f_3=2(f_1-m)\geq6m+14\geq80.
\]
This completes the proof.
\end{proof}

The following congruence will be useful in dimension four.

\begin{lemma}\label{four:parity}
Let $W$ be a symmetric $d$-dimensional lattice polytope, where $d\geq2$.
Then $V_d(W)$ is even and $\surf(W)+(d-1)V_d(W)\equiv0\pmod{4}$.
In particular, $4$ divides $V_d(W)+\surf(W)$ for even $d$ and $\surf(W)$ for odd $d$.
\end{lemma}
\begin{proof}
We set $g(t)=G(tW)$ for $t\in\Z_{\geq0}$.
By Ehrhart's theorem (e.g., see \cite[(1.1) and (4.1)]{BHW}), $g(t)$ is a polynomial of degree $d$ whose coefficients of $t^d$ and $t^{d-1}$ are $\frac{V_d(W)}{d!}$ and $\frac{\surf(W)}{2(d-1)!}$, respectively.
Since $\sum_{i=0}^{d-1}i=\frac{d(d-1)}{2}$, the coefficient of $t^{d-1}$ in $\binom{t}{d}$ is
\[
 -\frac{1}{d!}\sum_{i=0}^{d-1}i=-\frac{d-1}{2(d-1)!}.
\]
Thus the coefficient of $t^{d-1}$ in $g(t)-V_d(W)\binom{t}{d}$ is $\frac{\surf(W)+(d-1)V_d(W)}{2(d-1)!}$.
It follows that
\[
 g(t)=V_d(W)\binom{t}{d}
 +\frac{\surf(W)+(d-1)V_d(W)}{2}\binom{t}{d-1}+R(t),
 \qquad \deg R\leq d-2.
\]

By symmetry, the nonzero lattice points of $tW$ occur in pairs $\{x,-x\}$, and $0\in tW$ for every integer $t\geq0$.
Thus $g(t)$ is an odd integer for every integer $t\ge 0$. Its first difference $\Delta g(t)=g(t+1)-g(t)$ is even.
Consequently, $\Delta^jg(t)$ is even for every integer $j\geq1$.
Since $\Delta\binom{t}{j}=\binom{t}{j-1}$ for $j\geq1$ and $\deg R\leq d-2$, we have
\[
 \Delta^{d-1}g(t)=tV_d(W)+\frac{\surf(W)+(d-1)V_d(W)}{2},
 \qquad \Delta^dg(t)=V_d(W).
\]
In particular, both $\Delta^dg(0)$ and $\Delta^{d-1}g(0)$ are even, since $d\geq2$.
Therefore, $V_d(W)$ is even and $\surf(W)+(d-1)V_d(W)\equiv0\pmod{4}$.
For even $d$, we have $(d-1)V_d(W)\equiv V_d(W)\pmod{4}$, whereas for odd $d$, we have $(d-1)V_d(W)\equiv0\pmod{4}$.
This completes the proof.
\end{proof}

\subsection{Bounds for the number of lattice points}

\begin{lemma}\label{lem:step}
Let $P$ and $K$ be symmetric lattice polytopes with $\dim P=n$, $K\subset\inter(P)$ and $r=\dim K\geq1$.
Then
\begin{equation}\label{eq:end}
 a_r\geq 2^{n-r}V_r(K),\qquad
 a_{r-1}\geq 2^{n-r}(V_r(K)+\surf(K)).
\end{equation}
If $r\geq3$ and $\surf(P)\geq12$, then $a_1\geq a_{r-1}+8(r-2)$.
\end{lemma}
\begin{proof}
For $r=n$, we have $a_r=V_n(K)$ and $a_{r-1}\geq V_n(K)+\surf(K)$ by \eqref{eq:mixed-gap}.

For $r<n$, we set $E=\lin K$.
Since $P/E$ is an $(n-r)$-dimensional symmetric lattice polytope, we may choose $n-r$ linearly independent vertices $v_1,\ldots,v_{n-r}$ of $P/E$.
The lattice crosspolytope $\conv\{\pm v_1,\ldots,\pm v_{n-r}\}$ is contained in $P/E$.
The $2^{n-r}$ simplices
\[
 \conv\{0,\varepsilon_1v_1,\ldots,\varepsilon_{n-r}v_{n-r}\},
 \qquad (\varepsilon_1,\ldots,\varepsilon_{n-r})\in\{-1,1\}^{n-r},
\]
have pairwise disjoint interiors and their union is this crosspolytope.
Since each simplex has normalized volume at least one with respect to $\pi_E\Lambda$, we have $V_{n-r}(P/E)\geq2^{n-r}$.
Thus by \eqref{eq:product},
\[
 a_r=V_r(K)V_{n-r}(P/E)\geq2^{n-r}V_r(K).
\]
For each $F\in\facets(K)$, the quotient $P/L_F$ is a symmetric lattice polytope of dimension $n-r+1\geq2$.
It has at least $2(n-r+1)$ vertices, since its vertices occur in opposite pairs and span the quotient space.
Hence $\surf(P/L_F)\geq2^{n-r+1}$ by \cref{lem:stanley}.
It follows from \eqref{eq:quot-gap} that
\[
 a_{r-1}-a_r
 \geq\frac{1}{2}\sum_{F\in\facets(K)}V_{r-1}(F)\surf(P/L_F)
 \geq2^{n-r}\sum_{F\in\facets(K)}V_{r-1}(F)
 =2^{n-r}\surf(K).
\]
This proves \eqref{eq:end}.

We now assume that $r\geq3$.
Since $K\subset\inter(P)$, by monotonicity and \eqref{eq:end}, we have $a_0\geq a_1\geq\cdots\geq a_r>0$.
By the Alexandrov--Fenchel inequality, for $1\leq j<r$ we have
\[
 a_j^2\geq a_{j-1}a_{j+1},\qquad
 \frac{a_j}{a_{j+1}}\geq\frac{a_{j-1}}{a_j}.
\]
Since $a_0-a_1\geq\surf(P)$ by \eqref{eq:mixed-gap}, we obtain
\[
 \frac{a_1}{a_{r-1}}
 =\prod_{j=1}^{r-2}\frac{a_j}{a_{j+1}}
 \geq\left(\frac{a_0}{a_1}\right)^{r-2}
 \geq\left(1+\frac{\surf(P)}{a_1}\right)^{r-2}
 \geq1+\frac{(r-2)\surf(P)}{a_1}.
\]
We set $s=\frac{a_1-a_{r-1}}{r-2}\geq0$.
The above inequality implies
\[
 \surf(P)\leq\frac{a_1}{r-2}\left(\frac{a_1}{a_{r-1}}-1\right)
 =s\frac{a_1}{a_{r-1}}
 =s\left(1+\frac{(r-2)s}{a_{r-1}}\right).
\]
As in the case of $P/E$, the polytope $K$ contains an $r$-dimensional lattice crosspolytope in its span.
Thus $V_r(K)\geq2^r$.
Moreover, $B(K)\geq2r$, so $\surf(K)\geq2^r$ by \cref{lem:stanley}.
By \eqref{eq:end}, we have
\[
 a_{r-1}\geq2^{n-r}(2^r+2^r)=2^{n+1}\geq2^{r+1}\geq16(r-2),
\]
where the last inequality follows from $2^{r-3}\geq1+(r-3)=r-2$.
Consequently, if $\surf(P)\geq12$, then
\[
 8\left(1+\frac{8}{16}\right)=12\leq\surf(P)\leq s\left(1+\frac{s}{16}\right).
\]
Since $s\geq0$, we obtain $s\geq8$, i.e., $a_1\geq a_{r-1}+8(r-2)$.
\end{proof}

We can now bound both $I(P)$ and $G(P)$.

\begin{theorem}\label{lem:inner}
For every symmetric $n$-dimensional lattice polytope $P$, where $n\geq2$, we have
\begin{align}
 V_n(P)-\surf(P)&\geq2(n-1)(I(P)-1),\label{eq:inner}\\
 V_n(P)+\surf(P)&\geq2^{n+1}+2(n-1)(G(P)-2n-1).\label{eq:total}
\end{align}
\end{theorem}
\begin{proof}
We prove both inequalities by strong induction on $G(P)$, simultaneously for all dimensions $n\geq2$.
For each $P$, it suffices to prove \eqref{eq:inner}.
Indeed, by \eqref{eq:inner} and \cref{lem:stanley}, we have
\begin{align*}
 V_n(P)+\surf(P)
 &\geq2(n-1)(I(P)-1)+2\surf(P)\\
 &\geq2(n-1)(I(P)-1)+2^{n+1}+2(n-1)(B(P)-2n)\\
 &=2^{n+1}+2(n-1)(G(P)-2n-1),
\end{align*}
which is exactly \eqref{eq:total}.

We set $K=\conv S$ and $r=\dim K$.
We have $G(K)=I(P)$ and $V_n(P)-\surf(P)\geq a_1$ by \eqref{eq:mixed-gap}.
If $r=0$, then $K=\{0\}$ and $I(P)=1$.
Thus \eqref{eq:inner} follows from $a_1\geq0$.
This also covers the initial case $G(P)=5$, since $B(P)\geq2n$ and $0\in S$.

For $r=1$, the lattice length of $K$ is $V_1(K)=G(K)-1=I(P)-1$.
By the first inequality in \eqref{eq:end}, we have
\[
 a_1\geq2^{n-1}V_1(K)=2^{n-1}(I(P)-1).
\]
For $r=2$, we have $\surf(K)=B(K)$, since the lattice length of each edge is one less than the number of its lattice points and each vertex belongs to two edges.
By Pick's formula in the plane $\lin K$ with lattice $\Lambda\cap\lin K$, we obtain
\[
 V_2(K)+\surf(K)=2I(K)+2B(K)-2=2(G(K)-1)=2(I(P)-1).
\]
Hence the second inequality in \eqref{eq:end} implies
\[
 a_1\geq2^{n-2}(V_2(K)+\surf(K))=2^{n-1}(I(P)-1).
\]
Since $2^{n-2}\geq1+(n-2)=n-1$, we obtain \eqref{eq:inner} in both cases.

It remains to consider $r\geq3$.
If $\surf(P)<12$, then $n=3$, since $\surf(P)\geq2^n$ by \cref{lem:stanley} and $n\geq r\geq3$.
In this case $2B(P)-4=\surf(P)<12$, so $6\leq B(P)<8$.
By symmetry, $B(P)$ is even and hence $B(P)=6$ and $\surf(P)=8$.
Since $P$ has at least six vertices, its vertices are precisely three pairs of opposite lattice points that span $\R^3$.
Thus $P$ is a lattice crosspolytope.
By \cite[Proposition~1.4]{BHW}, we have
\[
 V_3(P)-\surf(P)\geq4(I(P)+1)-8=4(I(P)-1),
\]
as desired.

We may therefore assume that $\surf(P)\geq12$.
Since $G(K)=I(P)<G(P)$, we may apply the induction hypothesis \eqref{eq:total} to $K$ in its span with the induced lattice.
Thus
\[
 V_r(K)+\surf(K)\geq2^{r+1}+2(r-1)(I(P)-2r-1).
\]
It follows from \cref{lem:step} that
\begin{align*}
 a_1&\geq8(r-2)+a_{r-1}\\
 &\geq8(r-2)+2^{n-r}(V_r(K)+\surf(K))\\
 &\geq8(r-2)+2^{n+1}+2^{n-r+1}(r-1)(I(P)-2r-1).
\end{align*}
Since $K$ contains the origin and at least $2r$ vertices, we have $I(P)=G(K)\geq2r+1$.
Moreover,
\[
 2^{n-r}(r-1)\geq(1+n-r)(r-1)=n-1+(n-r)(r-2)\geq n-1.
\]
To estimate the constant term, we first show that $2^{n+1}\geq4n(n-3)+16$ for $n\geq3$.
Equality holds for $n=3$.
When $n$ increases by one, the two sides increase by $2^{n+1}$ and $8(n-1)$, respectively.
Since $2^{n-2}\geq n-1$, the desired inequality holds for all $n\geq3$.
As $r\leq n$, we obtain
\[
 8(r-2)+2^{n+1}\geq8(r-2)+4r(n-3)+16=4r(n-1).
\]
Consequently,
\[
 V_n(P)-\surf(P)\geq a_1
 \geq4r(n-1)+2(n-1)(I(P)-2r-1)
 =2(n-1)(I(P)-1).
\]
This completes the proof.
\end{proof}

For $n=2,3$, we have $2(n-1)=2^{n-1}$.
It follows from \eqref{eq:inner} and \cref{lem:stanley} that
\[
 V_n(P)\geq2^{n-1}(I(P)-1)+\surf(P)
 \geq2^{n-1}(I(P)-1)+2^n=2^{n-1}(I(P)+1).
\]
If $P$ satisfies \textup{(i)} of \cref{lem:structure}, then by \cref{lem:stanley}, $P$ has at least six vertices for $n=2$ and at least twelve vertices for $n=3$.
In either case, $B(P)>2n$ and hence $\surf(P)>2^n$.
Thus $\rho(P)\leq1$ for $n=2,3$, with strict inequality under \textup{(i)}.

For $n=4,5$, we discuss these in \cref{sec:four} and \cref{sec:five}, respectively.

\section{Four-dimensional lattice polytopes}\label{sec:four}

For $n=4$, \eqref{eq:total} yields $V_4(P)+\surf(P)\geq6G(P)-22$.
In this section we increase the coefficient of $G(P)$ from $6$ to $8$ at the expense of the constant term.
We shall apply the resulting bound both to $K=\conv S$ when $\dim K=4$ and to the four-dimensional projections in \cref{sec:five}.

\begin{theorem}\label{thm:four}
Every four-dimensional symmetric lattice polytope $P$ satisfies
\begin{align}
 V_4(P)+\surf(P)&\geq L(G(P)),\qquad L(x)=\max\{6x-22,8x-56\},\label{four:sum}\\
 V_4(P)&\geq8(I(P)+1),\label{four:volume}
\end{align}
with strict inequality in \eqref{four:volume} if both conditions of \cref{lem:structure} hold.
\end{theorem}

For a symmetric lattice polytope $W$, the \emph{lattice width} of $W$ in its linear span is defined by
\[
 \min_{u\text{ primitive}}\big(h_W(u)+h_W(-u)\big)=2\min_{u\text{ primitive}}h_W(u).
\]
Here we work in $\lin W$ with its induced lattice, denoted by $\Lambda$.
Let $\pi$ be a rational quotient map onto a space of positive dimension. If $u$ is primitive with respect to $\pi\Lambda$, then
$(u\circ\pi)(\Lambda)=u(\pi\Lambda)=\Z$ and $h_{\pi W}(u)=h_W(u\circ\pi)$.
Thus the lattice width cannot decrease under a rational quotient.

\begin{lemma}\label{four:wide}
If a symmetric lattice polytope $W$ has dimension $d\geq2$ and lattice width $2s\geq4$, then
$V_d(W)\geq2^d\max\{3,s\}$.
\end{lemma}
\begin{proof}
We choose vertices $w_1,\ldots,w_d$ of $W$ such that $m=|\det(w_1,\ldots,w_d)|$ is maximal in lattice coordinates.
Since $W$ is $d$-dimensional, we have $m>0$. By symmetry,
\[
 V_d(W)\geq V_d\big(\conv\{\pm w_1,\ldots,\pm w_d\}\big)=2^dm.
\]
Let $u_1,\ldots,u_d$ be the dual basis of $w_1,\ldots,w_d$. By Cramer's rule,
\[
 u_j(v)=\frac{\det(w_1,\ldots,w_{j-1},v,w_{j+1},\ldots,w_d)}
              {\det(w_1,\ldots,w_d)}\qquad(1\leq j\leq d).
\]
Thus $mu_j$ is integral, and $|u_j(v)|\leq1$ for each vertex $v$ of $W$ by the maximality of $m$.
Since $u_j(w_j)=1$, we have $h_W(u_j)=1$.
Every nonzero integral form is a positive integer multiple of a primitive form. Consequently,
$m=h_W(mu_j)\geq s\geq2$.

It remains to exclude $m=2$. For any integral form $u$, we have
$u=\sum_{j=1}^d u(w_j)u_j$ with $u(w_j)\in\Z$.
Thus the lattice generated by $u_1,\ldots,u_d$ contains the dual lattice.
The index is two, since the matrix with rows $u_1,\ldots,u_d$ is the inverse of $(w_1,\ldots,w_d)$ and has determinant of absolute value $\frac{1}{2}$.
Neither $u_1$ nor $u_2$ is integral, as $h_W(u_1)=h_W(u_2)=1<s$.
Thus they belong to the same nonzero coset of order two, and both $u_1+u_2$ and $u_1-u_2$ are integral.
It follows that
\[
 2\leq s\leq h_W(u_1\pm u_2)\leq h_W(u_1)+h_W(\pm u_2)=2.
\]
For vertices $v_+$ and $v_-$ at which the respective maxima are attained, we must have
$(u_1(v_\pm),u_2(v_\pm))=(1,\pm1)$.
In the basis $w_1,\ldots,w_d$, the last $d-2$ columns of $(v_+,v_-,w_3,\ldots,w_d)$ are the last $d-2$ coordinate vectors. Hence
\[
 |\det(v_+,v_-,w_3,\ldots,w_d)|
 =m\left|\det\begin{pmatrix}1&1\\1&-1\end{pmatrix}\right|=2m,
\]
which contradicts the choice of $w_1,\ldots,w_d$.
\end{proof}

For the rest of this section, let $P$ be as in \cref{thm:four} and set $V=V_4(P)$.
By \cref{four:parity}, $V+\surf(P)$ is divisible by $4$.
Since the smallest multiple of $4$ strictly greater than $8G(P)-60$ is $8G(P)-56$, it suffices to prove $V+\surf(P)>8G(P)-60$ for the second bound in \eqref{four:sum}.

\subsection{Lattice width two}

\begin{lemma}\label{four:narrow}
If $P$ has lattice width two, then $V+\surf(P)>8G(P)-60$.
\end{lemma}
\begin{proof}
We may assume that $P\cap\Lambda$ generates $\Lambda$.
Indeed, let $\Lambda'$ be the sublattice generated by $P\cap\Lambda$. Then $P\cap\Lambda'=P\cap\Lambda$, and an integral form of maximum one on $P$ remains primitive on $\Lambda'$ since it takes the value one at a vertex of $P$.
Thus the lattice width is still two. Moreover, the normalized volume of $P$ with respect to $\Lambda'$ is $\frac{V}{[\Lambda:\Lambda']}$.
For each facet the normalized volume is likewise divided by the index of the corresponding sublattice in its direction space.
Hence a lower bound for $V+\surf(P)$ with respect to $\Lambda'$ also holds with respect to $\Lambda$.

Among all integral forms $t$ with $h_P(t)=1$, we choose one for which $q=G(P^t)$ is minimal.
Since $t$ is primitive, we may take lattice coordinates $(x,t)\in\R^3\times\R$ with lattice $\Z^3\times\Z$.
For $-1\leq t\leq1$, set
\[
 P_t=\{x:(x,t)\in P\},\qquad F=P_1,\qquad R=P_0,\qquad
 Q=\conv(R\cap\Z^3),\qquad C=\frac{F-F}{2}.
\]
Here $R$ is three-dimensional since $0\in\inter(P)$, whereas $Q$ and $F$ need not be three-dimensional.
Set $a=G(Q)$. We have
\begin{equation}\label{four:sections}
 G(P)=a+2q,\qquad R=\conv(Q\cup C),\qquad P_t=(1-t)R+tF\quad(0\leq t\leq1).
\end{equation}
Indeed, all lattice points of $P$ lie at heights $-1,0,1$. Since $P_{-1}=-F$ and $Q\cap\Z^3=R\cap\Z^3$, we obtain the first identity.
For $0\leq t\leq1$, we express $(x,t)\in P$ as a convex combination of vertices of $P$.
If the total weight at height $-1$ is $\lambda$, then the weights at heights $1$ and $0$ are $\lambda+t$ and $1-2\lambda-t$, respectively.
Thus there exist $y\in Q$ and $z_+,z_-\in F$ such that
\begin{align*}
 x&=(1-2\lambda-t)y+(\lambda+t)z_+-\lambda z_-\\
  &=(1-2\lambda-t)y+2\lambda\frac{z_+-z_-}{2}+tz_+.
\end{align*}
In particular, $R\subseteq\conv(Q\cup C)$ by the case $t=0$.
Conversely, $Q\subseteq R$, and $\frac{z_+-z_-}{2}\in R$ since it is the first component of the midpoint of $(z_+,1)$ and $(-z_-,-1)$.
This proves the second identity. The same expression for $x$ then implies $P_t\subseteq(1-t)R+tF$, and the reverse inclusion follows from the convexity of $P$.

For each primitive form $u$ on $\R^3$, set
\[
 w=2h_C(u)=h_F(u)+h_F(-u),\qquad
 h=h_R(u)=\max\left\{h_Q(u),\frac{w}{2}\right\},\qquad
 \beta=\lfloor h\rfloor+1.
\]
Since $Q$ and $F$ are lattice polytopes, $w$ and $h_Q(u)$ are integers and $2h$ is an integer.
We claim that
\begin{equation}\label{four:directions}
 h_Q(u)\geq1\quad(w\leq2),\qquad
 R^u=Q^u,\quad G(Q^u)\geq G(F^u)\quad(h=1,\ w\leq1).
\end{equation}
If $w\leq2$ and $h>1$, then $h_Q(u)=h>1$. We may therefore assume that $h\leq1$, so that $w\leq2$.
Let $c=h_F(u)-\lfloor\frac{w}{2}\rfloor$. Since $h_F(u)-w\leq u(x)\leq h_F(u)$ for $x\in F$, we have $|u(x)-c|\leq1$ on $F$.
Consequently, the integral form $(x,t)\mapsto u(x)-ct$ has absolute value at most one on all three layers and hence on $P$.
Its maximum on $P$ is a positive integer, so it equals one.

At height zero, the lattice points of $P^{u-ct}$ correspond to those of $Q$ with $u(x)=1$.
At heights $1$ and $-1$, they correspond, respectively, to the lattice points of $F$ with $u(x)=c+1$ and $u(x)=c-1$.
Since $u(x)-c\in\{-1,0,1\}$ for every $x\in F\cap\Z^3$, these two layers together contribute $q-G(F\cap\{u=c\})$ lattice points.
Thus the minimality of $q$ implies
\[
 0\leq G(P^{u-ct})-q=G(Q\cap\{u=1\})-G(F\cap\{u=c\}).
\]
If $w\leq1$, then $c=h_F(u)$ and $G(F\cap\{u=c\})=G(F^u)\geq1$.
Hence $h_Q(u)=1$ and $G(Q^u)\geq G(F^u)$. Since $h_C(u)=\frac{w}{2}<1$, we have $R^u=Q^u$ by \eqref{four:sections}.
If $w=2$ and $h_Q(u)=0$, then $u$ vanishes on $Q$ by symmetry, and the preceding inequality implies that $u(x)=c\pm1$ at every lattice point $x$ of $F$.
In this case $u(x)-(c-1)t$ takes only even values at the lattice points of $P$ at height one, and hence also at height minus one by symmetry. It vanishes at the lattice points at height zero.
Since $P\cap\Lambda$ generates $\Lambda$, the form is even on $\Lambda$. In particular, $u(\Z^3)\subseteq2\Z$, contrary to the primitivity of $u$.
This proves \eqref{four:directions}.

For $A,B\in\{R,F\}$, set
\[
 T(A,B)=\sum_{u\in\normals(A,B)}\beta M_u(A,B),\qquad Z=V_3(F),
\]
where $\beta$ depends on $u$ as above. We next prove that
\begin{equation}\label{four:section-sum}
 \frac{V+\surf(P)}{2}=T(R,R)+T(R,F)+T(F,F)+2Z.
\end{equation}
By the decomposition of $P$ into pyramids with apex $0$, we have
\[
 V+\surf(P)=\sum_{D\in\facets(P)}(h_D+1)V_3(D).
\]
By symmetry it suffices to compute the contribution of the parts of the facets at heights $0\leq t\leq1$.
Indeed, the hyperplane $t=0$ passes through the interior point $0$ of $P$, so its intersection with each facet has dimension at most two.

We first determine the facets that meet the open slab $0<t<1$.
Since such a facet cannot lie in a hyperplane of constant height, the first three coordinates of its outer normal are not all zero.
After division by their greatest common divisor, the supporting hyperplane has equation $u(x)+\gamma t=\eta$, where $u$ is primitive on $\R^3$.
By \eqref{four:sections}, the maximum of $u(x)+\gamma t$ on the section at height $t$ is
\[
 (1-t)h+t h_F(u)+\gamma t=h+t\big(h_F(u)+\gamma-h\big)\qquad(0\leq t\leq1).
\]
Since this affine function attains its maximum at an interior point of $[0,1]$, it is constant.
Thus $\eta=h$ and $\gamma=h-h_F(u)$.
Conversely, the inequality
\[
 u(x)+(h-h_F(u))t\leq h
\]
holds on the upper half of $P$ by the same calculation.
At height $-1$ the maximum of the left-hand side is $h_F(-u)+h_F(u)-h=w-h\leq h$.
The inequality therefore holds on the lower half as well, by \eqref{four:sections} and symmetry.
For $0<t<1$ the section on which equality holds is $(1-t)R^u+tF^u$.
Its dimension is $\dim(R^u+F^u)$. Since the exposed face meets every height in $[0,1]$, its dimension is $1+\dim(R^u+F^u)$.
Thus the supporting hyperplane defines a facet precisely when $u\in\normals(R,F)$.

Let $m\in\{1,2\}$ be the denominator of $h$ in lowest terms. Since $h_F(u)$ is integral and $u$ is primitive, the primitive outer normal of this facet is $m(u,h-h_F(u))$ and the lattice height is $mh$.
Indeed, the greatest common divisor of the first three coordinates of the normal is $m$, which is relatively prime to $m(h-h_F(u))$.
The lattice parallel to the facet consists of the pairs $(y,k)\in\Z^3\times\Z$ with
\[
 u(y)=(h_F(u)-h)k.
\]
Since $u(\Z^3)=\Z$, such a $y$ exists if and only if $m$ divides $k$.
Thus the projection of this lattice onto the $t$-axis is $m\Z$, and the kernel is identified with $\ker u\cap\Z^3$.
By \eqref{eq:fiber}, the induced measure on the $t$-axis is $\frac{dt}{m}$.
As $\frac{3!}{2!}=3$, the contribution of the part of the facet over $[0,1]$ to $V+\surf(P)$ is
\begin{align*}
 &(mh+1)\frac{3}{m}\int_0^1 V_2((1-t)R^u+tF^u)\,dt\\
 &\quad=3\left(h+\frac{1}{m}\right)\int_0^1
 \big((1-t)^2M_u(R,R)+2t(1-t)M_u(R,F)+t^2M_u(F,F)\big)\,dt\\
 &\quad=\beta\big(M_u(R,R)+M_u(R,F)+M_u(F,F)\big).
\end{align*}
Here each of $(1-t)^2$, $2t(1-t)$ and $t^2$ has integral $\frac{1}{3}$ on $[0,1]$, and $h+\frac{1}{m}=\lfloor h\rfloor+1$ since $2h$ is integral.
The terms $M_u(R,R)$ and $M_u(F,F)$ vanish unless $u\in\normals(R,R)$ and $u\in\normals(F,F)$, respectively.
Both sets of normals are contained in $\normals(R,F)$.
Finally, the facet at height one contributes $(1+1)V_3(F)=2Z$ if $\dim F=3$, and $Z=0$ otherwise.
This proves \eqref{four:section-sum}.

Set $X=V_3(R,R,F)$. Since $R=-R$, we have $V_3(R,R,-F)=V_3(R,R,F)$ and hence
\[
 V_3(R,R,C)=\frac{1}{2}\big(V_3(R,R,F)+V_3(R,R,-F)\big)=X.
\]
Let $\ell=3$ unless $F$ is a segment, in which case we set $\ell=\max\{3,q-1\}$.
For every primitive form $u$ with $w>2$, we have $w\geq\ell$.
Indeed, $w$ is an integer, and if $F$ is a segment of lattice length $q-1$ parallel to a primitive vector $e$, then $w=(q-1)|u(e)|$.

When $\dim Q=3$, a facet of $Q$ need not lie in a facet of $R$. To account for such facets, we add $\frac{X}{\ell}$ to $T(R,R)$ and subtract the same quantity from $T(R,F)$.
More precisely, we shall prove
\begin{align}
 T(R,R)+\frac{X}{\ell}&\geq4a-12,\label{four:middle}\\
 H+2Z&>8q-18,\qquad H=T(R,F)-\frac{X}{\ell}+T(F,F).\label{four:top}
\end{align}
By \eqref{four:sections} and \eqref{four:section-sum}, these two inequalities imply
\[
 \frac{V+\surf(P)}{2}>4a-12+8q-18=4G(P)-30,
\]
as desired.

\emph{The middle section.}
Let $r=\dim Q$. We first consider $r=3$. Let $\mathcal U$ be the set of primitive outer normals $u$ of facets of $Q$ for which $h=h_Q(u)$.
For $u\in\mathcal U$, we have $Q^u\subseteq R^u$, so $R^u$ is also a facet. Moreover, $h$ is integral and $\beta-h=1$.
Since $\beta-h>0$ for all $u$, it follows from \eqref{eq:support} that
\[
 T(R,R)-V_3(R)=\sum_{u\in\normals(R,R)}(\beta-h)V_2(R^u)
 \geq\sum_{u\in\mathcal U}V_2(Q^u).
\]
For $u\in\normals(Q,Q)\setminus\mathcal U$, we have $h=\frac{w}{2}>h_Q(u)\geq1$.
As $2h$ and $h_Q(u)$ are integers, $h\geq h_Q(u)+\frac{1}{2}$. Furthermore, $w>2$, so $w\geq\ell$.
Consequently,
\[
 h_{R+\frac{1}{\ell}C}(u)=h+\frac{w}{2\ell}\geq h_Q(u)+1.
\]
For $u\in\mathcal U$ we still have $h_{R+\frac{1}{\ell}C}(u)\geq h_Q(u)$.
Thus, by monotonicity and \eqref{eq:support},
\begin{align*}
 T(R,R)+\frac{X}{\ell}
 &\geq V_3\left(R,R,R+\frac{1}{\ell}C\right)+\sum_{u\in\mathcal U}V_2(Q^u)\\
 &\geq V_3\left(Q,Q,R+\frac{1}{\ell}C\right)+\sum_{u\in\mathcal U}V_2(Q^u)\\
 &\geq V_3(Q)+\sum_{u\in\normals(Q,Q)\setminus\mathcal U}V_2(Q^u)+\sum_{u\in\mathcal U}V_2(Q^u)\\
 &=V_3(Q)+\surf(Q)\geq4a-12,
\end{align*}
where the last inequality follows from \eqref{eq:total} with $n=3$.

Suppose that $r=1$ or $2$. Every primitive form on the quotient by $\lin Q$ lifts to a primitive form $u$ with $h_Q(u)=0$.
By \eqref{four:directions}, we must have $w>2$ and hence $w\geq\ell$.
Since $h_{2C}(u)=w$ and $2C=F-F$ is a symmetric lattice polytope, the lattice width of $(2C)/\lin Q$ is at least $2\ell$.
In dimension one this is a lower bound for its length, and in dimension two \cref{four:wide} yields a lower bound of $4\ell$ for its normalized area. Thus
\[
 V_{3-r}(C/\lin Q)=\frac{1}{2^{3-r}}V_{3-r}((2C)/\lin Q)\geq\ell.
\]
For $r=1$, we have $V_1(Q)=a-1$. For $r=2$, Pick's formula implies $V_2(Q)=a+I(Q)-2\geq a-1$, since $0$ lies in the relative interior of $Q$.
As $Q,C\subseteq R$, monotonicity and \eqref{eq:product} yield
\begin{align*}
 T(R,R)\geq V_3(R)\geq X=V_3(R,R,C)
 &\geq V_3(Q[r],C[3-r])\\
 &=V_r(Q)V_{3-r}(C/\lin Q)\geq\ell(a-1).
\end{align*}
It follows that $T(R,R)+\frac{X}{\ell}\geq(\ell+1)(a-1)\geq4(a-1)>4a-12$.
For $r=0$ we have $Q=\{0\}$ and $a=1$, so \eqref{four:middle} follows from the nonnegativity of both terms on the left-hand side.

\emph{The upper section.}
We now prove \eqref{four:top} according to the dimension of $F$.
If $F$ is a point, then $q=1$ and all mixed volumes with an argument $F$ vanish. Thus $H+2Z=0>8q-18$.

Suppose that $F$ is a segment parallel to a primitive vector $e$.
Since $C$ projects to the origin and $0\in Q$, it follows from \eqref{four:sections} that
$W=R/\R e=Q/\R e$ is a symmetric lattice polygon.
For $u(e)\ne0$, the face $F^u$ is a point, so $M_u(R,F)=0$.
When $u(e)=0$, we identify $u$ with the corresponding primitive form on the quotient.
Then $F^u=F$, $h=h_W(u)$ is integral and $\beta=h+1$.
Moreover, $R^u$ projects onto $W^u$, and $\dim(R^u+F)=2$ precisely when $W^u$ is an edge of $W$.

We translate the midpoint of $F$ to the origin. By \eqref{eq:product} in $\ker u$, we obtain
\[
 M_u(R,F)=V_1(F)V_1(W^u)=(q-1)V_1(W^u).
\]
By the same formula in $\R^3$, $X=(q-1)V_2(W)$.
Since the sum of the lattice lengths of the edges of $W$ is $B(W)$, we obtain
\[
 T(R,F)=(q-1)\sum_{u\in\normals(W)}(h_W(u)+1)V_1(W^u)
       =(q-1)(V_2(W)+B(W)).
\]
Here $T(F,F)=Z=0$. By Pick's formula and symmetry, $V_2(W)\geq B(W)\geq4$.
As $\ell\geq q-1$, we have
\begin{align*}
H=(q-1)\left(\left(1-\frac{1}{\ell}\right)V_2(W)+B(W)\right)\geq8(q-1)-\frac{4(q-1)}{\ell}\geq8(q-1)-4>8q-18.
\end{align*}

Suppose now that $\dim F\geq2$, so that $\ell=3$. Set $Y=V_3(R,F,F)$.
Since $R=-R$, the Alexandrov--Fenchel inequality implies
\[
 V_3(R,F,-F)^2\geq V_3(R,F,F)V_3(R,-F,-F)=Y^2.
\]
By $C\subseteq R$ and the nonnegativity of mixed volumes, we obtain
\[
 X=V_3(R,R,F)\geq V_3(R,C,F)=\frac{1}{2}\big(Y+V_3(R,F,-F)\big)\geq Y.
\]
A second application of the Alexandrov--Fenchel inequality yields $Y^2\geq XZ\geq YZ$.
If $Z>0$, then $Y>0$ since $R$ contains a translate of a sufficiently small positive dilate of $F$.
Thus $Y\geq Z$, which also holds for $Z=0$.

For each $u\in\normals(R,F)$, set $A=V_2(F^u)$, $M=M_u(R,F)$ and $\delta=\beta-h$.
By \eqref{eq:support}, we have 
\begin{align*}
 T(R,F)&=\sum_{u\in\normals(R,F)}(h+\delta)M
       =X+\sum_{u\in\normals(R,F)}\delta M,\\
 X-V_3(R,C,F)&=\sum_{u\in\normals(R,F)}\left(h-\frac{w}{2}\right)M.
\end{align*}
Since $V_3(R,C,F)\geq Y$, it follows that
\begin{align*}
 H=T(F,F)+\frac{2}{3}X+\sum_{u\in\normals(R,F)}\delta M\geq T(F,F)+\frac{2}{3}Y+\sum_{u\in\normals(R,F)}\left(\delta+\frac{2h-w}{3}\right)M.
\end{align*}
Each term in the last sum is nonnegative since $2h\geq w$.
We may therefore restrict this sum to $u\in\normals(F,F)$.
Since $T(F,F)=\sum_{u\in\normals(F,F)}\beta A$ and $Y=\sum_{u\in\normals(F,F)}hA$, we obtain
\begin{equation}\label{four:local}
 H\geq\sum_{u\in\normals(F,F)}
 \left[\left(\beta+\frac{2h}{3}\right)A+
       \left(\delta+\frac{2h-w}{3}\right)M\right].
\end{equation}

We first estimate $M$ for the directions in \eqref{four:local} with small $h$.
If $h=\frac{w}{2}$, then $h_R(u)=h_C(u)$ and
\[
 R^u\supseteq C^u=\frac{1}{2}(F^u-F^{-u}).
\]
For any $z\in F^{-u}$, this set contains $\frac{1}{2}(F^u-z)$.
Hence $M\geq\frac{1}{2}V_2(F^u,F^u)=\frac{A}{2}$ by monotonicity and translation invariance.

If $h=1$ and $w\leq1$, set $p=G(F^u)-2$.
Since $F^u$ is a lattice polygon, $p\geq1$ and
\[
 A=2I(F^u)+B(F^u)-2=p+I(F^u),\qquad p\leq A\leq2p.
\]
Here $I(F^u)\leq p$ follows from $B(F^u)\geq3$.
By \eqref{four:directions}, $R^u=Q^u$ and $G(Q^u)\geq G(F^u)=p+2$.
If $Q^u$ is a polygon, then $V_2(Q^u)\geq G(Q^u)-2\geq p$ by Pick's formula.
The Alexandrov--Fenchel inequality in $\ker u$ yields
\[
 M^2=V_2(Q^u,F^u)^2\geq V_2(Q^u)A\geq p^2.
\]
Otherwise $Q^u$ is a segment of lattice length $G(Q^u)-1\geq p+1$.
The projection of $F^u$ along this segment is a nondegenerate lattice interval and hence has length at least one.
By \eqref{eq:product} in $\ker u$, we have $M\geq p+1$.
Thus in either case $M\geq p\geq\frac{A}{2}$.

For $\dim F=2$, the set $\normals(F,F)$ consists of the two opposite primitive forms that are constant on $F$.
For each of them, $F^u=F$, $w=0$ and $h=h_Q(u)\geq1$ by \eqref{four:directions}.
Hence $h$ is integral, $\beta=h+1$, $\delta=1$ and $A\geq q-2$ by Pick's formula.
If $h\geq2$, the first term in the brackets in \eqref{four:local} is at least
$\left(3+\frac{4}{3}\right)A=\frac{13}{3}A$.
If $h=1$, then $M\geq q-2$ by the preceding estimate, so the two terms together are at least
\[
 \left(2+\frac{2}{3}\right)A+\left(1+\frac{2}{3}\right)M\geq\frac{13}{3}(q-2).
\]
It follows that $H+2Z=H\geq\frac{26}{3}(q-2)>8q-18$.

It remains to consider $\dim F=3$. Set $b'=B(F)$ and $j=I(F)$, so that $q=b'+j$.
For every $u\in\normals(F,F)$, we have $h\geq1$ by \eqref{four:directions} if $w\leq2$, and $h\geq\frac{w}{2}>1$ otherwise.
Since $2h$ is integral, the only values of $h$ less than two are $1$ and $\frac{3}{2}$.
When $h=1$, either $w=2$ or $w\leq1$, and in both cases $M\geq\frac{A}{2}$.
When $h=\frac{3}{2}$, we must have $h=\frac{w}{2}$ since $h_Q(u)$ is integral, so again $M\geq\frac{A}{2}$.
Thus
\[
 \beta A+\delta M\geq
 \begin{cases}
  2A+\frac{1}{2}A=\frac{5}{2}A,&h=1,\\[2pt]
  2A+\frac{1}{4}A=\frac{9}{4}A,&h=\frac{3}{2},\\[2pt]
  3A,&h\geq2.
 \end{cases}
\]
The additional term $\frac{2h}{3}A$ increases these lower bounds to
$\frac{19}{6}A$, $\frac{13}{4}A$ and $\frac{13}{3}A$.
In particular, every summand in \eqref{four:local} is at least $\frac{19}{6}A$ and at least $\frac{9}{4}A+\frac{2h}{3}A$.
Consequently, by \eqref{eq:support} and \cref{lem:stanley},
\[
 H\geq\max\left\{\frac{19}{6}\surf(F),\frac{9}{4}\surf(F)+\frac{2}{3}Y\right\},
 \qquad \surf(F)=2b'-4.
\]

If $j=0$, we take a triangulation of $F$ with vertex set $F\cap\Z^3$.
For any two tetrahedra in the triangulation, we may choose a point in the interior of each so that the segment between them avoids all edges of the triangulation.
Indeed, once the first point is fixed, the affine spans of this point and the individual edges form a finite union of sets of dimension at most two.
We may choose the second point outside this union.
Thus the segment passes from one tetrahedron to the next through the relative interior of a common triangular face.
Consequently, we can order the tetrahedra so that each tetrahedron after the first shares a triangular face with an earlier one.
If there are $N$ tetrahedra, the first has four vertices and each subsequent one adds at most one new vertex.
Hence $q\leq4+(N-1)$, and $Z\geq N\geq q-3$ since each lattice tetrahedron has normalized volume at least one.
As $b'=q$, the first bound for $H$ implies
\[
 H+2Z\geq\frac{19}{6}(2q-4)+2(q-3)>3(2q-4)+2(q-3)=8q-18.
\]

Suppose that $j\geq1$. As in the proof of \cref{lem:stanley}, we triangulate $\partial F$ on all its lattice points.
The $2b'-4$ boundary triangles together with a fixed interior lattice point of $F$ form $2b'-4$ tetrahedra.
We insert the other $j-1$ interior lattice points one at a time.
If the new point is in the interior of a tetrahedron, it divides that tetrahedron into four, an increase of three.
If the point is in the relative interior of a triangular face, the face is common to two tetrahedra, each of which is divided into three. The increase is then four.
Finally, if the point is in the relative interior of an edge, it divides each incident tetrahedron into two.
At least three tetrahedra meet along this interior edge, since a transverse section about the point is divided into angles strictly less than $\pi$.
Thus each new point increases the number of tetrahedra by at least three, and
\[
 Z\geq2b'-4+3(j-1).
\]

We next compare $Y$ and $Z$ by means of the boundary lattice points of $F$.
For each $x\in\partial F\cap\Z^3$, the decomposition of $F$ into pyramids with common apex $x$ yields
\[
 Z=\sum_{u\in\normals(F,F)}\big(h_F(u)-u(x)\big)V_2(F^u).
\]
For a fixed $u$, the height $h_F(u)-u(x)$ vanishes at the lattice points of $F^u$, of which there are at least three.
For each of the other boundary lattice points, we have $h_F(u)-u(x)\leq w\leq2h$.
Hence by \eqref{eq:support},
\begin{align*}
 b'Z&=\sum_{u\in\normals(F,F)} V_2(F^u)
       \sum_{x\in\partial F\cap\Z^3}\big(h_F(u)-u(x)\big)\\
 &\leq2(b'-3)\sum_{u\in\normals(F,F)}hV_2(F^u)=2(b'-3)Y.
\end{align*}
Set $s=b'-3\geq1$. Since $Y\geq Z$ and $Z\geq2(s+1)+3(j-1)$, we obtain
\[
 Y-Z\geq\max\left\{0,\frac{s+3}{2s}-1\right\}Z
 \geq\frac{(3-s)(s+1)}{s}.
\]
Indeed, for $s\leq3$ we use $Z\geq2(s+1)$, whereas for $s>3$ the right-hand side is negative.
By the second bound for $H$, $\surf(F)=2(s+1)$ and $q=s+3+j$, we have
\begin{align*}
 6(H+2Z-8q+18)
 &\geq27(s+1)+4Y+12Z-48(s+3+j)+108\\
 &=4(Y-Z)+16Z-21s-48j-9\\
 &\geq4(Y-Z)+16\big(2(s+1)+3(j-1)\big)-21s-48j-9\\
 &=11s-25+4(Y-Z)\\
 &\geq11s-25+\frac{4(3-s)(s+1)}{s}
 =7s+\frac{12}{s}-17\\
 &\geq2\sqrt{84}-17>0.
\end{align*}
This proves \eqref{four:top} and completes the proof.
\end{proof}

\subsection{Proof of \cref{thm:four}}

\begin{proof}[Proof of \cref{thm:four}]
The first bound in \eqref{four:sum} follows from \eqref{eq:total} with $n=4$.
We prove the second bound by strong induction on $G(P)$.
Set $i=I(P)$, $b=B(P)$ and $K=\conv S$. Since $P$ is four-dimensional and symmetric, it has at least four pairs of opposite vertices.
Moreover, $0\in S$, so $b\geq8$ and $G(P)\geq9$.
If $b=8$, in particular if $G(P)=9$, the eight vertices of $P$ are the four pairs of opposite lattice points on its boundary.
Thus $P$ is a crosspolytope, and by \cite[Proposition~1.4]{BHW},
\[
 V\geq8(i+1)=8G(P)-56>8G(P)-60.
\]
Hence we may assume that $b\geq10$, since $b$ is even.
By \cref{four:narrow} we may also assume that $P$ has lattice width at least four.
Then $h_F\geq2$ for every $F\in\facets(P)$, so
\[
 V=\sum_{F\in\facets(P)}h_F V_3(F)\geq2\surf(P),\qquad
 \surf(P)\geq16+3(b-8)=3b-8\geq22,
\]
where the second inequality follows from \cref{lem:stanley}.

We wish to estimate $V+\surf(P)$ in terms of $G(P)=i+b$.
Since $\frac{8}{3}\surf(P)\geq8b-\frac{64}{3}$, we set
\[
 t=\frac{\surf(P)}{V}\leq\frac{1}{2},\qquad
 D=V-\frac{5}{3}\surf(P)=V\left(1-\frac{5}{3}t\right)>0.
\]
Then $V+\surf(P)=D+\frac{8}{3}\surf(P)$. Thus it suffices to prove
\[
 D\geq8i-\frac{113}{3},
\]
since $\frac{113}{3}+\frac{64}{3}=59<60$.

Let $r=\dim K$. If $r=0$, then $K=\{0\}$ and $i=1$, so the desired bound follows from $D>0$.
For $r\geq1$, recall that $a_j=V_4(P[4-j],K[j])$ for $0\leq j\leq4$.
We have $a_0=V$ and $a_0\geq a_1\geq\cdots\geq a_r>0$ by monotonicity and \eqref{eq:end}.
By log-concavity, the ratios $\frac{a_j}{a_{j-1}}$ are nonincreasing for $1\leq j\leq r$.
Moreover, \eqref{eq:mixed-gap} implies $a_1\leq V-\surf(P)=V(1-t)$.
It follows that
\begin{equation}\label{four:upper}
 a_j=V\prod_{k=1}^{j}\frac{a_k}{a_{k-1}}
 \leq V\left(\frac{a_1}{V}\right)^j\leq V(1-t)^j\qquad(1\leq j\leq r).
\end{equation}

Suppose that $r=1$ or $2$. Since $G(K)=i$, we have $V_r(K)\geq i-1$ by the lattice length formula for $r=1$ and Pick's formula for $r=2$.
The quotient $P/\lin K$ has dimension $4-r\geq2$ and lattice width at least four.
Thus \eqref{eq:product} and \cref{four:wide} imply
\[
 a_r=V_r(K)V_{4-r}(P/\lin K)\geq3\cdot2^{4-r}(i-1).
\]
On the other hand, for $r=1,2$ we have
\[
 (1-t)^r\leq\frac{3}{2^{r-1}}\left(1-\frac{5}{3}t\right)
 \qquad\left(0\leq t\leq\frac{1}{2}\right).
\]
Indeed, the left-hand side is convex in $t$, and the right-hand side is affine.
At $t=0$ the inequality reduces to $1\leq\frac{3}{2^{r-1}}$, and at $t=\frac{1}{2}$ both sides equal $\frac{1}{2^r}$.
Consequently, by \eqref{four:upper},
\[
 3\cdot2^{4-r}(i-1)\leq a_r\leq V(1-t)^r\leq\frac{3D}{2^{r-1}},
\]
which implies $D\geq8(i-1)>8i-\frac{113}{3}$.

We now consider $r=3,4$. For $r=3$, the quotient $P/\lin K$ is an interval of lattice length at least four.
Since the facets of $K$ have lattice height at least one in $\lin K$, we have $V_3(K)\geq\surf(K)$.
By \eqref{eq:product} and \eqref{eq:total} with $n=3$, we obtain
\[
 a_3\geq4V_3(K)\geq2\big(V_3(K)+\surf(K)\big)\geq8(i-3)\geq L(i).
\]
The last inequality holds since $8(i-3)\geq6i-22$ for $i\geq1$ and $8(i-3)>8i-56$.
For $r=4$, we have $K\subset\inter(P)$ and $G(K)=i<G(P)$.
Hence \eqref{eq:mixed-gap} and the induction hypothesis applied to $K$ yield
\[
 a_3\geq V_4(K)+\surf(K)\geq L(G(K))=L(i).
\]

In both cases, by \eqref{four:upper}, we have $L(i)\leq a_3\leq V(1-t)^3$.
We claim that
\[
 V(1-t)^3\leq\max\left\{D-\frac{5}{6}\surf(P),\frac{4}{5}D\right\}.
\]
After division by $V$, this inequality becomes
\[
 (1-t)^3\leq\max\left\{1-\frac{5}{2}t,\frac{4}{5}-\frac{4}{3}t\right\}
 \qquad\left(0\leq t\leq\frac{1}{2}\right).
\]
The two affine functions on the right-hand side agree at $t=\frac{6}{35}$, where their common value is $\frac{4}{7}>\left(\frac{29}{35}\right)^3$.
At $t=0$ both sides equal one, and at $t=\frac{1}{2}$ the inequality reduces to $\frac{1}{8}\leq\frac{2}{15}$.
Since $(1-t)^3$ is convex and the maximum on the right is affine on each of the intervals $\left[0,\frac{6}{35}\right]$ and $\left[\frac{6}{35},\frac{1}{2}\right]$, the claim follows.

Consequently, either $D-\frac{5}{6}\surf(P)\geq L(i)$ or $\frac{4}{5}D\geq L(i)$.
In the first case, since $\surf(P)\geq22$,
\[
 D\geq L(i)+\frac{5}{6}\surf(P)\geq8i-56+\frac{5}{6}\cdot22=8i-\frac{113}{3}.
\]
For the second case, we have
\[
 \frac{5}{4}L(i)-8i
 =\max\left\{-\frac{i}{2}-\frac{55}{2},2i-70\right\}.
\]
The first expression decreases with $i$ and the second increases with $i$. They agree at $i=17$, where both equal $-36$.
Thus $D\geq\frac{5}{4}L(i)\geq8i-36>8i-\frac{113}{3}$.
This proves the desired bound for $D$ in all cases. Therefore,
\[
 V+\surf(P)=D+\frac{8}{3}\surf(P)\geq8i-\frac{113}{3}+8b-\frac{64}{3}=8G(P)-59.
\]
By \cref{four:parity}, we obtain $V+\surf(P)\geq8G(P)-56$, which completes the induction.

It remains to prove \eqref{four:volume}.
If either condition of \cref{lem:structure} fails, there exists a three-dimensional quotient $Q$ of $P$ with $\rho(P)\leq\rho(Q)$.
Since $\rho(Q)\leq1$ by the three-dimensional case at the end of \cref{sec:mixed}, we obtain $\rho(P)\leq1$, or equivalently, $V\geq8(i+1)$.
If both conditions hold, then $\dim K=4$ by \cref{lem:structure} and $\surf(P)\geq80$ by \cref{lem:stanley}.
By \eqref{eq:mixed-gap}, monotonicity and \eqref{four:sum} applied to $K$, we obtain
\begin{align*}
 V&\geq\surf(P)+a_1\geq\surf(P)+a_3\geq\surf(P)+V_4(K)+\surf(K)\\
  &\geq80+L(i)\geq80+8i-56=8i+24>8(i+1).
\end{align*}
This proves the strict inequality under both conditions of \cref{lem:structure}.
\end{proof}

\section{Five-dimensional lattice polytopes}\label{sec:five}

\begin{theorem}\label{thm:five}
Let $P$ be a five-dimensional symmetric lattice polytope satisfying
\emph{(i)} and \emph{(ii)} of \cref{lem:structure}. Then
$\rho(P)<\frac{38}{45}$.
\end{theorem}

Let $P$ be as in \cref{thm:five}. As in \cref{sec:cov}, we choose $h\in S\setminus\{0\}$
such that $f(h)$ is minimal. Then $h$ is primitive. We shall count the strings
with step $h$ of length at least $j+1$ for each $j\geq0$ and compare these
numbers with the lengths of the chords of $P$ parallel to $h$.
Set
\[
 \pi=\pi_{\R h},\qquad Q=\pi P,\qquad t=f(h),\qquad
 X=2M(P),\qquad c=\frac{38}{45}.
\]
Since $\rho(P)=\frac{I(P)+1}{X}$, our aim is to prove that $cX>I(P)+1$.
By \cref{lem:projection} we have
\[
 D:=M(Q)=M(P)f(h)=\frac{Xt}{2},\qquad z:=\frac{1}{D}.
\]
Moreover, \cref{lem:stanley} implies that $P$ has at least $2(\binom{6}{2}+1)=32$
vertices. Thus $B(P)\geq32$ and $\surf(P)\geq32+4(32-10)=120$.
Since $V_5(P)=16X$, it follows from the probability distribution on $\facets(P)$ that
\[
 \sigma:=\E\frac{1}{h_F}
 =\sum_{F\in\facets(P)}\frac{h_FV_4(F)}{V_5(P)}\cdot\frac{1}{h_F}
 =\frac{\surf(P)}{16X}\geq\frac{15}{2X}.
\]
We shall use the quantity
\[
 Z:=(1-\sigma)Xz=\frac{2(1-\sigma)}{t}
 =\frac{V_5(P)-\surf(P)}{16D}.
\]

\subsection{Lattice points in the quotient}

\begin{lemma}\label{five:parity}
For every rational quotient $R$ of $P$ of dimension $2\leq d\leq4$,
we have $I(R)\geq2d+3$ and $V_d(R)\geq18\cdot4^{d-2}$.
\end{lemma}
\begin{proof}
By \cref{lem:structure}, $R$ satisfies both \textup{(i)} and \textup{(ii)}.
In particular, its interior lattice points span the $d$-dimensional quotient space.
Thus they include $0,\pm e_1,\ldots,\pm e_d$ for some basis $e_1,\ldots,e_d$
of this real vector space. If $I(R)<2d+3$, then these are all the interior
lattice points of $R$, since the nonzero ones occur in opposite pairs.

For each $1\leq i\leq d$, the maximum of the $i$-th coordinate on $R$ is
greater than one, since $e_i\in\inter(R)$. By \textup{(ii)}, every vertex
of $R$ is a sum of two interior lattice points. The only such sum with
$i$-th coordinate greater than one is $2e_i$. Hence $\pm2e_i$ are vertices
of $R$ for every $i$. On the other hand, all the sums lie in
$\conv\{\pm2e_i:1\leq i\leq d\}$. Thus $R$ is this crosspolytope,
which contradicts \textup{(i)}, since both $2e_1+2e_2$ and $2e_1-2e_2$
belong to $\partial(2R)$. Consequently, $I(R)\geq2d+3$.

We prove the volume bound by induction on $d$. For $d=2$,
\cref{lem:stanley} implies $B(R)\geq6$. By Pick's formula we obtain
\[
 V_2(R)=2I(R)+B(R)-2\geq2\cdot7+6-2=18.
\]
For $d=3,4$, the lower bounds for the number of vertices in \cref{lem:stanley}
imply $G(R)\geq9+12=21$ and $G(R)\geq11+22=33$, respectively.
In either case $G(R)>2^{d+1}-1$. There are $2^d$ residue classes modulo
twice the quotient lattice. Suppose that in each class every pair of distinct
lattice points of $R$ consists of opposite points. Since $0\in R$, the zero
class would then contain only $0$, and each other class at most two points of $R$.
This would imply
$G(R)\leq1+2(2^d-1)=2^{d+1}-1$.

Hence there exist two congruent lattice points $a,b$ of $R$ with $a\ne\pm b$.
Both $\frac{a+b}{2}$ and $\frac{a-b}{2}$ are nonzero lattice vectors.
For the norm $f_R$ associated with $R$, \eqref{eq:signs} yields
\[
 f_R\left(\frac{a+b}{2}\right)+f_R\left(\frac{a-b}{2}\right)
 =\frac{f_R(a+b)+f_R(a-b)}{2}\leq1.
\]
At least one of the two vectors has norm at most $\frac{1}{2}$.
The primitive lattice vector $e$ in its direction also satisfies $f_R(e)\leq\frac{1}{2}$.
By \cref{lem:projection},
\[
 \frac{2V_{d-1}(R/\R e)}{V_d(R)}
 =\frac{M(R/\R e)}{M(R)}=f_R(e)\leq\frac{1}{2}.
\]
Since $R/\R e$ is a rational quotient of $P$ of dimension $d-1$, the
induction hypothesis implies
$V_d(R)\geq4V_{d-1}(R/\R e)\geq4\cdot18\cdot4^{d-3}$, as desired.
\end{proof}

In particular, $16D=V_4(Q)\geq18\cdot4^2=288$. Thus $D\geq18$
and $0<z\leq\frac{1}{18}$.

For a polytope $A\subseteq Q$, set
\[
 \tau_i(A)=\frac{V_4(Q[4-i],A[i])}{16D}\quad(0\leq i\leq3),
 \qquad (p(A),q(A),w(A))=(\tau_1(A),\tau_2(A),\tau_3(A)).
\]
When $A$ is clear from the context, we write $p,q,w$ for $p(A),q(A),w(A)$,
respectively. By monotonicity and the Alexandrov--Fenchel inequality,
\[
 1=\tau_0(A)\geq p\geq q\geq w\geq0,\qquad p^2\geq q,\qquad q^2\geq pw.
\]
If $q>0$, then $p\geq\sqrt q>0$, so $w\leq\frac{q^2}{p}\leq q\sqrt q$.
If $q=0$, then $w=0$. In either case $p\geq\sqrt q\geq\sqrt[3]w$.

\begin{lemma}\label{five:K}
Let $K\subset\inter(Q)$ be a symmetric lattice polytope,
$r=\dim K$ and $v=(G(K)-1)z$. Then $p(K)\leq1-5z$
and, with $p,q,w$ evaluated at $K$,
\begin{equation}\label{five:quotient}
 \begin{aligned}
 & p\geq\frac{9}{2}v\quad(r=1),\qquad p\geq\frac{7}{4}v,\quad q\geq\frac{9}{8}v\quad(r=2),\\
& G(K)z\leq\min\left\{2w+7z,\frac{8w+11z}{3}\right\}\quad(r\geq3).
 \end{aligned}
\end{equation}
\end{lemma}
\begin{proof}
Since $K\subset\inter(Q)$, it follows from \eqref{eq:mixed-gap} and
\cref{lem:stanley} that
\[
 16D(1-p)=V_4(Q)-V_4(Q[3],K)\geq\surf(Q)\geq80.
\]
Hence $p\leq1-\frac{5}{D}=1-5z$.

Set $E=\lin K$. For $r=1$, the segment $K$ has lattice length $G(K)-1$.
By \eqref{eq:product} and \cref{five:parity},
\[
 16Dp=V_1(K)V_3(Q/E)\geq72(G(K)-1).
\]
Thus $p\geq\frac{9}{2}v$.

For $r=2$, the same argument yields $16Dq=V_2(K)V_2(Q/E)\geq18V_2(K)$.
For each edge $F$ of $K$, the quotient $Q/L_F$ in \cref{lem:quot} has
dimension three and satisfies \textup{(i)}. By \cref{lem:stanley},
$\surf(Q/L_F)=2B(Q/L_F)-4\geq2\cdot12-4=20$.
It follows from \eqref{eq:quot-gap} that
\[
 16D(p-q)\geq\frac{1}{2}\sum_{F\in\facets(K)}V_1(F)\surf(Q/L_F)
 \geq10\surf(K).
\]
Since $0$ lies in the relative interior of $K$, Pick's formula implies
\[
 V_2(K)+\surf(K)=2(G(K)-1),\qquad
 V_2(K)-\surf(K)=2(I(K)-1)\geq0.
\]
In particular, $V_2(K)\geq G(K)-1$. Hence $q\geq\frac{9}{8}v$ and
\[
 16Dp\geq18V_2(K)+10\surf(K)
 =8V_2(K)+20(G(K)-1)\geq28(G(K)-1),
\]
which implies $p\geq\frac{7}{4}v$.

For $r=3$, the quotient $Q/E$ is a symmetric lattice interval.
By \textup{(ii)} its interior lattice points span the quotient line.
Thus it contains a nonzero interior lattice point and its opposite,
so $V_1(Q/E)\geq4$. By \eqref{eq:product}, \eqref{eq:inner} and
\eqref{eq:total}, we obtain
\[
 \begin{aligned}
 16Dw&=V_3(K)V_1(Q/E)\geq4V_3(K)\\
 &\geq2(V_3(K)+\surf(K))\geq2\big(16+4(G(K)-7)\big)=8(G(K)-3).
 \end{aligned}
\]
This is at least both $6G(K)-22$ and $8G(K)-56$.
For $r=4$, \eqref{eq:mixed-gap} and \eqref{four:sum} imply
\[
 16Dw\geq V_4(K)+\surf(K)\geq\max\{6G(K)-22,8G(K)-56\}.
\]
Thus for $r=3,4$ we have $6G(K)z\leq16w+22z$ and
$8G(K)z\leq16w+56z$, as desired.
\end{proof}

We apply \cref{five:K} to $K=\conv(\inter(Q)\cap\pi\Lambda)$.
By \textup{(ii)}, $\dim K=4$. Moreover, $G(K)=I(Q)$, since
$K\subset\inter(Q)$ and every interior lattice point of $Q$ belongs to $K$.
Consequently,
\[
 I(Q)z\leq2w(K)+7z\leq2p(K)^3+7z\leq2(1-5z)^3+7z.
\]
We shall need a lower bound for the difference $2D-(I(Q)+1)$.
Since $Dz=1$, we obtain
\begin{equation}\label{five:Y}
 a:=2D-I(Q)-1\geq2D\big(1-(1-5z)^3\big)-8
 =22-150z+250z^2>\frac{57}{4}.
\end{equation}
Indeed, the quadratic polynomial is decreasing on $[0,\frac{1}{18}]$
and its value at $\frac{1}{18}$ is $\frac{2339}{162}>\frac{57}{4}$.
By \cref{four:parity}, $V_4(Q)$ is even, so
$4a=\frac{V_4(Q)}{2}-4(I(Q)+1)$ is an integer. Thus $4a\geq58$
and $a\geq\frac{29}{2}$.

If $I(Q)\leq19$, then $a\geq36-20=16$. Otherwise, since $I(Q)$ is odd,
we have $I(Q)\geq21$. In this case
\[
 2D=I(Q)+1+a\geq22+\frac{29}{2}=\frac{73}{2},
 \qquad z\leq\frac{4}{73}.
\]
By \eqref{five:Y} we now have
$a\geq22-150\cdot\frac{4}{73}+250(\frac{4}{73})^2>\frac{29}{2}$.
Consequently, $4a\geq59$ in either case.

\subsection{Lattice points on parallel lines}

We first consider two points $u,v\in S$ such that $u\ne\pm v$ and $u-v\in2\Lambda$.
Since $S=-S$ and $\inter(P)$ is convex, both $\frac{u+v}{2}$ and
$\frac{u-v}{2}$ belong to $S\setminus\{0\}$. By the minimality of $f(h)$,
the norm of each of these points is at least $t$. Moreover, for every
$x\in S$ we have $|u_F(x)|\leq h_F-1$ by integrality. Hence \eqref{eq:signs}
implies
\begin{equation}\label{five:mod}
 2t\leq\frac{f(u+v)+f(u-v)}{2}
 =\E\max\{|U(u)|,|U(v)|\}
 \leq\E\left(1-\frac{1}{h_F}\right)=1-\sigma.
\end{equation}

Suppose first that $Z<4$. Then $2t>1-\sigma$, so any two distinct
points of $S$ in the same residue class modulo $2\Lambda$ are opposites.
As in the proof of \cref{five:parity}, we have $I(P)\leq1+2(2^5-1)=63$.
If three consecutive points $u-h,u,u+h$ belong to a string, then
$u+h$ and $u-h$ are distinct and congruent modulo $2\Lambda$.
Thus $u+h=-(u-h)$, i.e., $u=0$. Since $-h,0,h\in S$, the string on
$\R h$ has length exactly three, and all other strings have length at most two.
As $h$ is primitive, distinct strings have distinct images in
$\pi S\subseteq\inter(Q)\cap\pi\Lambda$. Consequently,
\[
 I(P)\leq3+2(\#\pi S-1)\leq2I(Q)+1.
\]

If all strings off $\R h$ have length one, then
$I(P)=3+(\#\pi S-1)\leq I(Q)+2$. Since $h\in S$, we have
$t=\E|U(h)|\leq1-\sigma$. It follows that
\[
 X(1-\sigma)\geq Xt=2D=I(Q)+1+a\geq I(P)-1+a.
\]
Otherwise, there are two consecutive points $x,x+h\in S$ off $\R h$.
Set $u=x+h$ and $v=-x$. Then $u,v\in S\setminus\{0\}$ and $u+v=h$.
By the minimality of $t$ and \eqref{eq:three}, we have 
\[
 3t\leq f(u)+f(v)+f(h)
 =2\E\max\{|U(u)|,|U(v)|,|U(h)|\}\leq2(1-\sigma).
\]
Since $I(Q)+1\geq\frac{I(P)+1}{2}$, we now obtain
\[
 X(1-\sigma)\geq\frac{3}{2}Xt=\frac{3}{2}(I(Q)+1+a)
 \geq\frac{3}{2}\left(\frac{I(P)+1}{2}+a\right).
\]
In either case, by $\sigma X\geq\frac{15}{2}$ we have
\[
 X\geq\frac{15}{2}+\min\left\{I(P)-1+a,\frac{3}{2}
 \left(\frac{I(P)+1}{2}+a\right)\right\}>\frac{I(P)+1}{c}.
\]
Indeed, the two expressions inside the minimum have slopes $1$ and
$\frac{3}{4}$ in $I(P)$, both smaller than $\frac{1}{c}=\frac{45}{38}$.
Thus it suffices to check the strict inequality at $I(P)=63$ with $a$
replaced by its lower bound $14$. In this case the middle expression
equals $\frac{15}{2}+\min\{76,69\}=\frac{153}{2}>\frac{64\cdot45}{38}$.
This proves \cref{thm:five} for $Z<4$.

Suppose now that $Z\geq4$. Let $L+1$ denote the maximum length of a string.
Since $-h,0,h\in S$, we have $L\geq2$. For each integer $0\leq j\leq L$, set
\[
 A_j=\{y\in\pi S:\#(S\cap\pi^{-1}(y))\geq j+1\},\qquad
 K_j=\conv A_j,\qquad r_j=\dim K_j,\qquad B_j=z\#A_j.
\]
The sets $A_j$ are nonempty and nested. Since opposite strings have the
same length, each $K_j$ is a symmetric lattice polytope contained in
$\inter(Q)$, and $B_j\leq zG(K_j)$.
Each string of length $i$ contributes one point to each of
$A_0,\ldots,A_{i-1}$ and none to the other sets. Thus
$I(P)=\sum_{j=0}^L\#A_j$. Since $A_0=\pi S$ and $I(Q)+1=2D-a$, we obtain
\[
 (I(P)+1)z=(\#A_0+1)z+\sum_{j=1}^L B_j
 \leq(I(Q)+1)z+\sum_{j=1}^L B_j
 =2-az+\sum_{j=1}^L B_j.
\]
In order to prove $cX>I(P)+1$, we shall use $a\geq\frac{59}{4}$ and $\sigma X\geq\frac{15}{2}$.
Since $\frac{59}{4}+\frac{15c}{2}=21+\frac{1}{12}$, it suffices to prove that
\begin{equation}\label{five:goal}
 cZ\geq2+\sum_{j=1}^L B_j-21z.
\end{equation}
Indeed, $Xz=Z+\sigma Xz\geq Z+\frac{15}{2}z$. Thus \eqref{five:goal}
would imply
\[
 \begin{aligned}
 (cX-I(P)-1)z
 &\geq cZ+\frac{15c}{2}z-\left(2-az+\sum_{j=1}^L B_j\right)\\
 &\geq\left(a+\frac{15c}{2}-21\right)z
 \geq\left(\frac{59}{4}+\frac{19}{3}-21\right)z=\frac{z}{12}>0.
 \end{aligned}
\]
Consequently, $\rho(P)=\frac{I(P)+1}{X}<c$, as desired.

\subsection{The lengths of the chords}

We first establish a comparison in arbitrary dimension. We choose
lattice coordinates adapted to a primitive vector $h$ and set $\pi=\pi_{\R h}$.
For a polytope $B\subset\R^n$, define
\[
 C(B)=\{(\pi u,s):s\geq0,\ u,u+sh\in B\}.
\]
This is a polytope, since it is the linear image of the bounded polyhedron
$\{(u,s):s\geq0,\ u,u+sh\in B\}$. For $y\in\pi B$, if the chord
$B\cap\pi^{-1}(y)$ has length $b$ in units of $h$, then the fiber of
$C(B)$ over $y$ is $\{y\}\times[0,b]$. In particular, $C(B)$ and $B$
have the same volume by \eqref{eq:fiber}.

\begin{lemma}\label{five:chords}
Let $A\subseteq P$ be rational polytopes in $\R^n$ with $\dim P=n\geq2$.
Identify $Q=\pi P$ with $Q\times\{0\}$ and set $W=\conv(Q\cup C(A))$.
Let $Q_s=\{y:(y,s)\in W\}$ and $\ell=\max\{s:Q_s\ne\varnothing\}$.
For $0\leq i\leq n-1$ we have
\[
 (i+1)\int_0^\ell V_{n-1}(Q[n-1-i],Q_s[i])\,ds
 \leq V_n(W)\leq V_n(P[n-1],A).
\]
\end{lemma}
\begin{proof}
If $\ell=0$, then $W=Q$ and $V_n(W)=0$, so both inequalities hold.
Suppose that $\ell>0$. Since $Q$ lies at height zero, the section of
$W+bQ$ at height $s$ is $Q_s+bQ$ for every $b\geq0$ and $0\leq s\leq\ell$.
By \eqref{eq:fiber} and the normalization of the volumes,
\[
 V_n(W+bQ)=n\int_0^\ell V_{n-1}(Q_s+bQ)\,ds.
\]
We compare the coefficients of $b^{n-1-i}$ on the two sides. In the
expansion of $V_n(W+bQ)$, the term of this degree has $n-1-i$ copies of
$Q$ and $i+1$ copies of $W$. In the integrand there are $n-1-i$ copies
of $Q$ and $i$ copies of $Q_s$. Hence
\[
 \binom{n}{i+1}V_n(W[i+1],Q[n-1-i])
 =n\binom{n-1}{i}\int_0^\ell V_{n-1}(Q[n-1-i],Q_s[i])\,ds.
\]
Since $n\binom{n-1}{i}=(i+1)\binom{n}{i+1}$ and $Q\subseteq W$, we obtain
\[
 (i+1)\int_0^\ell V_{n-1}(Q[n-1-i],Q_s[i])\,ds
 =V_n(W[i+1],Q[n-1-i])\leq V_n(W).
\]

For the second inequality, let $(\pi u,s)\in C(P)$ and $(\pi v,t)\in C(A)$.
Then $u+bv$ and $(u+sh)+b(v+th)=u+bv+(s+bt)h$ belong to $P+bA$.
It follows that $C(P)+bC(A)\subseteq C(P+bA)$ and hence
\[
 V_n(C(P)+bC(A))\leq V_n(C(P+bA))=V_n(P+bA)\qquad(b\geq0).
\]
The two polynomials $V_n(C(P)+bC(A))$ and $V_n(P+bA)$ agree at $b=0$.
Thus the right derivative of the first at zero is at most that of the second, i.e.,
\[
 nV_n(C(P)[n-1],C(A))\leq nV_n(P[n-1],A).
\]

It remains to compare $V_n(W)$ with $V_n(C(P)[n-1],C(A))$.
Since $\ell>0$, $W$ is full-dimensional. Its facet at height zero is
$Q$, which contains $\pi A\times\{0\}\subseteq C(A)$. Each other facet
has a vertex of positive height. Such a vertex belongs to $C(A)$ by
the definition of $W$. Hence $h_W(u_F)=h_{C(A)}(u_F)$ for every facet
$F$ of $W$. Since $W$ is rational, \eqref{eq:support} yields
\[
 V_n(W)=\sum_{F\in\facets(W)}h_{C(A)}(u_F)V_{n-1}(F)
 =V_n(W[n-1],C(A)).
\]
Both $Q$ and $C(A)$ are contained in $C(P)$. Thus $W\subseteq C(P)$,
and by monotonicity we conclude that
\[
 V_n(W)\leq V_n(C(P)[n-1],C(A))\leq V_n(P[n-1],A).
\]
This completes the proof.
\end{proof}

We return to dimension five and apply \cref{five:chords} with $A=\conv S$.
For every $y\in A_j$, there exists $u\in S$ with $\pi u=y$ such that
$u,u+h,\ldots,u+jh\in S$. Thus $(y,j)\in C(A)\subseteq W$.
Since $A_L$ is nonempty and the sections of $W$ are convex, we have
$\ell\geq L$ and $K_j\subseteq Q_j$ for $0\leq j\leq L$.
Moreover, $Q_0=Q$ and $Q_s\subseteq Q$ for each $0\leq s\leq\ell$.
If $(y,s)\in W$, then $(y,0)\in W$, so the whole segment between these
two points lies in $W$. Hence $Q_{s'}\supseteq Q_s$ for $0\leq s'\leq s\leq\ell$.

Since $A\subset\inter(P)$, \eqref{eq:mixed-gap} implies
$V_5(P[4],A)\leq V_5(P)-\surf(P)$. By \cref{five:chords} and the
nonnegativity of mixed volumes, we obtain
\begin{equation}\label{five:int}
 (i+1)\int_0^L\tau_i(Q_s)\,ds
 \leq\frac{V_5(P[4],A)}{16D}
 \leq\frac{V_5(P)-\surf(P)}{16D}=Z\qquad(i=1,3).
\end{equation}
We next estimate these two integrals on each interval $[j-1,j]$ in
terms of the mixed volumes at its endpoints.

For a polynomial $R(y)=\sum_{i=0}^3c_i y^i$ and a polytope $B\subseteq Q$,
we write
\[
 R[B]=\sum_{i=0}^3c_i\tau_i(B)=c_0+c_1p(B)+c_2q(B)+c_3w(B).
\]
Set $(p_j,q_j,w_j)=(p(Q_j),q(Q_j),w(Q_j))$ and $x_j=\sqrt[3]{w_j}$
for $0\leq j\leq L$. Since $p_j\geq x_j$ and $q_j\geq x_j^2$,
we have $R[Q_j]\geq R(x_j)$ whenever the coefficients of $R$ are nonnegative.
For $1\leq j\leq L$, set
\[
 d_j(y)=\frac{1+(j-1)y}{j},\qquad
 H_j(y)=y^3+y^2d_j(y)+yd_j(y)^2.
\]
We claim that
\begin{equation}\label{five:interval}
 4\int_{j-1}^j w(Q_s)\,ds\geq w_{j-1}+H_j[Q_j],\qquad
 2\int_{j-1}^j p(Q_s)\,ds\geq p_{j-1}+p_j.
\end{equation}
Indeed, by the convexity of $W$,
\[
 Q_{j-1+s}\supseteq(1-s)Q_{j-1}+sQ_j\qquad(0\leq s\leq1).
\]
Thus $p(Q_{j-1+s})\geq(1-s)p_{j-1}+sp_j$ by monotonicity and linearity
in the last argument. The second inequality in \eqref{five:interval}
follows by integration over $[0,1]$. For the first, we expand the three
copies of $(1-s)Q_{j-1}+sQ_j$ in the mixed volume to obtain
\[
 w(Q_{j-1+s})\geq
 \sum_{i=0}^3\binom{3}{i}(1-s)^{3-i}s^i
 \frac{V_4(Q,Q_{j-1}[3-i],Q_j[i])}{16D}.
\]
Since $\binom{3}{i}\int_0^1(1-s)^{3-i}s^i\,ds
=\binom{3}{i}\frac{(3-i)!\,i!}{4!}=\frac{1}{4}$ for $0\leq i\leq3$, it follows that
\[
 4\int_{j-1}^j w(Q_s)\,ds\geq w_{j-1}+\frac{V_4(Q,Q_{j-1}[2],Q_j)}{16D} +\frac{V_4(Q,Q_{j-1},Q_j[2])}{16D}+w_j.
\]
The sections at heights $0$ and $j$ also satisfy
$Q_{j-1}\supseteq\frac{1}{j}Q+\frac{j-1}{j}Q_j$ by convexity.
We replace each copy of $Q_{j-1}$ in the two middle terms by this smaller set.
By multilinearity, we have 
\[
 \begin{aligned}
 \frac{V_4(Q,Q_{j-1}[2],Q_j)}{16D}
 &\geq\frac{p_j+2(j-1)q_j+(j-1)^2w_j}{j^2}=(yd_j^2)[Q_j],\\
 \frac{V_4(Q,Q_{j-1},Q_j[2])}{16D}
 &\geq\frac{q_j+(j-1)w_j}{j}=(y^2d_j)[Q_j].
 \end{aligned}
\]
Together with $w_j=(y^3)[Q_j]$, these estimates prove \eqref{five:interval}.
The same inclusion applied to all three copies of $Q_{j-1}$ yields
\[
 x_{j-1}^3=w_{j-1}\geq d_j^3[Q_j]\geq d_j(x_j)^3,
 \qquad x_{j-1}\geq d_j(x_j).
\]

Since $K_L$ is nonempty and symmetric, $0\in K_L\subseteq Q_L$.
By the convexity of $W$, for $0\leq j\leq L$ we have
\[
 Q_j\supseteq g_jQ,\qquad g_j=1-\frac{j}{L}.
\]
Thus $p_j\geq g_j$, $q_j\geq g_jp_j$ and $w_j\geq g_jq_j$, since we may
replace one copy of $Q_j$ by $g_jQ$ in each mixed volume. In particular,
$w_j\geq g_jq_j\geq g_j^2p_j\geq g_j^3$ and $x_j\geq g_j$.

To relate these estimates to $B_j$, we apply \eqref{five:quotient}
to $K_j\subseteq Q_j$. If $r_j=0$, then $K_j=A_j=\{0\}$ and $B_j=z$.
For $r_j=1,2$, respectively, we have
\[
 \begin{aligned}
 p_j&\geq p(K_j)\geq\frac{9}{2}(B_j-z) &&(r_j=1),\\
 p_j&\geq p(K_j)\geq\frac{7}{4}(B_j-z),\qquad
 q_j\geq q(K_j)\geq\frac{9}{8}(B_j-z) &&(r_j=2),
 \end{aligned}
\]
since $(G(K_j)-1)z\geq B_j-z$. In particular, for $r_j\leq2$ we have
\[
 B_j-z\leq\frac{p_j}{4}+\frac{q_j}{2},
\]
where for $r_j=2$ we use $\frac{1}{4}\cdot\frac{7}{4}+
\frac{1}{2}\cdot\frac{9}{8}=1$. For $r_j\geq3$, \eqref{five:quotient}
implies $B_j\leq2w(K_j)+7z\leq2w_j+7z$. We also have
\begin{equation}\label{five:first}
 B_j\leq2w_j+7z\qquad\left(g_j\geq\frac{1}{2}\right)
\end{equation}
for every $r_j$. Indeed, if $g_j\geq\frac{1}{2}$, then
$2w_j\geq q_j$ and $2w_j\geq\frac{p_j}{2}$.
These two bounds suffice for $r_j\leq2$, since
$B_j-z\leq\max\{\frac{2}{9}p_j,\frac{8}{9}q_j\}$ in this case.

\begin{proof}[Proof of \cref{thm:five}]
We have reduced the proof to \eqref{five:goal}. Since $21z=3\cdot7z$,
it suffices to estimate $B_j-7z$ for $1\leq j\leq\min\{L,3\}$
and $B_j$ for $4\leq j\leq L$. We consider two cases according to
the maximum length $L+1$ of a string.

\emph{The cases $L=2,3$.}
Set
\[
 \lambda=\frac{1+x_1}{3},\qquad R_2=\lambda H_2,\qquad
 R_3=\lambda(H_3+d_3^3).
\]
Since $1\geq x_1\geq g_1\geq\frac{1}{2}$, we have
$\frac{1}{2}\leq\lambda\leq\frac{2}{3}<c$.
By \eqref{five:int} with $i=3$ and \eqref{five:interval},
\[
 Z\geq4\int_0^L w(Q_s)\,ds
 \geq\sum_{j=1}^L\big(w_{j-1}+H_j[Q_j]\big).
\]
Here $w_0=1$ and $H_1[Q_1]=p_1+q_1+w_1$, since $d_1(y)=1$.
The interval $[1,2]$ contributes another $w_1$ together with $H_2[Q_2]$.
If $L=3$, the last interval contributes $w_2+H_3[Q_3]$, where
$w_2\geq d_3^3[Q_3]$. Thus in both cases
\[
 cZ\geq(c-\lambda)Z+\lambda(1+p_1+q_1+2w_1)+\sum_{j=2}^L R_j[Q_j].
\]

We first estimate the terms involving $Q_1$. Since $Z\geq4$ and
$B_1-7z\leq2w_1$ by \eqref{five:first}, we compare
$4(c-\lambda)+\lambda(1+p_1+q_1+2w_1)$ with $2+2w_1$.
Set $u=1-x_1$. By $p_1\geq x_1$, $q_1\geq x_1^2$ and $w_1=x_1^3$,
\begin{align*}
 &4(c-\lambda)+\lambda(1+p_1+q_1+2w_1)-2-2w_1\\
 &\qquad\geq4c-2-2x_1^3+\frac{1+x_1}{3}(x_1+x_1^2+2x_1^3-3)=\frac{2}{45}-\frac{u}{3}+\frac{2x_1^2+x_1+2}{3}u^2\\
 &\qquad\geq\frac{2}{45}-\frac{u}{3}+u^2=\left(u-\frac{1}{6}\right)^2+\frac{1}{60}.
\end{align*}
The last inequality follows from $x_1\geq\frac{1}{2}$.
Consequently, we obtain 
\[
 cZ\geq2+B_1-7z+(c-\lambda)(Z-4)+\sum_{j=2}^L R_j[Q_j].
\]

For $2\leq j\leq L$, we shall use two lower bounds for $R_j[Q_j]$.
Since
\[
 H_2(y)=\frac{y+4y^2+7y^3}{4},\qquad
 H_3(y)+d_3(y)^3=\frac{1+9y+33y^2+65y^3}{27},
\]
each coefficient of $H_3+d_3^3$ is at least the corresponding coefficient
of $H_2$. Thus $R_j[Q_j]\geq\lambda H_2[Q_j]$ for both values of $j$.
Set $y=x_j$. Since $Q_j\subseteq Q_2$, we have $y\leq x_2$ and
$x_1\geq d_2(x_2)\geq\frac{1+y}{2}$. By the arithmetic--geometric mean
inequality applied to $y^3,y^2d_2(y),yd_2(y)^2$, we obtain
\[
 R_j[Q_j]\geq\lambda H_2(y)\geq3\lambda y^2d_2(y) =\frac{(1+x_1)(1+y)}{2}y^2\geq\frac{(3+y)(1+y)}{4}y^2\geq2y^3=2w_j,
\]
where the last inequality follows from $(3+y)(1+y)-8y=(1-y)(3-y)\geq0$.
Hence $R_j[Q_j]\geq B_j-7z$ whenever $r_j\geq3$.
On the other hand, since $\lambda\geq\frac{1}{2}$,
\[
 R_j[Q_j]\geq\frac{\lambda}{4}(p_j+4q_j+7w_j)
 \geq\frac{p_j}{8}+\frac{q_j}{2}.
\]
For $r_j\leq2$, the bound $B_j-z\leq\frac{p_j}{4}+\frac{q_j}{2}$
therefore implies $B_j-z-R_j[Q_j]\leq\frac{p_j}{8}\leq\frac{1}{8}$.

If $Z\geq6$, then
\[
 (c-\lambda)(Z-4)\geq2\left(\frac{38}{45}-\frac{2}{3}\right)
 =\frac{16}{45}>2\cdot\frac{1}{8}.
\]
Since there are at most two indices with $2\leq j\leq L$, we obtain
\[
 (c-\lambda)(Z-4)+\sum_{j=2}^L R_j[Q_j]\geq\sum_{j=2}^L(B_j-7z).
\]
It follows that $cZ\geq2+\sum_{j=1}^L B_j-7Lz$, which implies
\eqref{five:goal} since $L\leq3$.

Suppose now that $4\leq Z<6$. It remains to consider the indices
$2\leq j\leq L$ for which $r_j\leq2$. For such a $j$, set
\[
 \Gamma=\Lambda\cap\pi^{-1}(\lin K_j),\qquad
 T=\{u\in\Gamma:u+h,u-h\in S\}.
\]
Since $\pm h\in S$, we have $0\in T$. Moreover, $T\subseteq S$ by
the convexity of $\inter(P)$. For each $y\in A_j$, the string over $y$
contains three consecutive points $u-h,u,u+h$.
Since $\pi u=y\in\lin K_j$, the middle point $u$ belongs to $T$.
Thus $A_j\subseteq\pi(T)$.

For each $u\in T$ and every facet $F$ of $P$, we have
\[
 |U(u)|+|U(h)|=\max\{|U(u+h)|,|U(u-h)|\}\leq1-\frac{1}{h_F}.
\]
If $u,v\in T$ satisfy $u-v\in2\Lambda$ and $u\ne\pm v$, then by
\eqref{five:mod},
\[
 2t\leq\E\max\{|U(u)|,|U(v)|\}
 \leq\E\left(1-\frac{1}{h_F}-|U(h)|\right)=1-\sigma-t.
\]
This would imply $Z=\frac{2(1-\sigma)}{t}\geq6$, a contradiction.

Since $K_j$ is a lattice polytope and $\ker\pi=\R h$, the subspace
$\pi^{-1}(\lin K_j)$ is rational of dimension $r_j+1$. Thus $\Gamma$
has rank $r_j+1$. Moreover, if $2v\in\Gamma$ for some $v\in\Lambda$,
then $v\in\pi^{-1}(\lin K_j)$ and hence $v\in\Gamma$.
Consequently, $\Gamma\cap2\Lambda=2\Gamma$.
Of the $2^{r_j+1}$ classes in $\Gamma/2\Gamma$, the zero class meets
$T$ only in $0$ and each other class in at most two points. Therefore,
\[
 B_j=z\#A_j\leq z\#T\leq\big(1+2(2^{r_j+1}-1)\big)z=(2^{r_j+2}-1)z.
\]
For $r_j\leq1$, we have $B_j\leq7z$, so $R_j[Q_j]\geq0\geq B_j-7z$.
For $r_j=2$, we have $B_j\leq15z$ and, by \eqref{five:quotient},
\[
 R_j[Q_j]\geq\frac{p_j}{8}+\frac{q_j}{2}
 \geq\left(\frac{7}{32}+\frac{9}{16}\right)(B_j-z)
 =\frac{25}{32}(B_j-z)\geq B_j-7z.
\]
Indeed, $\frac{7}{32}(B_j-z)\leq\frac{7}{32}\cdot14z\leq6z$.
Thus $R_j[Q_j]\geq B_j-7z$ for every $2\leq j\leq L$.
Together with the estimate for $B_1$, this proves \eqref{five:goal}
for $L=2,3$.

\emph{The case $L\geq4$.}
For $j\geq4$ we need an upper bound for $B_j$ without the term $7z$.
We first prove that every symmetric lattice polytope $K\subset\inter(Q)$
of positive dimension satisfies
\begin{equation}\label{five:common}
 G(K)z\leq H[K],\qquad H(y)=\frac{2}{3}y+2y^3.
\end{equation}
Set $p=p(K)$ and $w=w(K)$. For any nonzero vertex $v$ of $K$, the
segment $[-v,v]$ lies in $K$ and contains at least three lattice points.
By monotonicity and \eqref{five:quotient}, we get
\[
 p\geq p([-v,v])\geq\frac{9}{2}(G([-v,v])-1)z\geq9z.
\]
If $G(K)\leq5$, then $G(K)z\leq5z\leq\frac{2}{3}p$.
Otherwise, $G(K)\geq7$ by symmetry. For $\dim K\leq2$,
\eqref{five:quotient} implies $p\geq\frac{7}{4}(G(K)-1)z$. Thus
\[
 G(K)z\leq\frac{7}{6}(G(K)-1)z\leq\frac{7}{6}\cdot\frac{4}{7}p
 =\frac{2}{3}p.
\]
For $\dim K\geq3$, it follows from the two bounds in \eqref{five:quotient} that
\[
 G(K)z-2w\leq\min\left\{7z,\frac{2w+11z}{3}\right\}.
\]
If $p\geq\frac{21}{2}z$, then $7z\leq\frac{2}{3}p$.
If $p<\frac{21}{2}z$, then $9z\leq p\leq\frac{21}{2}\cdot\frac{1}{18}=\frac{7}{12}$.
Since $w\leq p^3$, we have
\[
 2(p-w)\geq2p(1-p^2)\geq18z\left(1-\left(\frac{7}{12}\right)^2\right)
 =\frac{95}{8}z>11z.
\]
Hence $\frac{2w+11z}{3}\leq\frac{2}{3}p$. This proves \eqref{five:common}.

We now estimate the integral of $H[Q_s]=\frac{2}{3}p(Q_s)+2w(Q_s)$.
For this purpose we multiply the inequalities in \eqref{five:int} for
$i=1,3$ by $\frac{1}{3}$ and $\frac{1}{2}$, respectively.
Since $c=\frac{1}{3}+\frac{1}{2}+\frac{1}{90}$ and $Z\geq4$, we obtain
\[
 cZ\geq\frac{Z}{90}+\frac{1}{3}\cdot2\int_0^L p(Q_s)\,ds
 +\frac{1}{2}\cdot4\int_0^L w(Q_s)\,ds
 \geq\frac{2}{45}+\int_0^L H[Q_s]\,ds.
\]
For each of the first three intervals, \eqref{five:interval} yields
\[
 \int_{j-1}^j H[Q_s]\,ds
 \geq\frac{p_{j-1}+p_j}{3}+\frac{w_{j-1}+H_j[Q_j]}{2}
 \qquad(1\leq j\leq3).
\]
Here $p_0=w_0=1$. For $j=1,2$, the term $p_j$ occurs twice, and the
terms $H_j[Q_j]$ and $w_j$ occur on the intervals $[j-1,j]$ and
$[j,j+1]$, respectively. Thus, with
$R_j(y)=\frac{2}{3}y+\frac{1}{2}(H_j(y)+y^3)$ for $j=1,2$, we have
\[
 cZ\geq\frac{2}{45}+\frac{5}{6}+R_1[Q_1]+R_2[Q_2]
 +\frac{p_3}{3}+\frac{H_3[Q_3]}{2}+\int_3^L H[Q_s]\,ds.
\]

Since $L\geq4$, we have $x_1\geq g_1\geq\frac{3}{4}$ and
$x_2\geq g_2\geq\frac{1}{2}$. In particular, \eqref{five:first} applies
to $B_1$ and $B_2$. We shall show that
\begin{align*}
 R_1[Q_1]-2w_1&=\frac{7}{6}p_1+\frac{q_1}{2}-w_1\geq\frac{2}{3},\\
 R_2[Q_2]-2w_2&=\frac{19}{24}p_2+\frac{q_2}{2}-\frac{5}{8}w_2
 \geq\frac{1}{6}+\frac{p_2}{2}\geq\frac{1}{3}+\frac{p_3}{3}.
\end{align*}
Indeed, the two equalities follow from the expansions of $H_1$ and $H_2$.
By $p_j\geq x_j$, $q_j\geq x_j^2$ and $w_j=x_j^3$, we obtain
\begin{align*}
 R_1[Q_1]-2w_1-\frac{2}{3}
 &\geq\frac{7}{6}x_1+\frac{x_1^2}{2}-x_1^3-\frac{2}{3},\\
 R_2[Q_2]-2w_2-\frac{1}{6}-\frac{p_2}{2}
 &\geq\frac{7}{24}x_2+\frac{x_2^2}{2}-\frac{5}{8}x_2^3-\frac{1}{6}.
\end{align*}
Both right-hand sides are concave functions of $x_j^3$, since the
functions $v\mapsto v^{\frac{1}{3}}$ and $v\mapsto v^{\frac{2}{3}}$ are concave for
$v\geq0$. The first expression has values $\frac{13}{192}$ and $0$
at $x_1=\frac{3}{4}$ and $x_1=1$, respectively. The second has values
$\frac{5}{192}$ and $0$ at $x_2=\frac{1}{2}$ and $x_2=1$, respectively.
Thus both are nonnegative throughout the respective intervals.
Furthermore, $3Q_2\supseteq Q+2Q_3$ implies
$3p_2\geq1+2p_3$, so
$\frac{1}{6}+\frac{p_2}{2}\geq\frac{1}{3}+\frac{p_3}{3}$.

The estimate for $R_2[Q_2]$ provides an additional term $\frac{p_3}{3}$.
Together with the contribution from the right endpoint of $[2,3]$,
this allows us to estimate $B_3$ in terms of
$\frac{2}{3}p_3+\frac{1}{2}H_3[Q_3]$.
Since $g_3\geq\frac{1}{4}$, we have $p_3\geq\frac{1}{4}$ and
$w_3\geq\frac{q_3}{4}\geq\frac{p_3}{16}$.
By $p_3\geq q_3\geq w_3$, we have 
\[
 H_3[Q_3]=\frac{p_3+7q_3+19w_3}{9}\geq3w_3.
\]
Moreover, $2q_3+\frac{p_3}{2}\leq8w_3+8w_3\leq19w_3$. Thus
\[
 H_3[Q_3]-q_3-\frac{p_3}{6}
 =\frac{19w_3-2q_3-\frac{p_3}{2}}{9}\geq0.
\]

For $r_3\geq3$, we use the first bound for $H_3[Q_3]$ and $w_3\leq p_3^3$.
Since the function $v\mapsto\frac{2}{3}v-\frac{v^3}{2}$ is concave on
$[\frac{1}{4},1]$ and its endpoint values are $\frac{61}{384}$ and
$\frac{1}{6}$, we have
\[
 \frac{2}{3}p_3+\frac{H_3[Q_3]}{2}
 \geq2w_3+\frac{2}{3}p_3-\frac{p_3^3}{2}
 \geq2w_3+\frac{1}{8}\geq B_3-7z+\frac{1}{8}.
\]
For $r_3\leq2$, the second bound for $H_3[Q_3]$ implies
\[
 \frac{2}{3}p_3+\frac{H_3[Q_3]}{2}
 \geq\frac{p_3}{2}+\left(\frac{p_3}{4}+\frac{q_3}{2}\right)
 \geq\frac{1}{8}+B_3-z\geq\frac{1}{8}+B_3-7z.
\]
Hence, by \eqref{five:first} for $j=1,2$ and the estimate for $B_3$,
\begin{align*}
 cZ&\geq\frac{2}{45}+\frac{5}{6}+\frac{2}{3}+\frac{1}{3}
 +\frac{1}{8}+\sum_{j=1}^3(B_j-7z)+\int_3^L H[Q_s]\,ds\\
 &=2+\frac{1}{360}+\sum_{j=1}^3 B_j-21z+\int_3^L H[Q_s]\,ds.
\end{align*}
It remains to show that $\int_3^L H[Q_s]\,ds\geq\sum_{j=4}^L B_j$.

For $4\leq j\leq L$ with $K_j\ne\{0\}$, we have $\dim K_j\geq1$
by symmetry. Since $K_j\subseteq Q_j\subseteq Q_s$ for $j-1\leq s\leq j$,
monotonicity and \eqref{five:common} imply
\[
 \int_{j-1}^j H[Q_s]\,ds\geq H[K_j]\geq G(K_j)z\geq B_j.
\]
If $K_j\ne\{0\}$ for every $4\leq j\leq L$, the assertion follows by
summation. Otherwise, since the $K_j$ are nested, the indices
$4\leq j\leq L$ with $K_j=\{0\}$ form a final interval $i<j\leq L$
with $3\leq i<L$. For all these indices $A_j=\{0\}$ and $B_j=z$.

We claim that $p_i\geq3z$. If $i=3$, this follows from
$p_3\geq\frac{1}{4}$ and $z\leq\frac{1}{18}$. If $i>3$, then
$K_i\ne\{0\}$, so $p_i\geq p(K_i)\geq9z$ as in the proof of
\eqref{five:common}. Since $0\in Q_L$, the convexity of $W$ implies
\[
 Q_s\supseteq\frac{L-s}{L-i}Q_i,\qquad
 p(Q_s)\geq\frac{L-s}{L-i}p_i\qquad(i\leq s\leq L).
\]
Consequently,
\[
 \int_i^L H[Q_s]\,ds\geq\frac{2p_i}{3}\int_i^L\frac{L-s}{L-i}\,ds
 =\frac{L-i}{3}p_i\geq(L-i)z=\sum_{j=i+1}^L B_j.
\]
Together with the bounds on the intervals $[j-1,j]$ for $4\leq j\leq i$,
this proves \eqref{five:goal} and hence \cref{thm:five}.
\end{proof}


\begin{thebibliography}{99}

\bibitem{Arnoux} P.~Arnoux and A.~Marin, \emph{The K\"uhnel triangulation of the complex projective plane from the view point of complex crystallography. Part II}, Memoirs of the Faculty of Science, Kyushu University, Series A, Mathematics \textbf{45} (1991), no.~2, 167--244.

\bibitem{Ave12} G.~Averkov, \emph{On the size of lattice simplices with a single interior lattice point}, SIAM Journal on Discrete Mathematics \textbf{26} (2012), no.~2, 515--526.

\bibitem{ABS} G.~Averkov, C.~Borger, and I.~Soprunov, \emph{Classification of triples of lattice polytopes with a given mixed volume}, Discrete \& Computational Geometry \textbf{66} (2021), no.~1, 165--202.

\bibitem{AKN} G.~Averkov, J.~Kr\"umpelmann, and B.~Nill, \emph{Largest integral simplices with one interior integral point: Solution of Hensley's conjecture and related results}, Advances in Mathematics \textbf{274} (2015), 118--166.

\bibitem{BR2015} M.~Beck and S.~Robins, \emph{Computing the Continuous Discretely: Integer-Point Enumeration in Polyhedra}, second edition, Undergraduate Texts in Mathematics, Springer, New York, (2015).

\bibitem{BHW} C.~Bey, M.~Henk, and J.~M.~Wills, \emph{Notes on the roots of Ehrhart polynomials}, Discrete \& Computational Geometry \textbf{38} (2007), no.~1, 81--98.

\bibitem{GSY} D.~Guyer, S.~Steinerberger, and Y.~Yang, \emph{An efficient triangulation of $\RP^5$}, Discrete \& Computational Geometry \textbf{76} (2026), no.~4, 2762--2773.

\bibitem{Hensley1983} D.~Hensley, \emph{Lattice vertex polytopes with interior lattice points}, Pacific Journal of Mathematics \textbf{105} (1983), no.~1, 183--191.

\bibitem{HenzeThesis} M.~Henze, \emph{Lattice Point Inequalities and Face Numbers of Polytopes in View of Central Symmetry}, Ph.D. thesis, Otto-von-Guericke-Universit\"at Magdeburg, 2012.

\bibitem{Henze} M.~Henze, \emph{A Blichfeldt-type inequality for centrally symmetric convex bodies}, Monatshefte f\"ur Mathematik \textbf{170} (2013), no.~3--4, 371--379.

\bibitem{LZ91} J.~C.~Lagarias and G.~M.~Ziegler, \emph{Bounds for lattice polytopes containing a fixed number of interior points in a sublattice}, Canadian Journal of Mathematics \textbf{43} (1991), no.~5, 1022--1035.

\bibitem{LTTZ26} F.~Liu, J.~Tang, S.~Tao, and Z.~Zhang, \emph{The Zaks--Perles--Wills volume conjecture I: three-dimensional lattice polytopes}, arXiv:2611.22337 (2026).

\bibitem{MS} D.~R.~Morrison and G.~Stevens, \emph{Terminal quotient singularities in dimensions three and four}, Proceedings of the American Mathematical Society \textbf{90} (1984), no.~1, 15--20.

\bibitem{Pick} G.~Pick, \emph{Geometrisches zur Zahlenlehre}, Lotos, Neue Folge \textbf{19} (1899), 311--319.

\bibitem{Pikhurko2001} O.~Pikhurko, \emph{Lattice points in lattice polytopes}, Mathematika \textbf{48} (2001), nos.~1--2, 15--24.

\bibitem{Stanley} R.~P.~Stanley, \emph{On the number of faces of centrally-symmetric simplicial polytopes}, Graphs and Combinatorics \textbf{3} (1987), 55--66.

\bibitem{Walkup} D.~W.~Walkup, \emph{The lower bound conjecture for 3- and 4-manifolds}, Acta Mathematica \textbf{125} (1970), 75--107.

\bibitem{WX} J.~Wang and F.~Xue, \emph{Bounds for lattice points in terms of volume and successive minima}, arXiv:2610.41125v1 (2026).

\bibitem{Ziegler} G. M. Ziegler, \emph{Lectures on Polytopes}, Grad. Texts Math. 152, Springer-Verlag, New York (1995).


\end{thebibliography}
\end{document}